\newif\ifQXcolorcopy
\ifdefined\QXreview
  \QXcolorcopyfalse
  \PassOptionsToClass{review}{siamart251216}
\else
  \QXcolorcopytrue
\fi
\documentclass[onefignum,onetabnum]{siamart251216}
\usepackage{amssymb,graphicx,booktabs,placeins,pgfplots}
\pgfplotsset{compat=1.15}

\ifQXcolorcopy
  \colorlet{QXcite}{green}
  \definecolor{QXlink}{HTML}{C11627}
  \definecolor{QXemailRose}{HTML}{C5508E}
  \definecolor{inkA}{HTML}{0069B5}
  \definecolor{inkB}{HTML}{D25009}
\else
  \colorlet{QXcite}{black}
  \colorlet{QXlink}{black}
  \colorlet{QXemailRose}{black}
  \colorlet{inkA}{black}
  \colorlet{inkB}{black!65}
\fi
\hypersetup{colorlinks=true,linkcolor=QXlink,citecolor=QXcite,urlcolor=QXcite,
 pdfauthor={Aamir Farooq},bookmarksnumbered=true,
 pdfsubject={Structured sensitivity of the QX factors under multiplicative perturbations},
 pdfkeywords={centrosymmetric matrices, QX decomposition, structured condition numbers, row scaling},
 pdftitle={Multiplicative perturbation analysis and structured condition numbers for the QX decomposition of centrosymmetric matrices}}

\DeclareRobustCommand{\QXcitefull}[2][]{%
  \textcolor{QXcite}{\if\relax\detokenize{#1}\relax
    \QXbasecite{#2}\else\QXbasecite[#1]{#2}\fi}}
\DeclareRobustCommand{\QXeqref}[1]{%
  \hyperref[#1]{\textcolor{QXlink}{\textup{(\ref*{#1})}}}}
\DeclareRobustCommand{\QXref}[2]{%
  \hyperref[#2]{\textcolor{QXlink}{\textup{#1~\ref*{#2}}}}}
\AtBeginDocument{%
  \let\QXbasecite\cite
  \let\cite\QXcitefull
  \let\eqref\QXeqref}
\newcommand{\boundref}[1]{\eqref{#1}}
\DeclareRobustCommand{\QXpart}[3]{%
  \hyperref[#2]{\textcolor{QXlink}{\textup{#1~\ref*{#2}#3}}}}

\newsiamremark{remark}{Remark}
\theoremstyle{plain}
\theoremheaderfont{\normalfont\scshape}
\theorembodyfont{\normalfont}
\theoremseparator{.}
\theoremsymbol{}
\newtheorem{qxdefinition}{Definition}[section]
\newtheorem{example}{Example}[section]

\newsavebox{\QXtabbox}
\newenvironment{QXtabular}[1]{%
  \begin{lrbox}{\QXtabbox}\begin{tabular}{#1}}{%
  \end{tabular}\end{lrbox}%
  \ifdim\wd\QXtabbox>\linewidth
    \resizebox{\linewidth}{!}{\usebox{\QXtabbox}}%
  \else\usebox{\QXtabbox}\fi}

\newcommand{\R}{\mathbb{R}}
\newcommand{\upx}{\operatorname{\mathbf{upx}}}
\newcommand{\lowx}{\operatorname{\mathbf{lowx}}}
\newcommand{\utx}{\operatorname{\mathbf{utx}}}
\newcommand{\xvec}{\operatorname{\mathbf{xvec}}}
\newcommand{\vecop}{\operatorname{\mathbf{vec}}}
\newcommand{\unvecop}{\operatorname{\mathbf{unvec}}}
\newcommand{\Mupx}{M_{\mathbf{upx}}}
\newcommand{\Mxvec}{M_{\mathbf{xvec}}}
\newcommand{\Mutx}{M_{\mathbf{utx}}}
\newcommand{\DDn}{\mathbb{D}_n}
\newcommand{\Un}{\mathbb{U}_n}
\newcommand{\Unp}{\mathbb{U}_n^{+}}
\newcommand{\cJ}{\mathcal{J}}
\newcommand{\cM}{\mathcal{M}}
\newcommand{\nF}[1]{\|#1\|_F}
\newcommand{\nt}[1]{\|#1\|_2}
\newcommand{\sD}{\varsigma_{D_n}}
\newcommand{\tr}{\operatorname{tr}}
\newcommand{\diag}{\operatorname{diag}}
\newcommand{\e}[2]{\ensuremath{#1\mathrm{e}\textnormal{#2}}}

\headers{Multiplicative sensitivity of the QX decomposition}{Aamir Farooq}
\title{Multiplicative perturbation analysis and structured condition numbers
for the $QX$ decomposition of centrosymmetric matrices}
\DeclareRobustCommand{\QXemail}[1]{\href{mailto:#1}{\textcolor{QXemailRose}{#1}}}
\author{Aamir Farooq\thanks{Department of Mathematics and Computer Science,
College of Science and General Studies, Alfaisal University, P.O. Box 50927,
Riyadh 11533, Saudi Arabia\protect\newline
(\QXemail{afarooq@alfaisal.edu}, \QXemail{aamirf88@yahoo.com}).}}

\begin{document}
\maketitle

\begin{abstract}
We study how multiplicative perturbations on the left, on the right,
and on both sides affect the normalized thin $QX$ decomposition of
a centrosymmetric matrix of full column rank. The decomposition
reduces to two smaller $QR$ factorizations, but the way their errors
combine depends on which perturbations the data permit. We derive
finite bounds for all row and column parities and determine the exact
structured condition numbers. For at least three columns, the left
condition numbers of the orthogonal factor $Q$ and the normalized
change $\Delta X X^{-1}$ in the double-cone factor both equal $\sqrt{2}$.
Under a single Frobenius norm constraint on the two multipliers,
the squared joint condition number of $Q$ equals the sum of the
squared one-sided condition numbers. For the normalized change in $X$,
equality holds exactly when the two derivatives share a dominant
output direction. Strict inequality occurs already in dimension three. When reflected rows
share a weight, a graph Laplacian determines the sensitivity of $Q$
and characterizes all positive row scalings that preserve it.
On a diagonal family, we let the multiplier size decrease as the
inverse square of the spectral condition number. The ratios of
specified strong additive bounds to their multiplicative counterparts
then grow linearly in the condition number for $X$ and quadratically
for $Q$. Changing the direction of a left perturbation or equilibrating
the columns can keep both ratios bounded.
Weighted prediction and spectral collocation illustrate these effects.
\end{abstract}

\begin{keywords}
centrosymmetric matrix, $QX$ decomposition, multiplicative perturbation,
structured condition number, graph Laplacian, row scaling
\end{keywords}
\begin{MSCcodes}
15A23, 15A12, 65F35, 65N35
\end{MSCcodes}

\section{Introduction}\label{sec:intro}
\begingroup
In a least squares problem, changing the units of a variable rescales
a column of the data matrix. Changing the weight of an observation
rescales a row. If the data have reflection symmetry, a variable and
its reflected copy may share a scale, just as two reflected observations
may share a weight. The two operations have quite different effects
on the normalized $QX$ decomposition. A positive rescaling of reflected
column pairs leaves the orthogonal factor $Q$ unchanged. A rescaling
of reflected row pairs can rotate its columns. Which changes of
weight preserve $Q$? How large can the rotation be when both the
rows and the columns are perturbed?

Let $A=(a_{ij})\in\R^{m\times n}$ have full column rank, $m\ge n\ge1$,
and satisfy $a_{ij}=a_{m+1-i,n+1-j}$. Such a matrix is centrosymmetric.
It maps the even and odd subspaces of the column reversal into the
corresponding subspaces of the row reversal~\cite{DattaMorgera89,Weaver85}.
Burnik~\cite{Burnik15} introduced a structure-preserving analogue of
the $QR$ factorization. Steele \emph{et~al.}~\cite{SteeleYW18} showed
how to compute the $QX$ factors from two smaller $QR$ factorizations.
We use the thin form
\[
 A=QX,\qquad Q\in\R^{m\times n},\quad Q^TQ=I_n,\qquad X\in\R^{n\times n}.
\]
Both factors are centrosymmetric. The nonsingular factor $X$ has the
double-cone support of \QXref{Definition}{def:cone}. The normalization
in \eqref{eq:QX} fixes the signs by requiring positive diagonals in
the two triangular blocks. When $A$ is square, $Q$ preserves the
reversal form studied by Mackey \emph{et~al.}~\cite{MackeyMD05}.

The same physical uncertainty can produce either type of scaling.
Consider the escape of a Brownian particle from a symmetric potential
well~\cite{HanggiTB90,Kramers40}. In the model of
\QXref{Examples}{ex:left} and~\ref{ex:two}, reciprocal friction
multiplies the backward operator governing the mean exit time
\cite{Gardiner09}. In the forward equation for the probability
density~\cite{Risken89}, it occurs inside the derivatives. On symmetric
Chebyshev grids~\cite{Trefethen00}, the collocation matrices take the form
\[
 A_b=\Gamma_y^{-1}B_b,\qquad A_f=B_f\Gamma_x^{-1},
\]
where $B_b$ and $B_f$ are independent of friction. The diagonal
matrices sample the same positive even friction coefficient at
the equation points and the interpolation points, respectively.
At fixed temperature a change in this coefficient can rotate the
backward orthogonal factor, while the forward orthogonal factor
remains fixed. This distinction matters when assessing the effects
of scaling in structured spectral discretizations
\cite{GreifNT24,NatajGT25}.

To allow both scaling and mixing of rows and columns, we take
centrosymmetric multipliers $E\in\R^{m\times m}$ and $F\in\R^{n\times n}$
and write
\[
 \widetilde A=(I_m+E)A(I_n+F),\qquad
 D=\widetilde A-A=EA+AF+EAF .
\]
When $\widetilde A$ has full column rank, write its normalized factors
as $Q+\Delta Q$ and $X+\Delta X$. We measure the changes by
$\nF{\Delta Q}$ and $\nF Y$, where $Y=\Delta X X^{-1}$.
Both measures are invariant under a common positive centrosymmetric
diagonal column scaling $S$ of $A$ and $\widetilde A$. The two
orthogonal factors remain fixed and $(\Delta XS)(XS)^{-1}=Y$.
We use $\nt{\cdot}$ and $\nF{\cdot}$ for the spectral and Frobenius
norms~\cite[Sections~2.3--2.4]{GVL13} and set
$\kappa_2(A)=\nt A\nt{A^\dagger}$, where
$A^\dagger=(A^TA)^{-1}A^T$~\cite{Penrose55}.

The analysis of the $QR$ factors by Stewart~\cite{Stewart77},
Sun~\cite{Sun91}, and Chang, Paige, and Stewart~\cite{ChangPaigeStewart97}
provides a starting point for studying $QX$. Lv and Zheng~\cite{LvZheng22}
established uniqueness results and derived first-order bounds and
normwise condition numbers for $QX$. Farooq \emph{et~al.}~\cite{FarooqKRR25}
obtained finite additive bounds and mixed and componentwise condition
numbers. Retaining a multiplier instead of bounding the total data
change has been useful in relative spectral perturbation theory
\cite{EisenstatIpsen95,Ipsen98,Li98} and in the analysis of
Cholesky-type factorizations and downdating~\cite{FarooqSamar20,FarooqSLM19}.

For the left perturbation $D=EA$, the identity $EQ=DX^{-1}$ gives
\[
 \nF{EQ}\le \nt{X^{-1}}\nF D\le\kappa_2(A)\nF{EQ}.
\]
The middle expression can therefore overestimate the action of $E$
on the column space of $A$ when the columns have widely different
scales. This observation also has a backward error interpretation.
Suppose $A=BS$ with $S$ positive diagonal and centrosymmetric. The
identity $D=(DS^{-1}B^\dagger)A$ allows a columnwise backward error
bound for Householder $QR$~\cite[Theorem~19.4]{Higham02} to be expressed
in terms of $B$ alone. \QXref{Corollary}{cor:accuracy} and
\QXref{Remark}{rem:algorithm} give the resulting factor estimates
under exact block formation and reconstruction.

On the right, two matrices with the same condition number can have
very different sensitivities to the same multiplier. Take
$A=X_a=\diag(a,1,a)$, $a>0$, and put $u=(e_1+e_3)/\sqrt2$,
$Z=e_2u^T$, where the $e_i$ are coordinate vectors. In the basis
$(u,e_2)$ of the symmetric subspace, $(I_3+tZ)X_a$ and
$X_a(I_3+tZ)$ have respective blocks
\[
 \begin{bmatrix}a&0\\ta&1\end{bmatrix}\qquad\text{and}\qquad
 \begin{bmatrix}a&0\\t&1\end{bmatrix}.
\]
Their first columns give rotation angles satisfying
$\tan\theta_L=t$ and $\tan\theta_R=t/a$. Replacing $a=\kappa$
by $a=1/\kappa$ keeps the spectral condition number at $\kappa\ge1$
and leaves the left response unchanged. It multiplies the first-order
right response of $Q$ by $\kappa^2$. The right condition number
for $Y$ is the same for both matrices
(\QXref{Example}{ex:diagcond}).

Chang and Li~\cite[Theorems~3.1--3.4]{ChangLi11} derived bounds
for the $QR$ factors under left and right multiplicative perturbations.
Their bounds depend on the action of the left multiplier on the
column space and on the conjugation of the right multiplier by the
triangular factor. For $QX$, we can apply these bounds separately
to the two reflection blocks. For a prescribed perturbation the
squared Frobenius errors of the blocks add. When the block inputs
vary independently under a common Frobenius norm constraint, the
maximum derivative norm over the nonempty blocks determines the worst case
(\QXref{Proposition}{prop:blocks}).

Two questions arise when the perturbations are coupled. If the left
and right multipliers share a single Frobenius norm constraint, can
their maximizing perturbations produce changes in the same output
direction? If each observation and its reflected copy share a weight,
can a single choice of weights maximize the responses of both blocks?
Separate one-sided bounds and individual block condition numbers
do not, in general, answer these questions.

We study these questions through the induced norms of the factor
derivatives~\cite{Higham08,Rice66}, with the inputs restricted to
centrosymmetric matrices~\cite{HighamHigham92,Rump03a,Rump03b}.
Let $L$, $R$, and $LR$ denote left, right, and simultaneous
perturbations, respectively. In the last case the multipliers
share the constraint $\nF E^2+\nF F^2\le\varepsilon^2$.
For $n\ge3$ both left condition numbers equal $\sqrt2$, and
\QXref{Theorems}{thm:cond} and~\ref{thm:jointX} give
\[
\begin{aligned}
 (\kappa_Q^{(LR)})^2&=(\kappa_Q^{(L)})^2+(\kappa_Q^{(R)})^2,\\
 (\kappa_X^{(LR)})^2&\le(\kappa_X^{(L)})^2+(\kappa_X^{(R)})^2 .
\end{aligned}
\]
For $Q$, a maximizing left perturbation can produce the same rotation
as a maximizing right perturbation, up to a scalar. For $Y$, equality
holds precisely when the two derivatives share a dominant output
direction (\QXref{Corollary}{cor:equalityX}). Diagonal grading gives
an explicit formula for the right sensitivity of $Q$
(\QXref{Corollary}{cor:graded}). \QXref{Examples}{ex:diagcond}
and~\ref{ex:strictX} exhibit equality and strict inequality for $Y$
in dimension three.

In forward--backward prediction~\cite{TuftsKumaresan82}, an
equation and its reflected copy receive the same weight. A single
vector of weights therefore acts on both reflection blocks.
\QXref{Example}{ex:paircontrast} gives two matrices for which
each block Jacobian has singular values $1,0,0,0$. The combined
derivatives have norms $\sqrt2$ and $1$, respectively, because
the maximizing weight directions coincide in one case and are
orthogonal in the other. Thus even complete knowledge of the
individual singular values is insufficient to determine the
sensitivity to shared weights.

\QXref{Theorem}{thm:pairlap} identifies the Gram matrix of the
derivative of $Q$ with respect to the paired weights as a weighted
graph Laplacian. Its largest eigenvalue determines the normwise
condition number. Its kernel characterizes all positive paired row
scalings that preserve $Q$. In particular, two positive weight
vectors give the same $Q$ precisely when their ratios are constant
on each connected component. This characterization also yields a
finite perturbation bound in logarithmic weight coordinates with
the sharp constant one. To assess individual entries we use mixed
and componentwise measures~\cite{CuckerDW07,GohbergKoltracht93}.

Finally, we compare bounds for the same matrix change $D$ under
hypotheses that make both the additive and multiplicative estimates
applicable. On the diagonal family of \QXref{Theorem}{thm:gap}, take
the multiplier size proportional to $\kappa_2(A)^{-2}$. For the
three perturbations in \eqref{eq:models}, the ratios of the specified
strong additive bounds to the multiplicative bounds grow linearly
in $\kappa_2(A)$ for $X$ and quadratically for $Q$. Using the smaller available additive bound for $Q$ gives
linear growth. Changing only the perturbation direction can keep
both ratios bounded. Column equilibration~\cite{KnightRU14,vanderSluis69}
also removes this growth on the same family, as quantified in
\eqref{eq:equil}. \QXref{Section}{sec:alltests} examines these effects
numerically and returns to the prediction and collocation problems.
\endgroup

\section{Preliminaries}\label{sec:prelim}

Write $R_r=[e_r,\ldots,e_1]$ for the reversal matrix of order $r$, where $e_i$ is the $i$th coordinate vector. Then
$R_mAR_n=A$ characterizes centrosymmetry~\cite{Weaver85}.
For compatible matrices $U,V,W$ we use the standard inequalities~\cite[Section~2.3]{GVL13}
\begin{equation}\label{eq:norms}
\nt{UVW}\le\nt U\nt V\nt W,\qquad \nF{UVW}\le\nt U\nF V\nt W .
\end{equation}

\begin{qxdefinition}\label{def:vec}
Let $C=[c_1,\ldots,c_n]=(c_{ij})\in\R^{m\times n}$. Vectorization stacks its columns
in their original order \cite{HS81},
\[
 \vecop(C)=
 \begin{bmatrix}c_1\\[-2pt]\vdots\\[-2pt]c_n\end{bmatrix}\in\R^{mn},
 \qquad [\vecop(C)]_{i+(j-1)m}=c_{ij}.
\]
The inverse $\unvecop_{m\times n}$ restores consecutive groups of $m$
entries as columns. The commutation matrix
$\Pi_{m,n}\in\R^{mn\times mn}$ is the permutation for which
$\Pi_{m,n}\vecop(C)=\vecop(C^T)$~\cite{HS81}.
For $U=(u_{ij})\in\R^{p\times q}$ and $V\in\R^{r\times s}$,
the Kronecker product $U\otimes V\in\R^{pr\times qs}$ is the block
matrix whose $(i,j)$ block equals $u_{ij}V$ \cite{VanLoan00}.
\end{qxdefinition}
For $U\in\R^{p\times m}$, $C\in\R^{m\times n}$, and $V\in\R^{n\times q}$,
\begin{equation}\label{eq:kron}
\vecop(UCV)=(V^T\otimes U)\vecop(C),\qquad \nt{U\otimes V}=\nt U\nt V .
\end{equation}

\begin{qxdefinition}\label{def:cone}
Write $[n]=\{1,\ldots,n\}$, $l=\lfloor n/2\rfloor$ and
$h=\lceil n/2\rceil$. Put $\bar i=n+1-i$ and $d_i=\min(i,\bar i)$
for $i\in[n]$. The double cone \cite{GreifNT24} and its three regions
are defined by
\[
 \begin{aligned}
 \Omega&=\{(i,j)\in[n]^2:d_i\le d_j\},&
 \Omega_d&=\{(i,j)\in[n]^2:d_i=d_j\},\\
 \Omega_+&=\{(i,j)\in[n]^2:d_i<d_j\},&
 \Omega_-&=\{(i,j)\in[n]^2:d_i>d_j\}.
 \end{aligned}
\]
Thus $\Omega=\Omega_d\cup\Omega_+$ is a disjoint union.
The set of full columns and its complement are
\[
 \cM=\begin{cases}
       \{l,l+1\},&n=2l,\\
       \{l+1\},&n=2l+1,
      \end{cases}
 \qquad \cJ=[n]\setminus\cM .
\]
For row and column index sets $\mathcal I,\mathcal K$ in increasing order,
$C(\mathcal I,\mathcal K)$ selects their submatrix. A colon selects all
indices in its dimension. Thus $C(:,j)$ is column $j$,
$C_{\cJ}=C(:,\cJ)$ for a matrix with $n$ columns, and
$C_{\cJ\cJ}=C(\cJ,\cJ)$ for an $n\times n$ matrix.

For $C=(c_{ij})\in\R^{n\times n}$, extend the cone operators and storage
convention of \cite{LvZheng22} and \cite{FarooqKRR25} to both parities by
\[
 [\upx(C)]_{ij}=
 \begin{cases}
 c_{ij}, &(i,j)\in\Omega_+,\\
 c_{ij}/2, &(i,j)\in\Omega_d,\\
 0, &(i,j)\in\Omega_-,
 \end{cases}
 \qquad
 [\utx(C)]_{ij}=
 \begin{cases}
 c_{ij}, &(i,j)\in\Omega,\\
 0, &(i,j)\in\Omega_- .
 \end{cases}
\]
Define $\lowx(C)=C-\upx(C)$. The vector $\xvec(C)\in\R^\tau$,
$\tau=|\Omega|$, stores the entries in $\Omega$ by increasing column
index and then by increasing row index within each column.
\end{qxdefinition}
The two diagonals form $\Omega_d$, and transposition exchanges
$\Omega_+$ and $\Omega_-$. At odd order the center is halved once by
$\upx$ and stored once by $\xvec$. Summing the column lengths gives $\tau=2l(l+1)$ for $n=2l$
and $\tau=2l(l+1)+2l+1$ for $n=2l+1$. At vector index $k=i+(j-1)n$, let $w_k$ equal $1$, $1/2$ or $0$
according as $(i,j)$ lies in $\Omega_+$, $\Omega_d$ or $\Omega_-$.
Let $b_k$ be $1$ on $\Omega$ and $0$ elsewhere. Set
\[
 \Mupx=\diag(w),\qquad \Mutx=\diag(b)
 \quad\text{in }\R^{n^2\times n^2}.
\]
If $k_1<\cdots<k_\tau$ are the indices with $b_k=1$, row $s$ of
$\Mxvec\in\R^{\tau\times n^2}$ is $e_{k_s}^T$. Hence
\begin{equation}\label{eq:Mops}
\begin{split}
&\xvec(C)=\Mxvec\vecop(C),\\ &\vecop(\upx(C))=\Mupx\vecop(C),\qquad \vecop(\utx(C))=\Mutx\vecop(C),
\end{split}
\end{equation}
and the selector satisfies
\begin{equation}\label{eq:Mprop}
\Mxvec\Mxvec^T=I_{\tau},\qquad \Mxvec^T\Mxvec=\Mutx .
\end{equation}
For $z\in\R^\tau$, define the zero extension by
$\xvec^\dagger(z)=\unvecop_{n\times n}(\Mxvec^Tz)$.
By \eqref{eq:Mprop},
\[
 \xvec(\xvec^\dagger(z))=z,\qquad
 \xvec^\dagger(\xvec(C))=\utx(C).
\]
Pairing transposed entries gives
\begin{align}
\nF{\upx(C)}&\le\nF C, \label{eq:upx1}\\
\nF{\upx(C)}&\le\tfrac1{\sqrt2}\nF C\quad\text{if } C=C^T, \label{eq:upx2}\\
\nF{\upx(C+C^T)}&\le\sqrt2\,\nF C . \label{eq:upx3}
\end{align}
The even-order estimates of Lv and Zheng~\cite{LvZheng22}
extend to odd orders because the same entrywise argument applies
with the centre counted once.

\begin{qxdefinition}\label{def:normal}
An $X$-type matrix is a centrosymmetric $n\times n$ matrix whose
entries on $\Omega_-$ vanish. Write
\[
 \Un=\{Z=(z_{ij})\in\R^{n\times n}:R_n Z R_n=Z,\
                 z_{ij}=0\text{ for }(i,j)\in\Omega_-\}.
\]
Let $\Unp$ consist of the matrices $X=(x_{ij})\in\Un$ satisfying
\[
 x_{ii}>|x_{\bar i,i}|\quad(1\le i\le l),\qquad
 x_{l+1,l+1}>0\quad\text{if } n=2l+1 .
\]
A matrix $Q\in\R^{m\times n}$ is column perplectic orthogonal
\cite{SteeleYW18} if
\[
 Q^TQ=I_n,\qquad Q^TR_m Q=R_n .
\]
The normalized thin $QX$ decomposition of $A$ means
\begin{equation}\label{eq:QX}
 A=QX,\qquad Q\ \text{column perplectic orthogonal},\qquad X\in\Unp .
\end{equation}
\end{qxdefinition}
The two conditions on $Q$ imply
$\nF{R_mQ-QR_n}^2=2n-2\tr(R_nQ^TR_mQ)=0$.
Thus $Q$ is centrosymmetric even when $m>n$.
We use the thin factors of Steele \emph{et~al.}~\cite{SteeleYW18}
with the positive diagonal convention in the two triangular blocks.

Let $\DDn$ be the set of diagonal centrosymmetric matrices $D_n=\diag(\delta_1,\dots,\delta_n)$ with positive
diagonal entries, so that $\delta_{n+1-\alpha}=\delta_\alpha$.
For $n\ge3$ set
\[
\sD=\max_{1\le\alpha<\beta\le\lceil n/2\rceil}\frac{\delta_\beta}{\delta_\alpha}.
\]
For $n=1,2$ set $\sD=0$. In these cases $\cJ$ is empty. We take
norms of empty blocks to be zero and the inverse on the zero-dimensional
space to be its unique linear map.
For $D_n\in\DDn$ we write $X_D=D_n^{-1}X$.

\begin{lemma}\label{lem:LZ}
Let $D_n\in\DDn$ and let $C\in\R^{n\times n}$ be centrosymmetric. Then
\begin{align}
\upx(CD_n)&=\upx(C)D_n,\qquad D_n\upx(C)=\upx(D_nC), \label{eq:LZ1}\\
\lowx(CD_n)&=\lowx(C)D_n,\qquad D_n\lowx(C)=\lowx(D_nC), \label{eq:LZ2}\\
\nF{\upx(C)+D_n^{-1}\upx(C^T)D_n}&\le\sqrt{1+\varsigma_{D_n}^2}\,\nF C . \label{eq:LZ3}
\end{align}
\end{lemma}

\begin{proof}
For even order, see Lv and Zheng~\cite{LvZheng22} and
Farooq \emph{et~al.}~\cite{FarooqKRR25}.
For odd order, the central position is a singleton.
Diagonal scaling commutes with entrywise masking, giving \boundref{eq:LZ1}
and \boundref{eq:LZ2}. For $(\alpha,\beta)\in\Omega_+$ put
$r=\delta_\beta/\delta_\alpha$. Reflection symmetry of $D_n$ gives $r\le\sD$,
so $(c_{\alpha\beta}+r c_{\beta\alpha})^2\le
(1+\varsigma_{D_n}^2)(c_{\alpha\beta}^2+c_{\beta\alpha}^2)$.
On $\Omega_d$ the two halves sum to the original entry by centrosymmetry.
At the centre the contribution is the single squared diagonal entry.
Summing these disjoint contributions proves \boundref{eq:LZ3}.
\end{proof}

\begin{lemma}\label{lem:upx}
Let $C\in\R^{n\times n}$ be centrosymmetric.
\begin{itemize}
\item[(a)] If $Y\in\Un$, then $\upx(Y+Y^T)=Y$.
\item[(b)] If $C=C^T$, then $\upx(C)+\upx(C)^T=C$.
\item[(c)] $C-\upx(C+C^T)=\lowx(C)-\lowx(C)^T$, and for every $D_n\in\DDn$,
\begin{equation}\label{eq:lowxJ}
\nF{D_n\lowx(C)D_n^{-1}-D_n^{-1}\lowx(C)^TD_n}\le\sqrt2\,\sD\,\nF{C_\cJ}.
\end{equation}
\end{itemize}
\end{lemma}

\begin{proof}
(a) Since $Y$ vanishes on $\Omega_-$, the matrix $Y+Y^T$ coincides with $Y$ on $\Omega_+$. On the main diagonal
$(Y+Y^T)_{\alpha\alpha}=2y_{\alpha\alpha}$, and on the antidiagonal, by centrosymmetry,
\[
(Y+Y^T)_{n+1-\alpha,\alpha}=y_{n+1-\alpha,\alpha}+y_{\alpha,n+1-\alpha}=2y_{n+1-\alpha,\alpha}.
\]
The weight $\frac12$ of $\upx$ on $\Omega_d$ gives $\upx(Y+Y^T)=Y$. For odd $n$ the central entry is counted once.

(b) For $(\alpha,\beta)\in\Omega_+$ we have $(\upx(C)+\upx(C)^T)_{\alpha\beta}=c_{\alpha\beta}$, for
$(\alpha,\beta)\in\Omega_-$ we have $(\upx(C)+\upx(C)^T)_{\alpha\beta}=c_{\beta\alpha}=c_{\alpha\beta}$, and on
$\Omega_d$ the two halves add up to $c_{\alpha\beta}$.

(c) Since $\upx(C^T)=\lowx(C)^T$, we have $C-\upx(C)-\upx(C^T)=\lowx(C)-\lowx(C)^T$. In
$D_n\lowx(C)D_n^{-1}-D_n^{-1}\lowx(C)^TD_n$ the halves on $\Omega_d$ cancel, because $\delta_{n+1-\alpha}=
\delta_\alpha$ and $C$ is centrosymmetric. Each $(\alpha,\beta)\in\Omega_-$ contributes
$c_{\alpha\beta}\delta_\alpha/\delta_\beta$ at the position $(\alpha,\beta)$ and $-c_{\alpha\beta}\delta_\alpha/
\delta_\beta$ at the position $(\beta,\alpha)$. Hence
\[
\begin{aligned}
\nF{D_n\lowx(C)D_n^{-1}-D_n^{-1}\lowx(C)^TD_n}^2
 &=2\sum_{(\alpha,\beta)\in\Omega_-}c_{\alpha\beta}^2
 \Big(\frac{\delta_\alpha}{\delta_\beta}\Big)^2\\
 &\le 2\,\varsigma_{D_n}^2\sum_{(\alpha,\beta)\in\Omega_-}c_{\alpha\beta}^2 ,
\end{aligned}
\]
where we used $\min(\beta,n+1-\beta)<\min(\alpha,n+1-\alpha)\le\lceil n/2\rceil$ for $(\alpha,\beta)\in\Omega_-$. The
columns in $\cM$ contain no position of $\Omega_-$, so the last sum is at most $\nF{C_\cJ}^2$, which proves
\boundref{eq:lowxJ}.
\end{proof}

The orthogonal change of basis for the two reversal eigenspaces is
\[
U_n=\frac1{\sqrt2}\begin{bmatrix} I_l & I_l\\ R_l & -R_l\end{bmatrix}\ \ (n=2l),\qquad
U_n=\frac1{\sqrt2}\begin{bmatrix} I_l & 0 & I_l\\ 0 & \sqrt2 & 0\\ R_l & 0 & -R_l\end{bmatrix}\ \ (n=2l+1).
\]
These matrices satisfy $U_m^TCU_n=\diag(C_+,C_-)$ for every centrosymmetric $C\in\R^{m\times n}$, with
$C_+\in\R^{\lceil m/2\rceil\times\lceil n/2\rceil}$ and $C_-\in\R^{\lfloor m/2\rfloor\times\lfloor n/2\rfloor}$~\cite{SteeleYW18}.
Indeed, the columns of $U_n$ first span the $+1$ eigenspace of $R_n$ and
then the $-1$ eigenspace. The relation $R_m C=C R_n$ preserves these signs.
For $n=1$ the negative block has no columns and is omitted.
In this case $U_1=[1]$, with all zero-size blocks suppressed.

\begin{lemma}\label{lem:block}
For every $Y\in\Un$,
\begin{equation}\label{eq:block}
U_n^TYU_n=\diag(Y_+,Y_-),
\end{equation}
where $Y_+\in\R^{\lceil n/2\rceil\times\lceil n/2\rceil}$ and $Y_-\in\R^{l\times l}$ are upper triangular,
$(Y_\pm)_{\alpha\alpha}=y_{\alpha\alpha}\pm y_{n+1-\alpha,\alpha}$ for $\alpha\le l$, and
$(Y_+)_{l+1,l+1}=y_{l+1,l+1}$ when $n$ is odd. These identities imply the following properties.
\begin{itemize}
\item[(i)] $\Un$ is closed under sums and products and contains the inverse of each
of its nonsingular members. The set $\Unp$ is a group under multiplication.
\item[(ii)] If $Y\in\Un$ and $\nt Y<1$, then $I_n+Y\in\Unp$ and $\nt{(I_n+Y)^{-1}}\le 1/(1-\nt Y)$.
\item[(iii)] If $Y\in\Un$ is nonsingular, then $(Y^{-1})(\cM,\cJ)=0$ and $(Y^{-1})_{\cJ\cJ}=(Y_{\cJ\cJ})^{-1}$.
\end{itemize}
\end{lemma}

\begin{proof}
For $n=2l$, every $Y\in\Un$ has the form $Y=\left[\begin{smallmatrix} Y_1 & Y_2R_l\\ R_lY_2 & R_lY_1R_l
\end{smallmatrix}\right]$ with upper triangular $Y_1,Y_2$, and a direct multiplication gives \boundref{eq:block} with
$Y_\pm=Y_1\pm Y_2$. For $n=2l+1$, the middle row of an $X$-type matrix vanishes outside the central position and
the middle column is full, so
\[
Y=\begin{bmatrix} Y_1 & u & Y_2R_l\\ 0 & c & 0\\ R_lY_2 & R_lu & R_lY_1R_l\end{bmatrix},\qquad
U_n^TYU_n=\diag\left(\begin{bmatrix} Y_1+Y_2 & \sqrt2\,u\\ 0 & c\end{bmatrix},\ Y_1-Y_2\right),
\]
with upper triangular $Y_1,Y_2\in\R^{l\times l}$, $u\in\R^l$ and $c=y_{l+1,l+1}$. Conversely, given the two triangular blocks, let $B$ be the leading
$l$-by-$l$ block of $Y_+$. Set $Y_1=(B+Y_-)/2$ and $Y_2=(B-Y_-)/2$.
For odd $n$, the last column of $Y_+$ gives $\sqrt2\,u$ and $c$.
Thus every such pair arises from a unique member of $\Un$. In both cases $Y\in\Unp$ if and only
if $Y_+$ and $Y_-$ are upper triangular with positive diagonal entries, which proves (i). For (ii), the diagonal
entries of the blocks of $I_n+Y$ are $1+(Y_\pm)_{\alpha\alpha}$ and, for odd $n$, $1+y_{l+1,l+1}$, and each of
$(Y_\pm)_{\alpha\alpha}$ and $y_{l+1,l+1}$ is an entry of a block of $U_n^TYU_n$, hence bounded in modulus by
$\nt Y<1$. The inverse estimate follows by summing $\sum_{j\ge0}(-Y)^j$ in the spectral norm~\cite[Chapter~2]{GVL13}. For (iii), the rows $\alpha\in\cM$ are exactly those for which
$\min(\alpha,n+1-\alpha)$ is maximal, so a row in $\cM$ meets the cone of a column $\beta$ only if
$\min(\beta,n+1-\beta)$ is maximal as well, that is, only if $\beta\in\cM$. Hence, after a symmetric permutation, $Y$ is
block upper triangular with diagonal blocks $Y_{\cJ\cJ}$ and $Y(\cM,\cM)$, and (iii) follows.
\end{proof}

\begin{lemma}\label{lem:unique}
A centrosymmetric matrix $A\in\R^{m\times n}$ of full column rank has exactly one $QX$ decomposition \boundref{eq:QX}. Its factors depend smoothly on $A$ on the relatively open set of full-column-rank matrices in the linear space of centrosymmetric matrices.
\end{lemma}

\begin{proof}
The even-order construction is given in
\cite{LvZheng22,SteeleYW18}. For either parity, the ranks of the blocks
$A_\pm$ add to $n$, so each nonempty block has full column rank.
For their unique positive-diagonal thin factorizations
$A_\pm=Q_\pm R_\pm$, \QXref{Lemma}{lem:block} identifies the only
possible factors as
\[
 Q=U_m\diag(Q_+,Q_-)U_n^T,\qquad
 X=U_n\diag(R_+,R_-)U_n^T.
\]
Smoothness follows from the positive-diagonal Cholesky factors
$R_\pm$ of $A_\pm^TA_\pm$ and $Q_\pm=A_\pm R_\pm^{-1}$.
\end{proof}

The next identity separates the left and right perturbations.

\begin{lemma}\label{lem:reduction}
Let $A=QX$ be the $QX$ decomposition \boundref{eq:QX}, let $E\in\R^{m\times m}$ and $F\in\R^{n\times n}$ be
centrosymmetric, and define
\begin{equation}\label{eq:W}
W=XFX^{-1}.
\end{equation}
Since $I_n+W=X(I_n+F)X^{-1}$, full column rank of $G$ below
already forces both $I_n+W$ and $I_n+F$ to be invertible.
If $G=(I_m+E)Q(I_n+W)$ has full column rank and $G=\widehat Q\widehat X$ is its $QX$ decomposition, then the $QX$
decomposition of $(I_m+E)A(I_n+F)$ is
\[
(I_m+E)A(I_n+F)=\widehat Q\,(\widehat XX).
\]
In particular, if $F=0$ and $(I_m+E)Q=\widehat Q\widehat X$, the factors
of $(I_m+E)A$ are $\widehat Q$ and $\widehat XX$. If $E=0$ and
$I_n+W=\check Q\check X$, the factors of $A(I_n+F)$ are $Q\check Q$ and $\check XX$.
\end{lemma}

\begin{proof}
By \eqref{eq:W}, $(I_m+E)A(I_n+F)=GX=\widehat Q(\widehat XX)$.
The product $\widehat XX$ belongs to $\Unp$ by
\QXpart{Lemma}{lem:block}{(i)}, so uniqueness gives the factors.
For $E=0$, $Q\check Q$ has orthonormal columns and is centrosymmetric,
which gives the asserted specialization.
\end{proof}

Whenever both factorizations exist, write $\widetilde A=\widetilde Q\widetilde X$,
$\Delta Q=\widetilde Q-Q$ and $\Delta X=\widetilde X-X$.
For a left perturbation, $\Delta Q$ and $\Delta XX^{-1}$ depend on $E$
through $EQ$. A nonsingular right multiplier preserves the column space of $A$.

\subsection{Relation to the QR bounds of Chang and Li%
\texorpdfstring{~\protect\cite{ChangLi11}}{ [\getrefnumber{bib:ChangLi11}]}}\label{sec:qr}
The reduction of Steele \emph{et~al.}~\cite{SteeleYW18} gives two
different rules for combining block estimates. A prescribed perturbation
contributes the sum of the squared errors. A worst-case perturbation
with independently variable blocks can concentrate in one block.

\begin{proposition}\label{prop:blocks}
Let $A\in\R^{m\times n}$ be centrosymmetric with full column rank,
and let $E\in\R^{m\times m}$ and $F\in\R^{n\times n}$ be centrosymmetric.
Let $A_\sigma=Q_\sigma R_\sigma$, $\sigma\in\{+,-\}$, be the reduced
$QR$ factorizations of the blocks of $U_m^TAU_n$, with positive
diagonals in $R_\sigma$. A sign subscript on $R_\sigma$ denotes a
triangular factor, whereas an integer subscript on $R_r$ denotes a
reversal matrix. Define $E_\sigma,F_\sigma$ by
\[
 U_m^TEU_m=\diag(E_+,E_-),\qquad
 U_n^TFU_n=\diag(F_+,F_-).
\]
If $\widetilde A=(I_m+E)A(I_n+F)$ has full column rank, factor
$\widetilde A_\sigma=(I+E_\sigma)A_\sigma(I+F_\sigma)$ with the
same sign convention. Write $\Delta Q_\sigma=\widetilde Q_\sigma-Q_\sigma$
and $\Delta R_\sigma=\widetilde R_\sigma-R_\sigma$. Then
\begin{equation}\label{eq:blocktransfer}
\begin{aligned}
 \nF{\Delta Q}^2&=\sum_\sigma\nF{\Delta Q_\sigma}^2,\\
 \nF{\Delta X X^{-1}}^2&=\sum_\sigma
                   \nF{\Delta R_\sigma R_\sigma^{-1}}^2 .
\end{aligned}
\end{equation}
For either output, denote the block derivative at zero by
$J_\sigma$, with inputs $(E_\sigma,F_\sigma)$ and the corresponding
output in \eqref{eq:blocktransfer}. Denote the full derivative by $J$.
For unrestricted centrosymmetric multipliers with input norm
$(\nF E^2+\nF F^2)^{1/2}$ and Frobenius output norm,
\begin{equation}\label{eq:blocknorm}
 \|J\|=\max_\sigma\|J_\sigma\|.
\end{equation}
The same identity holds on setting either multiplier to zero.
An output block with no columns contributes zero.
\end{proposition}

\begin{proof}
The change of basis sends the perturbed product to
$\diag(\widetilde A_+,\widetilde A_-)$. Uniqueness in
\QXref{Lemma}{lem:unique} identifies both sets of normalized factors.
Subtracting the original factors gives
\[
\begin{aligned}
 U_m^T\Delta Q U_n&=\diag(\Delta Q_+,\Delta Q_-),\\
 U_n^T\Delta X X^{-1}U_n
   &=\diag(\Delta R_+R_+^{-1},\Delta R_-R_-^{-1}).
\end{aligned}
\]
Orthogonal invariance proves \eqref{eq:blocktransfer}.
The inputs obey the isometry
\[
 \nF E^2+\nF F^2=\sum_\sigma
                   (\nF{E_\sigma}^2+\nF{F_\sigma}^2).
\]
Conversely every pair of square blocks of the prescribed orders
lifts to a centrosymmetric multiplier by conjugation with $U_m$ or
$U_n$. Smoothness in \QXref{Lemma}{lem:unique} permits differentiation
of the block identities at zero. Thus
\[
 \nF{J[E,F]}^2=\sum_\sigma\nF{J_\sigma[E_\sigma,F_\sigma]}^2
 \le \max_\sigma\|J_\sigma\|^2\,(\nF E^2+\nF F^2).
\]
A unit maximizing input for a block of largest norm, extended by zero
in the other block, attains equality. The argument also applies to
each one-sided input space.
\end{proof}

For $F=0$ put $P_\sigma=Q_\sigma Q_\sigma^T$. If
$\nt{E_\sigma P_\sigma}<1$ in each nonempty block, applying
Chang and Li~\cite[Theorem~3.1]{ChangLi11} separately and using
\eqref{eq:blocktransfer} gives
\begin{equation}\label{eq:CL}
 \max\{\nF{\Delta Q},\nF{\Delta X X^{-1}}\}
 \le c_{\rm CL}:=\left(\sum_\sigma
 \frac{2\nF{E_\sigma P_\sigma}^2}{(1-\nt{E_\sigma P_\sigma})^2}
 \right)^{1/2}.
\end{equation}

This is the common bound used in \QXref{Table}{tab:left}.
Chang and Li~\cite[Theorems~3.2--3.3]{ChangLi11} refine the estimates
for the two outputs separately. For $Q_\sigma$ they rescale the
perturbed block by a positive scalar before applying the estimate.
For $R_\sigma$ they use the singular values of $(I+E_\sigma)Q_\sigma$.
We compare these refinements in \QXref{Example}{ex:paircontrast}
and \QXref{Section}{sec:left}, respectively.

For $E=0$, $XFX^{-1}$ has blocks $R_\sigma F_\sigma R_\sigma^{-1}$.
Under $\kappa_2(A_\sigma)\nF{F_\sigma}<\sqrt{3/2}-1$ the one-sided
bounds of Chang and Li~\cite[Theorem~3.4]{ChangLi11} apply to that
block. Their bounds for $\nF{\Delta Q_\sigma}$ combine by
\eqref{eq:blocktransfer}. A bound on
$\nF{\Delta R_\sigma}/\nt{R_\sigma}$ controls a different quantity
from $\nF{\Delta R_\sigma R_\sigma^{-1}}$. In fact,
\[
 \frac{\nF{\Delta R_\sigma}}{\nt{R_\sigma}}
 \le \nF{\Delta R_\sigma R_\sigma^{-1}}
 \le \kappa_2(R_\sigma)\frac{\nF{\Delta R_\sigma}}{\nt{R_\sigma}}.
\]
The smaller root in the proof of that theorem bounds the normalized change directly.
With $z_\sigma=\kappa_2(A_\sigma)\nF{F_\sigma}$ and
$b(z)=(1-\sqrt{1-4z-2z^2})/\sqrt2$, we have $\nF{\Delta R_\sigma R_\sigma^{-1}}\le b(z_\sigma)$.
For $\omega=\kappa_2(X)\nF F<\sqrt{3/2}-1$ this yields
\[
 \nF{\Delta XX^{-1}}\le
 \left(\sum_\sigma b(z_\sigma)^2\right)^{1/2}\le b(\omega).
\]
Indeed, $\kappa_2(A_\sigma)\le\kappa_2(A)=\kappa_2(X)$, so
$\sum_\sigma z_\sigma^2\le\omega^2$. The quotient
$b(z)/z=\sqrt2(2+z)/(1+\sqrt{1-4z-2z^2})$ increases for
$0<z<\sqrt{3/2}-1$, and $b(0)=0$. This recovers
\eqref{eq:R-weakY} from the one-sided $QR$ analysis.

The leading term for the orthogonal factor in
Chang and Li~\cite[Theorem~3.4]{ChangLi11} omits the last column of each block
multiplier. For even $n$ these two columns arise from the same
reflected pair of middle columns. For odd $n$ the central singleton
ends the positive block, and the pair ending the negative block also
contributes to the penultimate positive column. This accounts for
the column set $\cJ$ in \eqref{eq:R-weakQ}.

The cone operator has the same block interpretation. Let
$\operatorname{up}$ retain the strict upper triangle and half the
diagonal. For a centrosymmetric $C$ with blocks $C_\pm$,
\[
 U_n^T\upx(C)U_n
 =\diag\big(\operatorname{up}(C_+),\operatorname{up}(C_-)\big).
\]
Indeed, the cone mask is constant on each product of a reflected
row pair and a reflected column pair. It has weight one, one half,
or zero according as the row orbit precedes, matches, or follows
the column orbit. The odd central singleton belongs only to the
positive block. The mask therefore commutes with the change of
basis within each orbit.

The way the block derivatives combine depends on which inputs
can vary independently. For one output, independent left and right
inputs give a horizontal
concatenation $[\,J_L\ J_R\,]$. For a single input $h$ driving both
blocks, the derivative has block rows $K_+$ and $K_-$. In orthonormal
coordinates the squared norms are, respectively,
\[
 \lambda_{\max}(J_LJ_L^T+J_RJ_R^T),\qquad
 \lambda_{\max}(K_+^TK_++K_-^TK_-).
\]
The first expression measures alignment in the output space, as in
\QXref{Corollary}{cor:equalityX}. The second measures alignment in the
parameter space, as in \QXref{Theorem}{thm:pairlap}. Separate norms
discard information about the maximizing directions in both cases.

\subsection{A common Gram equation for the finite bounds}\label{sec:gram}
By \QXref{Lemma}{lem:reduction} it suffices to factor
$G=\widetilde A X^{-1}=(I_m+E)Q(I_n+W)$ with $W$ as in
\eqref{eq:W}. Set $C_G=G^TG-I_n$ and $Y=\Delta X X^{-1}$. In a normalized
factorization $G=(Q+\Delta Q)(I_n+Y)$, the Gram identity and
\QXpart{Lemma}{lem:upx}{(a)} give
\[
 Y=\upx(C_G-Y^TY),\qquad
 \Delta Q(I_n+Y)=G-Q-QY .
\]
The first equation also proves existence. Suppose that
$\nF{\upx(C_G)}\le a_0$ and $2\sqrt2\,a_0<1$. Define
\begin{equation}\label{eq:commonradius}
 r(a_0)=\frac{2a_0}{1+\sqrt{1-2\sqrt2\,a_0}},\qquad
 \Psi_G(Z)=\upx(C_G-Z^TZ),\quad Z\in\Un .
\end{equation}
Write $r=r(a_0)$. The map preserves $\Un$ by reflection symmetry.
On its closed Frobenius ball of radius $r$, \eqref{eq:upx2} gives
\[
 \nF{\Psi_G(Z)}\le a_0+r^2/\sqrt2=r,\qquad
 \nF{\Psi_G(Z)-\Psi_G(V)}\le\sqrt2\,r\,\nF{Z-V}.
\]
The second inequality uses
$Z^TZ-V^TV=Z^T(Z-V)+(Z-V)^TV$.
Since $\sqrt2\,r<1$, the majorant argument of
Konstantinov \emph{et~al.}~\cite{KonstantinovGMP03} and the contraction
principle~\cite{Banach22} give a unique fixed point $Z$ in the ball.
By \QXpart{Lemma}{lem:upx}{(b)} and \QXpart{Lemma}{lem:block}{(ii)},
\[
 (I_n+Z)^T(I_n+Z)=G^TG,\qquad I_n+Z\in\Unp .
\]
Thus $G(I_n+Z)^{-1}$ is centrosymmetric with orthonormal columns.
Uniqueness identifies $Z=Y$ and proves full column rank. In particular,
\[
 \nF{\Delta X}/\nt X\le\nF Y\le r,\qquad
 \nt{(I_n+Y)^{-1}}\le(1-r)^{-1}.
\]
Following the terminology of Farooq \emph{et~al.}~\cite{FarooqKRR25},
we call estimates from the refined matrix equation \emph{weak}
and those from the modified matrix--vector equation \emph{strong}.
The weak estimates bound the terms of the Gram correction separately.
The strong estimates for $Y$ retain the norm of the projected correction
and preserve cancellations in $C_G$. These names describe the derivation.
The ordering of the resulting bounds depends on the data.

\section{Multiplicative perturbation bounds and structured condition numbers}\label{sec:bounds}

In this section $1\le n\le m$, $A\in\R^{m\times n}$ is centrosymmetric with full column rank and has the $QX$ decomposition
$A=QX$ of \boundref{eq:QX}, and $E\in\R^{m\times m}$ and $F\in\R^{n\times n}$ are centrosymmetric. We use the
notation
\[
\Phi=EQ,\qquad M=Q^TEQ=Q^T\Phi,\qquad P_\perp=I_m-QQ^T,
\]
\[
W=XFX^{-1},\qquad \omega=\kappa_2(X)\nF F .
\]
The scalar $\omega$ bounds the size of the conjugated right perturbation $W$. Put $Y=\Delta XX^{-1}$. By \boundref{eq:norms}, $\nt W\le\nF W\le\omega$. The matrices
$\Phi$, $M$, $W$ are centrosymmetric, and $Y\in\Un$ by \QXpart{Lemma}{lem:block}{(i)} whenever $X+\Delta X\in\Un$.
In first-order inequalities, $\lesssim$ permits an additive remainder
$O((\nF E+\nF F)^2)$ for fixed $A$ as the perturbations tend to zero.

\subsection{Left multiplicative perturbations}\label{sec:left}

Let
\begin{equation}\label{eq:Lpert}
\widetilde A=(I_m+E)A=(Q+\Delta Q)(X+\Delta X)
\end{equation}
denote the normalized factorization when it exists. We first bound
the terms of the Gram correction separately.

\begin{theorem}\label{thm:L-weak}
If
\begin{equation}\label{eq:L-weak-cond}
\beta_L:=2\nF M+\nt\Phi\nF\Phi<\frac12,
\end{equation}
then $(I_m+E)A$ has a unique $QX$ decomposition \boundref{eq:Lpert}, and
\begin{align}
\frac{\nF{\Delta X}}{\nt X}\le\nF{\Delta XX^{-1}}&\le\frac1{\sqrt2}\Big(1-\sqrt{1-2\beta_L}\Big)=:y_L<\frac1{\sqrt2},
\label{eq:L-weakX}\\
\nF{\Delta Q}&\le\frac{\Big[\Big(\sqrt2\,\nF{M_\cJ}+\frac1{\sqrt2}\big(\nt\Phi\nF\Phi+y_L^2\big)\Big)^2
+\nF{P_\perp\Phi}^2\Big]^{1/2}}{1-y_L}. \label{eq:L-weakQ}
\end{align}
\end{theorem}

\begin{proof}
Here $G=Q+\Phi$ and $C_G=M+M^T+\Phi^T\Phi$.
By \eqref{eq:upx2}--\eqref{eq:upx3},
$\nF{\upx(C_G)}\le\beta_L/\sqrt2$. Taking
$a_0=\beta_L/\sqrt2$ in \eqref{eq:commonradius} gives
$r(a_0)=y_L$, proving existence and \eqref{eq:L-weakX}.
The identities in \QXref{Section}{sec:gram} specialize to
\begin{equation}\label{eq:L3}
 Y=\upx(M+M^T)+\upx(\Phi^T\Phi-Y^TY)
\end{equation}
and
\begin{equation}\label{eq:L6}
 \Delta Q(I_n+Y)=\Phi-QY .
\end{equation}
Projecting \eqref{eq:L6} onto the range of $Q$ and its orthogonal
complement and using \QXpart{Lemma}{lem:upx}{(c)} gives
\begin{align}
 Q^T\Delta Q(I_n+Y)&=\lowx(M)-\lowx(M)^T
              -\upx(\Phi^T\Phi-Y^TY),\label{eq:L7}\\
 P_\perp\Delta Q(I_n+Y)&=P_\perp\Phi .\label{eq:L8}
\end{align}
By \eqref{eq:lowxJ} with $D_n=I_n$, the skew term has norm at most
$\sqrt2\,\nF{M_\cJ}$. The projected quadratic term has norm at most
$(\nt\Phi\nF\Phi+y_L^2)/\sqrt2$ by \eqref{eq:upx2}.
Adding the squared bounds for the two orthogonal components and
using $\nt{(I_n+Y)^{-1}}\le(1-y_L)^{-1}$ gives \eqref{eq:L-weakQ}.
\end{proof}

\begin{remark}\label{rem:L-simple}
Since $\nF M\le\nF\Phi$ and $\nt\Phi\le\nF\Phi$, the condition \boundref{eq:L-weak-cond} holds if
$\nF\Phi<\sqrt{3/2}-1$, and then \boundref{eq:L-weakX} and \boundref{eq:L-weakQ} give
\[
\nF{\Delta XX^{-1}}\le\frac{\sqrt2\,(2+\nF\Phi)\nF\Phi}{1+\sqrt{1-4\nF\Phi-2\nF\Phi^2}}\le(\sqrt2+\sqrt3)\,\nF\Phi,
\]
\[
\nF{\Delta Q}\le(2+\sqrt2)\Big(\sqrt2+\frac{1+(\sqrt2+\sqrt3)^2}{\sqrt2}\nF\Phi\Big)\nF\Phi .
\]
 If $\Phi=0$, the factors are unchanged.
For $\nF\Phi>0$, the second inequality for $\Delta XX^{-1}$ holds because the middle expression divided by $\nF\Phi$ increases with
$\nF\Phi$ and equals $\sqrt2+\sqrt3$ at $\nF\Phi=\sqrt{3/2}-1$. For $\Delta Q$ we used $2\nF{M_\cJ}^2+
\nF{P_\perp\Phi}^2\le2\nF\Phi^2$ and $1/(1-y_L)<2+\sqrt2$.
\end{remark}

\begin{remark}\label{rem:L-first}
Neglecting the higher-order terms in \boundref{eq:L3}, \boundref{eq:L7} and \boundref{eq:L8}, we obtain the first-order
perturbation bounds
\begin{align}
\frac{\nF{\Delta X}}{\nt X}\le\nF{\Delta XX^{-1}}&\lesssim\nF{\upx\big(M+M^T\big)}\le\sqrt2\,\nF\Phi,
\label{eq:L-firstX}\\
\nF{\Delta Q}&\lesssim\Big(2\nF{M_\cJ}^2+\nF{P_\perp\Phi}^2\Big)^{1/2}\le\sqrt2\,\nF\Phi. \label{eq:L-firstQ}
\end{align}
Only the symmetric part of $Q^TEQ$ changes $X$ to first order, and if $I_m+E=\gamma I_m$ with $\gamma>0$, then
$\Delta Q=0$ exactly, since $\gamma A=Q(\gamma X)$.
\end{remark}

For $n\ge3$ both constants $\sqrt2$ in \boundref{eq:L-firstX} and \boundref{eq:L-firstQ} are
attained, as shown in \QXref{Theorem}{thm:condL} below.

In the modified matrix-vector formulation of Li and Wei~\cite{LiWei15},
the linear and quadratic terms in \eqref{eq:L3} use the matrices
\begin{align}
G_L&=\Mxvec\Mupx\big[(I_n\otimes Q^T)+(Q^T\otimes I_n)\Pi_{m,n}\big], \label{eq:GL}\\
G_{QL}&=I_{mn}-(I_n\otimes Q)\Mupx\big[(I_n\otimes Q^T)+(Q^T\otimes I_n)\Pi_{m,n}\big], \notag\\
H_L&=\Mxvec\Mupx . \notag
\end{align}
Here $G_L$ is $\tau\times mn$, $G_{QL}$ is $mn\times mn$ and
$H_L$ is $\tau\times n^2$. The matrices $G_L$ and $G_{QL}$ map $\vecop(\Phi)$ to the linear terms in $\xvec(Y)$ and $\vecop(\Delta Q)$, respectively. The operator $H_L$ maps a vectorized Gram correction to its weighted cone entries, as in Farooq \emph{et~al.}~\cite{FarooqKRR25}.

\begin{theorem}\label{thm:L-strong}
Let $\delta_L=\nF\Phi$ and
\[
a_L=\nF{\upx\big(M+M^T+\Phi^T\Phi\big)} .
\]
If $2\sqrt2\,a_L<1$, then $(I_m+E)A$ has a unique $QX$ decomposition \boundref{eq:Lpert}, and
\begin{align}
\frac{\nF{\Delta X}}{\nt X}\le\nF{\Delta XX^{-1}}&\le\frac{2a_L}{1+\sqrt{1-2\sqrt2\,a_L}}=:\rho_L, \label{eq:L-strongX}\\
&\le 2a_L\le 2\Big(\nt{G_L}\delta_L+\frac1{\sqrt2}\nt\Phi\,\delta_L\Big)\le\big(2\sqrt2+\sqrt2\,\delta_L\big)\delta_L .
\notag
\end{align}
\end{theorem}

\begin{proof}
Take $a_0=a_L$ in \eqref{eq:commonradius}, so $r(a_0)=\rho_L$.
In the coordinates of \eqref{eq:GL}, the same fixed point satisfies
\begin{equation}\label{eq:L11}
 Z=\xvec^\dagger\!\left[G_L\vecop(\Phi)
       +H_L\vecop(\Phi^T\Phi-Z^TZ)\right]
   =\upx(C_G-Z^TZ).
\end{equation}
This follows from \eqref{eq:kron} and \eqref{eq:Mops}, since
zero extension recovers the entire cone. For any $V\in\R^{m\times n}$,
$\nt{G_L\vecop(V)}=\nF{\upx(Q^TV+V^TQ)}\le\sqrt2\,\nF V$
by \eqref{eq:upx3}. Thus
$a_L\le\nt{G_L}\delta_L+\nt\Phi\,\delta_L/\sqrt2$ with
$\nt{G_L}\le\sqrt2$, which gives the remaining inequalities.
\end{proof}

\begin{theorem}\label{thm:L-strongQ}
Under the assumptions of \QXref{Theorem}{thm:L-strong},
\begin{equation}\label{eq:L-strongQ}
\begin{split}
\nF{\Delta Q}&\le\frac{\nF{\Phi-Q\upx(M+M^T)}+\frac1{\sqrt2}\big(\nt\Phi\nF\Phi+\rho_L^2\big)}{1-\rho_L}\\
&\le(2+\sqrt2)\Big[\sqrt2\,\delta_L+\frac1{\sqrt2}\big(\nt\Phi\,\delta_L+\rho_L^2\big)\Big],
\end{split}
\end{equation}
where $\nF{\Phi-Q\upx(M+M^T)}=\nt{G_{QL}\vecop(\Phi)}$.
\end{theorem}

\begin{proof}
Substituting \eqref{eq:L3} into \eqref{eq:L6} gives
\[
 \Delta Q(I_n+Y)=\Phi-Q\upx(M+M^T)-Q\upx(\Phi^T\Phi-Y^TY).
\]
The linear term vectorizes to $G_{QL}\vecop(\Phi)$ by \eqref{eq:GL}.
Its norm is at most $\sqrt2\,\delta_L$ by the orthogonal splitting
in \eqref{eq:L7}--\eqref{eq:L8}. Apply \eqref{eq:upx2} to the
last term and use $\nt{(I_n+Y)^{-1}}\le(1-\rho_L)^{-1}<2+\sqrt2$.
\end{proof}

\begingroup
Cancellation in the Gram correction can affect the order of the bound.
Take $A=I_4$, $J=\left[\begin{smallmatrix}0&-1\\1&0\end{smallmatrix}\right]$
and $E=(t/2)\diag(J,-J)$ with $0<|t|<1$. Then $E$ is centrosymmetric,
$E^T=-E$ and $E^TE=t^2I_4/4$. Both blocks have spectral norm $|t|/2$,
so \eqref{eq:CL} gives $c_{\rm CL}=\sqrt2\,|t|/(1-|t|/2)$.
The projected Gram correction here starts at degree two. In fact,
\[
 a_L=t^2/4,\quad \rho_L=t^2/4+O(t^4),\quad
 \nF{\Delta X X^{-1}}=2\big(\sqrt{1+t^2/4}-1\big)=t^2/4+O(t^4).
\]
The last identity follows by taking
$\widetilde X=\sqrt{1+t^2/4}\,I_4$. The ratio $c_{\rm CL}/\rho_L$
is unbounded as $t\to0$. To compare with the refined estimate of
Chang and Li~\cite[Theorem~3.3]{ChangLi11}, put
$d_t=\sqrt{1+t^2/4}-1$. All four singular values across the two
blocks $(I+E_\sigma)Q_\sigma$ equal $1+d_t$. Combining the refined
bounds by \eqref{eq:blocktransfer} gives $2\sqrt2\,d_t/(1-d_t)$.
Dividing by the exact change $2d_t$, the refined bound has limiting
ratio $\sqrt2$, whereas $\rho_L$ has limiting ratio one.
Both estimates capture the quadratic order.
\endgroup

The bounds of \QXref{Theorems}{thm:L-weak}, \ref{thm:L-strong} and \ref{thm:L-strongQ} contain neither $\kappa_2(A)$
nor $\kappa_2(X)$. If the same perturbation is written additively, $\Delta A=EA$, the bounds of Lv and Zheng~\cite{LvZheng22} and
Farooq \emph{et~al.}~\cite{FarooqKRR25} contain $\nt{X^{-1}}\nF{EA}$, which can be larger by a factor of order $\kappa_2(X)$.

\begin{remark}\label{rem:L-gamma}
As in Chang and Li~\cite[Theorem~3.2]{ChangLi11}, a positive
scalar multiple of $B=(I_m+E)Q$ preserves its orthogonal factor.
For full column rank $B$ one may therefore replace $E$ in a bound
for $\Delta Q$ by $E_\gamma=\gamma(I_m+E)-I_m$ whenever the
hypotheses hold. If $\tr(Q^TB)>0$, the choice
$\widehat\gamma=\tr(Q^TB)/\nF B^2$ minimizes $\nF{\gamma B-Q}$
for $\gamma>0$. Otherwise the infimum occurs in the limit
$\gamma\downarrow0$.
\end{remark}

Columnwise backward errors provide a useful application of the left
perturbation estimates. Factoring out a positive diagonal column
scaling isolates the conditioning of the remaining matrix.

\begin{corollary}\label{cor:accuracy}
Let $A=BS$, where $B\in\R^{m\times n}$ is centrosymmetric with full column rank and $S=\diag(s_1,\ldots,s_n)\in\DDn$. Suppose that
$A+\Delta A=\widetilde Q\widetilde X$ is the exact $QX$ decomposition of $A+\Delta A$, where $\Delta A$ is
centrosymmetric and a common relative column error bound $\gamma\ge0$ satisfies
\begin{equation}\label{eq:colwise}
\nt{\Delta A(:,\beta)}\le\gamma\,\nt{A(:,\beta)},\qquad \beta=1,\dots,n .
\end{equation}
If $\eta=\gamma\nF B\nt{B^\dagger}<\sqrt{3/2}-1$, then
\begin{equation}\label{eq:accuracy}
\nF{\widetilde XX^{-1}-I_n}\le(\sqrt2+\sqrt3)\,\eta,\qquad \nF{\widetilde Q-Q}\le10.8\,\eta .
\end{equation}
\end{corollary}

\begin{proof}
Full column rank gives
$(BS)^\dagger=(S^TB^TBS)^{-1}S^TB^T=S^{-1}B^\dagger$.
Also $(R_mAR_n)^\dagger=R_nA^\dagger R_m$ by the four defining
identities. Let $E=\Delta A\,A^\dagger=\Delta A\,S^{-1}B^\dagger$. Then $E$ is centrosymmetric and, since $A^\dagger A=I_n$,
\[
EA=\Delta A,\qquad\text{i.e.,}\qquad A+\Delta A=(I_m+E)A .
\]
By \boundref{eq:colwise}, the $\beta$-th column of $\Delta AS^{-1}$ satisfies
\[
\nt{\Delta A(:,\beta)}/s_\beta\le\gamma\,\nt{A(:,\beta)}/s_\beta=\gamma\,\nt{B(:,\beta)} .
\]
Hence
\[
\nF{EQ}\le\nF E\le\nF{\Delta AS^{-1}}\nt{B^\dagger}\le\gamma\nF B\nt{B^\dagger}=\eta .
\]
Now \QXref{Remark}{rem:L-simple} gives \boundref{eq:accuracy}, where $(2+\sqrt2)\big(\sqrt2+(1+(\sqrt2+\sqrt3)^2)
(\sqrt{3/2}-1)/\sqrt2\big)<10.8$.
\end{proof}

\begin{remark}\label{rem:algorithm}
The algorithm of Steele \emph{et~al.}~\cite{SteeleYW18} computes the Householder $QR$ factorizations of the two blocks $A_\pm$ of
$U_m^TAU_n=\diag(A_+,A_-)$. By Higham~\cite[Theorem~19.4]{Higham02} there exist matrices $\widetilde Q_\pm$ with orthonormal
columns such that $A_\pm+\Delta A_\pm=\widetilde Q_\pm\widehat R_\pm$ and $\nt{\Delta A_\pm(:,\beta)}\le\tilde\gamma
\nt{A_\pm(:,\beta)}$ with $\tilde\gamma=O(mnu)$, where $u$ is the unit roundoff. Then $\Delta A=U_m\diag(\Delta A_+,
\Delta A_-)U_n^T$ is centrosymmetric. A column of $U_n^T$ has either two nonzero entries of modulus $1/\sqrt2$, in the positions of a
column of $A_+$ and of a column of $A_-$, or, for the middle column when $n$ is odd, a single entry $1$. For a reflected pair we obtain
\[
\nt{\Delta A(:,\beta)}^2=\tfrac12\big(\nt{\Delta A_+(:,\beta')}^2+\nt{\Delta A_-(:,\beta'')}^2\big)\le
\tilde\gamma^2\,\nt{A(:,\beta)}^2
\]
for suitable indices $\beta',\beta''$, and $\nt{\Delta A(:,l+1)}=\nt{\Delta A_+(:,l+1)}\le\tilde\gamma\nt{A(:,l+1)}$ for
the middle column when $n$ is odd. Assume exact block formation and reconstruction,
normalize the signs of the triangular factors and suppose
$\tilde\gamma\nF B\nt{B^\dagger}<\sqrt{3/2}-1$. \QXref{Corollary}{cor:accuracy}
then bounds the factors associated with the block backward errors independently of
$S$. The exactly orthonormal factors in this argument can differ from explicitly
formed floating-point factors. A bound for the latter would also have to account
for the formation of the blocks, accumulation of the reflectors and reconstruction.
\end{remark}

\subsection{Right multiplicative perturbations}\label{sec:right}

Let
\begin{equation}\label{eq:Rpert}
\widetilde A=A(I_n+F)=(Q+\Delta Q)(X+\Delta X)
\end{equation}
be the $QX$ decomposition of the perturbed matrix. By \QXref{Lemma}{lem:reduction}, the perturbation acts on the factors
only through $W=XFX^{-1}$. For $D_n\in\DDn$ recall $X_D=D_n^{-1}X$.

\begin{theorem}\label{thm:R-weak}
If
\begin{equation}\label{eq:R-weak-cond}
\omega=\kappa_2(X)\nF F<\sqrt{3/2}-1,
\end{equation}
then $A(I_n+F)$ has the unique decomposition \boundref{eq:Rpert}. With
\[
 y_R=\frac1{\sqrt2}\big(1-\sqrt{1-4\omega-2\omega^2}\big)<\frac1{\sqrt2},
\]
we have
\begin{align}
\nF{\Delta XX^{-1}}&\le y_R, \label{eq:R-weakY}\\
\frac{\nF{\Delta X}}{\nt X}&\le\inf_{D_n\in\DDn}\frac{\sqrt{1+\varsigma_{D_n}^2}+\omega}{1-y_R}\,\kappa_2(D_n^{-1}X)\nF F
\notag\\&\le(\sqrt6+\sqrt3)\inf_{D_n\in\DDn}\sqrt{1+\varsigma_{D_n}^2}\,\kappa_2(D_n^{-1}X)\nF F, \label{eq:R-weakX}\\
\nF{\Delta Q}&\le\frac1{1-y_R}\Big(\sqrt2\inf_{D_n\in\DDn}\sD\nt{D_n^{-1}X}\,\nt{X_{\cJ\cJ}^{-1}(D_n)_{\cJ\cJ}}\,
\nF{F_\cJ}+\frac{\omega^2+y_R^2}{\sqrt2}\Big). \label{eq:R-weakQ}
\end{align}
\end{theorem}

\begin{proof}
For $G=Q(I_n+W)$ the Gram correction is
$W+W^T+W^TW$. Its projected norm is at most
$(2\omega+\omega^2)/\sqrt2$ by \eqref{eq:upx2}--\eqref{eq:upx3}.
Under \eqref{eq:R-weak-cond}, \eqref{eq:commonradius} therefore gives
existence and \eqref{eq:R-weakY}. This agrees with the blockwise
application of Chang and Li~\cite[Theorem~3.4]{ChangLi11} in
\QXref{Section}{sec:qr}. The fixed-point equation reads
\begin{equation}\label{eq:R3}
 Y=\upx(W+W^T)+\upx(W^TW-Y^TY).
\end{equation}
For $D_n\in\DDn$, apply \eqref{eq:LZ1} and \eqref{eq:LZ3} to
the linear part after multiplication by $D_n$ on the right. Since
$W^TD_n=D_n^{-1}(WD_n)^TD_n$, we obtain
\[
 (1-y_R)\nF{YD_n}\le
    \big(\sqrt{1+\sD^2}+\omega\big)\nF{WD_n}.
\]
Use $\Delta X=(YD_n)X_D$ and
$\nF{WD_n}\le\nt X\nF F\nt{X^{-1}D_n}$, then minimize over $D_n$.
The second inequality in \eqref{eq:R-weakX} follows from
$(1+\omega)/(1-y_R)\le\sqrt{3/2}(2+\sqrt2)=\sqrt6+\sqrt3$.

The equation for the orthogonal factor gives
\begin{equation}\label{eq:R8}
 \Delta Q=Q(W-Y)(I_n+Y)^{-1},\qquad
 \nF{\Delta Q}=\nF{(W-Y)(I_n+Y)^{-1}}.
\end{equation}
By \eqref{eq:R3}, $W-Y$ is $\lowx(W)-\lowx(W)^T$ up to a term
of norm at most $(\omega^2+y_R^2)/\sqrt2$.
For $W_D=D_n^{-1}WD_n=X_DFX_D^{-1}$, the scaling identities
\eqref{eq:LZ2} and \eqref{eq:lowxJ} give
\[
 \nF{\lowx(W)-\lowx(W)^T}\le\sqrt2\,\sD\,\nF{(W_D)_\cJ}.
\]
By \QXpart{Lemma}{lem:block}{(iii)}, the columns $\cJ$ of $X_D^{-1}$
vanish outside rows $\cJ$. Hence
$(W_D)_\cJ=X_D F_\cJ X_{\cJ\cJ}^{-1}(D_n)_{\cJ\cJ}$.
Taking norms, using $\nt{(I_n+Y)^{-1}}\le(1-y_R)^{-1}$ and
taking the infimum gives \eqref{eq:R-weakQ}.
\end{proof}

\begin{remark}\label{rem:R-first}
Neglecting the higher-order terms, we obtain the first-order perturbation bounds
\begin{align}
\frac{\nF{\Delta X}}{\nt X}&\lesssim\inf_{D_n\in\DDn}\sqrt{1+\varsigma_{D_n}^2}\,\kappa_2(D_n^{-1}X)\,\nF F,
\notag\\
\nF{\Delta Q}&\lesssim\nF{\lowx(W)-\lowx(W)^T}\notag\\
&\le\sqrt2\inf_{D_n\in\DDn}\sD\,\nt{D_n^{-1}X}\,\nt{X_{\cJ\cJ}^{-1}(D_n)_{\cJ\cJ}}\,\nF{F_\cJ}. \label{eq:R-firstQ}
\end{align}
For even $n$, inserting $\Delta A=AF$ in the additive comparison
and using $\nF{AF}\le\nt A\nF F$ gives the same scaling dependence
\cite{LvZheng22}. For the related triangular case see
Chang and Li~\cite[Remark~3.5]{ChangLi11}.
In the bound for $Q$, the ratio $\sD$ can be small if the diagonal
weights decrease sufficiently rapidly from the outside towards the centre.
Reversing the grading can make that ratio large.
\end{remark}

\begin{corollary}\label{cor:R-diag}
If $I_n+F\in\Unp$, in particular if $F$ is diagonal and centrosymmetric with $\nt F<1$, then
\[
\widetilde Q=Q,\qquad \widetilde X=X(I_n+F).
\]
\end{corollary}

\begin{proof}
We have $A(I_n+F)=Q\,\big(X(I_n+F)\big)$, and $X(I_n+F)\in\Unp$ by \QXpart{Lemma}{lem:block}{(i)}. By
\QXref{Lemma}{lem:unique} this is the $QX$ decomposition of $A(I_n+F)$.
\end{proof}

To bound $\Delta X$ directly, we retain the linear dependence on $F$
before estimating the quadratic terms.

Let $G_R$ and $G_{QR}$ describe the linear changes in $X$ and in the coordinates of $Q$, respectively. Define $H_X$ for Gram corrections and $H_X^s$ for the same corrections after symmetrization.
\begin{align*}
G_R&=\Mxvec(X^T\otimes I_n)\Mupx\big[(X^{-T}\otimes X)+(X\otimes X^{-T})\Pi_{n,n}\big],\\
G_{QR}&=(I_{n^2}-\Mupx)(X^{-T}\otimes X)-\Mupx(X\otimes X^{-T})\Pi_{n,n},\\
H_X&=\Mxvec(X^T\otimes I_n)\Mupx(X^{-T}\otimes X^{-T}),\qquad H_X^{s}=H_X\cdot\tfrac12\big(I_{n^2}+\Pi_{n,n}\big).
\end{align*}
The matrices $G_R,H_X,H_X^s$ have size $\tau\times n^2$.
The matrix $G_{QR}$ has size $n^2\times n^2$ because it gives the
coordinates $Q^T\Delta Q$ to first order. Left multiplication by $Q$
restores an $m\times n$ change.
The matrix $H_X$ is that of Farooq \emph{et~al.}~\cite{FarooqKRR25}, and $H_X^{s}$ is its composition with the orthogonal projection onto symmetric arguments, which is all
that is needed below. In particular, $\nt{H_X^{s}}\le\nt{H_X}$. By \boundref{eq:Mops} and \boundref{eq:kron},
$\nt{G_R\vecop(F)}=\nF{\upx(W+W^T)X}$ and $\nt{G_{QR}\vecop(F)}=\nF{W-\upx(W+W^T)}$.

\begin{theorem}\label{thm:R-strong}
Let $h=\nt{H_X^{s}}$ and
\begin{equation}\label{eq:cR}
c_R=\nF{\upx(W+W^T)X}+h\,\nt{XF}\nF{XF}.
\end{equation}
If $\nt F<1$ and $4h\,c_R<1$, then $A(I_n+F)$ has a unique $QX$ decomposition \boundref{eq:Rpert}, and
\begin{equation}\label{eq:R-strongX}
\nF{\Delta X}\le\frac{2c_R}{1+\sqrt{1-4h\,c_R}}=:\rho_R\le2c_R\le2\big(\nt{G_R}\nF F+h\,\nt X^2\nF F^2\big).
\end{equation}
\end{theorem}

\begin{proof}
Since $\nt F<1$, $A(I_n+tF)$ has full column rank for
$0\le t\le1$. Multiply \eqref{eq:R3} by $X$ on the right and use
$W=XF X^{-1}$, $Y=\Delta X X^{-1}$. The term inside the
congruence by $X^{-1}$ is symmetric, so \eqref{eq:kron} and
\eqref{eq:Mprop} give, at $t=1$,
\begin{equation}\label{eq:R15}
 \Delta X=\xvec^\dagger\!\left[G_R\vecop(F)+
 H_X^s\vecop\big((XF)^T(XF)-\Delta X^T\Delta X\big)\right].
\end{equation}
Here zero extension is exact because the masked matrix times $X$
belongs to $\Un$. Replacing $F$ by $tF$ multiplies the two data terms
by $t$ and $t^2$, respectively. Since
$\nF{(XF)^T(XF)}\le\nt{XF}\nF{XF}$, the continuous function
$u(t)=\nF{\Delta X(t)}$ satisfies $u(0)=0$ and
$u(t)\le c_R+h u(t)^2$.
For $h>0$ the condition $4hc_R<1$ separates the roots of
$hu^2-u+c_R=0$. Continuity keeps $u(t)$ below or at the smaller
root $\rho_R$. For $h=0$ the inequality gives $\rho_R=c_R$
directly. The last estimate in \eqref{eq:R-strongX} follows from
$\nt{XF}\nF{XF}\le\nt X^2\nF F^2$ and the definition of $G_R$.
\end{proof}

\begin{theorem}\label{thm:R-strongY}
Let $a_R=\nF{\upx(W+W^T+W^TW)}$. If $2\sqrt2\,a_R<1$, then $A(I_n+F)$ has a unique $QX$ decomposition
\boundref{eq:Rpert}, and
\begin{align}
\nF{\Delta XX^{-1}}&\le\frac{2a_R}{1+\sqrt{1-2\sqrt2\,a_R}}=:\tilde\rho_R, \label{eq:R-strongY}\\
\nF{\Delta Q}&\le\frac{\nF{W-\upx(W+W^T)}+\frac1{\sqrt2}\big(\nt W\nF W+\tilde\rho_R^2\big)}{1-\tilde\rho_R}.
\label{eq:R-strongQ}
\end{align}
\end{theorem}

\begin{proof}
First apply \QXref{Theorems}{thm:L-strong} and \ref{thm:L-strongQ} to
$A=Q=X=I_n$ with $E=W$. Here $\Phi=M=W$ and $a_L=a_R$, so
$I_n+W=\check Q\check X$ exists and $I_n+F=X^{-1}(I_n+W)X$ is nonsingular.
\QXref{Lemma}{lem:reduction} now gives $Y=\check X-I_n$ and
$\Delta Q=Q(\check Q-I_n)$. Since $\nF{\Delta Q}=\nF{\check Q-I_n}$,
the two estimates give \boundref{eq:R-strongY} and \boundref{eq:R-strongQ}.
\end{proof}

\subsection{Two-sided multiplicative perturbations}\label{sec:two}

Let
\begin{equation}\label{eq:Tpert}
\widetilde A=(I_m+E)A(I_n+F)=(Q+\Delta Q)(X+\Delta X)
\end{equation}
denote the normalized factorization. Define
\[
C=M+M^T+\Phi^T\Phi=Q^T(E+E^T+E^TE)Q,\qquad K=M+W,
\]
and define the full Gram correction $S$ and its terms of degree at least two, $S_2$, by
\[
\begin{aligned}
S&=(I_n+W)^T(I_n+C)(I_n+W)-I_n=K+K^T+S_2,\\
S_2&=\Phi^T\Phi+W^TW+CW+W^TC+W^TCW .
\end{aligned}
\]
The matrices $C$, $S$ and $S_2$ are symmetric and centrosymmetric. Put
$c=2\nt M+\nt\Phi^2\ge\nt C$ and $s=\nt\Phi\nF\Phi+\omega^2+2c\,\omega+c\,\omega^2$.
By \boundref{eq:norms},
\begin{equation}\label{eq:S2}
\nF{S_2}\le s':=\nt\Phi\nF\Phi+\nt W\nF W+2\nt C\nF W+\nt C\nt W\nF W\le s .
\end{equation}

For $G=(Q+\Phi)(I_n+W)$ we have $G^TG-I_n=S$. Thus, whenever
\eqref{eq:Tpert} exists, the common Gram equation gives
\begin{equation}\label{eq:T3}
Y=\upx\big(K+K^T\big)+\upx(S_2)-\upx\big(Y^TY\big).
\end{equation}
Moreover, $G=Q+\Phi+QW+\Phi W$ and $G=(Q+\Delta Q)(I_n+Y)$, which gives
\begin{equation}\label{eq:T6}
\Delta Q\,(I_n+Y)=\Phi+QW+\Phi W-QY .
\end{equation}

\begin{theorem}\label{thm:T-weak}
For $D_n\in\DDn$ put $r_D=\nt X\nF F\nt{X^{-1}D_n}$ and define
\[
N_D=\sqrt{1+\varsigma_{D_n}^2}\big(\nF{MD_n}+r_{D}\big)+\nt\Phi\nF{\Phi D_n}+(\omega+c+c\,\omega)r_{D}
+\omega\nF{CD_n},
\]
and
\[
\theta=\sqrt2\,\nF{M_\cJ}+\sqrt2\inf_{D_n\in\DDn}\sD\nt{D_n^{-1}X}\,\nt{X_{\cJ\cJ}^{-1}(D_n)_{\cJ\cJ}}\,\nF{F_\cJ}.
\]
If
\begin{equation}\label{eq:T-weak-cond}
\beta:=2\nF M+2\omega+s<\frac12,
\end{equation}
then $(I_m+E)A(I_n+F)$ has a unique $QX$ decomposition \boundref{eq:Tpert}, and
\begin{align}
\frac{\nF{\Delta X}}{\nt X}\le\nF{\Delta XX^{-1}}&\le\frac1{\sqrt2}\Big(1-\sqrt{1-2\beta}\Big)=:y<\frac1{\sqrt2},
\label{eq:T-weakY}\\
\frac{\nF{\Delta X}}{\nt X}&\le\inf_{D_n\in\DDn}\frac{\nt{D_n^{-1}X}}{\nt X}\cdot\frac{N_D}{1-y},
\label{eq:T-weakX}\\
\nF{\Delta Q}&\le\frac1{1-y}\Big[\Big(\theta+\nF M\omega+\frac{s+y^2}{\sqrt2}\Big)^2
+(1+\omega)^2\nF{P_\perp\Phi}^2\Big]^{1/2}. \label{eq:T-weakQ}
\end{align}
\end{theorem}

\begin{proof}
By \eqref{eq:S2} and \eqref{eq:upx2}--\eqref{eq:upx3},
\[
 \nF{\upx(S)}\le\sqrt2\,(\nF M+\omega)+s/\sqrt2=\beta/\sqrt2 .
\]
Taking $a_0=\beta/\sqrt2$ in \eqref{eq:commonradius} proves
existence and \eqref{eq:T-weakY}. Applying \eqref{eq:LZ3} to
\eqref{eq:T3} as in \QXref{Theorem}{thm:R-weak} gives
\[
 (1-y)\nF{YD_n}\le\sqrt{1+\sD^2}\,\nF{KD_n}+\nF{S_2D_n}.
\]
Since $\nF{WD_n}\le r_D$ and $\nt C\le c$, the expansion of $S_2$
yields
\[
\begin{aligned}
 \nF{KD_n}&\le\nF{MD_n}+r_D,\\
 \nF{S_2D_n}&\le\nt\Phi\nF{\Phi D_n}+(\omega+c+c\omega)r_D
                +\omega\nF{CD_n}.
\end{aligned}
\]
Use $\Delta X=(YD_n)X_D$ and minimize to obtain \eqref{eq:T-weakX}.

Projecting \eqref{eq:T6} and substituting \eqref{eq:T3} gives
\[
\begin{aligned}
 Q^T\Delta Q(I_n+Y)
   &=\lowx(K)-\lowx(K)^T+MW-\upx(S_2-Y^TY),\\
 P_\perp\Delta Q(I_n+Y)&=P_\perp\Phi(I_n+W).
\end{aligned}
\]
The skew bounds for $M$ and $W$ in the proofs of
\QXref{Theorems}{thm:L-weak} and~\ref{thm:R-weak} sum to $\theta$.
The remaining terms in the first row have combined norm at most
$\nF M\omega+(s+y^2)/\sqrt2$. The second row has norm at most
$(1+\omega)\nF{P_\perp\Phi}$. Combining these orthogonal components
and using $\nt{(I_n+Y)^{-1}}\le(1-y)^{-1}$ proves \eqref{eq:T-weakQ}.
\end{proof}

The preceding argument bounds the contributions of $M$ and $W$
separately. Keeping their sum inside the projection gives the following
estimate.

\begin{theorem}\label{thm:T-strong}
Let $a=\nF{\upx(S)}$. If $2\sqrt2\,a<1$, then $(I_m+E)A(I_n+F)$ has a unique $QX$ decomposition \boundref{eq:Tpert},
and
\begin{align}
\frac{\nF{\Delta X}}{\nt X}\le\nF{\Delta XX^{-1}}&\le\frac{2a}{1+\sqrt{1-2\sqrt2\,a}}=:\rho, \label{eq:T-strongY}\\
\nF{\Delta Q}&\le\frac1{1-\rho}\Big(\nF{\Phi+QW-Q\upx(K+K^T)}+\nt\Phi\nF W\notag\\
&\hspace{6.5em}+\frac{s'+\rho^2}{\sqrt2}\Big).
\label{eq:T-strongQ}
\end{align}
\end{theorem}

\begin{proof}
The fixed-point equation for the full Gram correction is
\begin{equation}\label{eq:T11}
 Z=\Psi_G(Z)=\upx(S-Z^TZ),\qquad Z\in\Un.
\end{equation}
With $a_0=a$ in \eqref{eq:commonradius}, its solution in the ball
of radius $\rho$ is $Y$. This proves existence and
\eqref{eq:T-strongY}. Inserting \eqref{eq:T3} into \eqref{eq:T6}
now gives
\[
 \Delta Q(I_n+Y)=
 \big[\Phi+QW-Q\upx(K+K^T)\big]+\Phi W-Q\upx(S_2-Y^TY).
\]
Retain the linear term in brackets. Bound the other terms by
$\nt\Phi\nF W$ and $(s'+\rho^2)/\sqrt2$ using \eqref{eq:S2}
and \eqref{eq:upx2}. Multiplication by $(I_n+Y)^{-1}$ gives
\eqref{eq:T-strongQ}.
\end{proof}

The following reductions concern the weak and normalized strong bounds.

\begin{corollary}\label{cor:T-reduce}
If $F=0$, then \QXref{Theorem}{thm:T-weak} gives \boundref{eq:L-weak-cond}, \boundref{eq:L-weakX} and \boundref{eq:L-weakQ}, and
\QXref{Theorem}{thm:T-strong} gives the principal bounds of \QXref{Theorems}{thm:L-strong} and \ref{thm:L-strongQ}. If $E=0$, then
\QXref{Theorem}{thm:T-weak} gives \boundref{eq:R-weak-cond}, \boundref{eq:R-weakY}, the first inequality in \boundref{eq:R-weakX}
and \boundref{eq:R-weakQ}, and \QXref{Theorem}{thm:T-strong} gives \QXref{Theorem}{thm:R-strongY}.
\end{corollary}

\begin{proof}
For $F=0$, $K=M$, $S=C$ and $s=s'=\nt\Phi\nF\Phi$, so
$\beta=\beta_L$ and $a=a_L$. For $E=0$, $K=W$, $S=W+W^T+W^TW$,
$s=\omega^2$ and $s'=\nt W\nF W$. Thus $\beta=2\omega+\omega^2$
and $a=a_R$. In the scaled estimate use
$r_D\nt{X_D}/\nt X=\kappa_2(X_D)\nF F$ and in the orthogonal
estimate use $\nF{QV}=\nF V$.
\end{proof}

\begin{corollary}\label{cor:T-first}
To first order,
\begin{align*}
\nF{\Delta XX^{-1}}&\lesssim\nF{\upx\big(M+M^T+W+W^T\big)}\le\sqrt2\,\big(\nF\Phi+\nF W\big),\\
\nF{\Delta Q}&\lesssim\Big[\nF{P_\perp\Phi}^2+\big(\sqrt2\,\nF{M_\cJ}+\nF{\lowx(W)-\lowx(W)^T}\big)^2\Big]^{1/2}.
\end{align*}
\end{corollary}

\begin{proof}
The first bound is the linear part of \boundref{eq:T-strongY}, by \boundref{eq:upx3}. For the second, $\Phi=QM+P_\perp\Phi$
and \QXpart{Lemma}{lem:upx}{(c)} give
\[
 \Phi+QW-Q\upx(K+K^T)
 =P_\perp\Phi+Q\big(\lowx(K)-\lowx(K)^T\big).
\]
The two terms are orthogonal. Split the skew term at $K=M+W$,
use the triangle inequality, and apply \boundref{eq:lowxJ}
with $D_n=I_n$ to the $M$ term. The uniform remainder is justified
in \QXref{Lemma}{lem:linear}.
\end{proof}

\QXref{Corollary}{cor:T-first} shows that the left part of the perturbation contributes independently of the
conditioning of $X$, whereas the right part contributes through $W=XFX^{-1}$.

\begin{corollary}\label{cor:T-diag}
If $I_n+F\in\Unp$, in particular if $F$ is diagonal and centrosymmetric with $\nt F<1$, and $(I_m+E)A=\widehat Q\,
\widehat X_L$ is the $QX$ decomposition of the left-perturbed matrix, then
\[
\widetilde Q=\widehat Q,\qquad \widetilde X=\widehat X_L(I_n+F).
\]
Under the respective hypotheses of \QXref{Theorems}{thm:L-weak} and \ref{thm:L-strongQ},
their bounds on $\Delta Q$ do not depend
on $F$, and if $2\sqrt2\,a_L<1$, then $\nF{\Delta XX^{-1}}\le\rho_L+(1+\rho_L)\nF W$.
\end{corollary}

\begin{proof}
We have $(I_m+E)A(I_n+F)=\widehat Q\,\big(\widehat X_L(I_n+F)\big)$ with $\widehat X_L(I_n+F)\in\Unp$ by
\QXpart{Lemma}{lem:block}{(i)}, and \QXref{Lemma}{lem:unique} gives the first statement. Writing $\widehat X_L=(I_n+Y_L)X$, we
have $\widetilde XX^{-1}-I_n=(I_n+Y_L)(I_n+W)-I_n=Y_L+(I_n+Y_L)W$, and \boundref{eq:L-strongX} gives the last bound.
\end{proof}

\begin{remark}\label{rem:T-compose}
Assume both one-sided tests hold at the corresponding steps. If $(I_m+E)A$ has the factors
$\widehat Q,\widehat X_L$, then \QXref{Theorem}{thm:R-strongY} applied to $\widehat Q\widehat X_L(I_n+F)$ gives
\[
 \nF{\Delta XX^{-1}}\le\rho_L+\tilde\rho_R+\rho_L\tilde\rho_R ,
\]
where $\tilde\rho_R$ is computed with
$\widehat X_LF\widehat X_L^{-1}$. The simultaneous bounds use only $E,F,Q,X$.
Indeed, if $Y_L=\widehat X_L X^{-1}-I_n$ and
$Y_{R|L}=\widetilde X\widehat X_L^{-1}-I_n$, then
$Y=Y_L+Y_{R|L}+Y_{R|L}Y_L$. The product order follows from
$\widetilde X X^{-1}=(I_n+Y_{R|L})(I_n+Y_L)$.
\QXref{Example}{ex:two} compares the two estimates.
\end{remark}

\subsection{One-sided and joint condition numbers}\label{sec:cond}

We now ask which perturbations attain the first-order bounds. We
restrict the derivatives to centrosymmetric multipliers
\cite{HighamHigham92} and take their induced norms
\cite[Section~3.1]{Higham08}. The distinction between $Q$ and $Y$
is already visible in the range of the left derivative. It can
match every right-induced infinitesimal rotation of $Q$ at maximal
left gain. For $Y$, matching a direction can cost some of that gain.

For a positive integer $r$ let $\mathcal C_r=\{D\in\R^{r\times r}:R_rDR_r=D\}$.
The multiplicative suprema in this subsection use these real linear spaces. For $E\in\mathcal C_m$
and $F\in\mathcal C_n$ put $d(E,F)=(\nF E^2+\nF F^2)^{1/2}$. We write
$Y=\Delta XX^{-1}$ as before. The change in $Q$ is absolute, while $Y$
is invariant under simultaneous postmultiplication of $X$ and $\widetilde X$
by the same positive centrosymmetric diagonal matrix. Indeed,
$(\widetilde XD-XD)(XD)^{-1}=Y$.

Let $\mathcal L$ retain precisely the entries in $\Omega_-$, setting all
other entries to zero. In particular, $\mathcal L$ omits both diagonals,
whereas $\lowx$ retains half of each diagonal entry. For $C\in\mathcal C_n$ put
\[
 \mathcal H(C)=\upx(C+C^T),\qquad
 \mathcal S(C)=\mathcal L(C)-\mathcal L(C)^T .
\]
On the antidiagonal centrosymmetry implies $c_{i,n+1-i}=c_{n+1-i,i}$.
Checking the two diagonals and the two strict regions separately gives
$C=\mathcal H(C)+\mathcal S(C)$.

\begin{lemma}[Linearization of the normalized factors]\label{lem:linear}
Set $M=Q^TEQ$, $W=XFX^{-1}$, $K=M+W$ and $P_\perp=I_m-QQ^T$.
Uniformly as $d=d(E,F)\to0$,
\begin{align}
 Y&=\mathcal H(K)+O(d^2),\label{eq:linearX}\\
 \Delta Q&=P_\perp EQ+Q\mathcal S(K)+O(d^2).\label{eq:linearQ}
\end{align}
The remainders are measured in the Frobenius norm for fixed $A$.
\end{lemma}
\begin{proof}
For a direct uniform estimate put
$u=(1+\nF X\nF{X^{-1}})d$ and suppose $u\le1/100$.
Both $\nF E$ and $\nF W$ are at most $u$. Write
$D_0=EQ+QW+EQW$, $B_0=Q^TEQW$. Then
$\nF{D_0}\le3u$, $\nF{B_0}\le u^2$, $\nF K\le2u$, and
\[
 S=K+K^T+R_0,\qquad
 R_0=B_0+B_0^T+D_0^TD_0,\qquad \nF{R_0}\le11u^2.
\]
In particular $a=\nF{\upx(S)}\le7u$. Thus
$2\sqrt2\,a<1$ and \QXref{Theorem}{thm:T-strong} gives
$\nF Y\le2a\le14u$. Since $Q+D_0=\widetilde Q(I_n+Y)$,
we obtain $\nF{\Delta Q}\le\nF{D_0}+\nF Y\le17u$.
By \boundref{eq:T3},
\[
 \nF{Y-\mathcal H(K)}
 \le\nF{R_0}+\nF Y^2\le207u^2.
\]
Finally, $EQ+QW-Q\mathcal H(K)=P_\perp EQ+Q\mathcal S(K)$.
Subtracting this linear term in \boundref{eq:T6} bounds the
remaining norm by
$\nF{EQW}+\nF{Y-\mathcal H(K)}+\nF{\Delta Q}\nF Y
 \le446u^2$. Both bounds are uniform on the stated ball.
\end{proof}

To pass to the suprema below, let $L$ denote either derivative
on the relevant input space. On the ball of radius $\varepsilon$
the reverse triangle inequality bounds the difference of the two
output norms by $C\varepsilon^2$, with $C$ independent of direction.
The supremum of $\nF{L(h)}$ on this ball is
$\varepsilon\|L\|$ by homogeneity and compactness. After division
by $\varepsilon>0$ the scaled supremum differs from $\|L\|$ by
at most $C\varepsilon$. This also covers a zero derivative.

\begin{qxdefinition}\label{def:left}
For $E\in\mathcal C_m$, write
$(I_m+E)A=(Q+\Delta Q_L)(X+\Delta X_L)$ in normalized form. Set
\begin{align}
 \kappa_Q^{(L)}(A)&=\lim_{\varepsilon\downarrow0}
 \sup_{\substack{E\in\mathcal C_m\\\nF E\le\varepsilon}}
 \frac{\nF{\Delta Q_L}}{\varepsilon},\nonumber\\
 \kappa_X^{(L)}(A)&=\lim_{\varepsilon\downarrow0}
 \sup_{\substack{E\in\mathcal C_m\\\nF E\le\varepsilon}}
 \frac{\nF{\Delta X_L X^{-1}}}{\varepsilon}.\nonumber
\end{align}
\end{qxdefinition}

\begin{theorem}[Left sensitivities and attaining directions]\label{thm:condL}
For $n\ge3$,
\[
 \kappa_Q^{(L)}(A)=\sqrt2,\qquad \kappa_X^{(L)}(A)=\sqrt2 .
\]
The two maxima can be realized by perturbations supported on the column
space of $Q$, with different directions for the two factors.
\end{theorem}
\begin{proof}
Set $F=0$ in \QXref{Lemma}{lem:linear}. Orthogonality of the two terms
in the derivative of $Q$ and disjointness of the strict regions give
\[
 \nF{P_\perp EQ+Q\mathcal S(M)}^2
 =\nF{P_\perp EQ}^2+2\nF{\mathcal L(M)}^2
 \le 2\nF E^2 .
\]
Here $\nF{P_\perp EQ}^2+\nF M^2=\nF{EQ}^2\le\nF E^2$.
Also $\nF{\mathcal H(M)}\le\sqrt2\nF M$ by \boundref{eq:upx3}.

Choose a unit Frobenius norm centrosymmetric matrix $Z$ supported on
one reflected pair in $\Omega_-$. Such a pair exists for $n\ge3$.
The lift $E=QZQ^T$ is centrosymmetric because $R_mQ=QR_n$.
It has unit norm and yields $M=Z$, $P_\perp EQ=0$, so the $Q$ derivative
has norm $\sqrt2$. For $X$ use $M=(Z+Z^T)/\sqrt2$ and $E=QMQ^T$.
Now $\mathcal H(M)=\sqrt2 Z^T$, which attains the other maximum.
Hence the first-order constants in \QXref{Remark}{rem:L-first} are sharp.
\end{proof}

\begin{qxdefinition}\label{def:right}
For $F\in\mathcal C_n$ use the same convention on the right and write
$A(I_n+F)=(Q+\Delta Q_R)(X+\Delta X_R)$ in normalized form. Define
\begin{align}
 \kappa_Q^{(R)}(A)&=\lim_{\varepsilon\downarrow0}
 \sup_{\substack{F\in\mathcal C_n\\\nF F\le\varepsilon}}
 \frac{\nF{\Delta Q_R}}{\varepsilon},\nonumber\\
 \kappa_X^{(R)}(A)&=\lim_{\varepsilon\downarrow0}
 \sup_{\substack{F\in\mathcal C_n\\\nF F\le\varepsilon}}
 \frac{\nF{\Delta X_R X^{-1}}}{\varepsilon}.\nonumber
\end{align}
\end{qxdefinition}

Define the linear maps $\mathcal T_X(F)=\mathcal L(XFX^{-1})$ and
$\mathcal U_X(F)=\mathcal H(XFX^{-1})$ on $\mathcal C_n$.
Write $\|T\|_{F\to F}=\max_{\nF F=1}\nF{T(F)}$ on this space
and put $t_X=\|\mathcal T_X\|_{F\to F}$.

\begin{theorem}[Right sensitivities]\label{thm:condR}
For every $n$,
\begin{equation}\label{eq:condone}
 \kappa_Q^{(R)}(A)=\sqrt2\,t_X,\qquad
 \kappa_X^{(R)}(A)=\|\mathcal U_X\|_{F\to F}.
\end{equation}
Both are bounded above by $\sqrt2\,\kappa_2(X)$.
\end{theorem}
\begin{proof}
Taking $E=0$ in \QXref{Lemma}{lem:linear} gives $Q\mathcal S(W)$
and $\mathcal H(W)$ as the linear parts. Multiplication by $Q$ preserves
the Frobenius norm. The supports of $\mathcal L(W)$ and its transpose
are disjoint, so $\nF{Q\mathcal S(W)}^2=2\nF{\mathcal T_X(F)}^2$.
Maximizing each output separately proves \boundref{eq:condone}.
The upper estimates follow from $\nF W\le\kappa_2(X)\nF F$,
$\nF{\mathcal L(W)}\le\nF W$ and \boundref{eq:upx3}.
\end{proof}

The effect of right multiplication depends on which entries of the
conjugated matrix lie outside the double cone. In particular, if $F$ is
of $X$-type, then so is $W$, and the derivative of $Q$ vanishes.
\QXref{Corollary}{cor:R-diag} gives the corresponding finite invariance
when $I_n+F\in\Unp$.

We now allow both multipliers to vary under one Frobenius norm
constraint.

\begin{qxdefinition}\label{def:cond}
Let $\mathcal D_{LR}=\mathcal C_m\times\mathcal C_n$ and write
\[
 (I_m+E)A(I_n+F)=(Q+\Delta Q_{LR})(X+\Delta X_{LR})
\]
in normalized form. With $d(E,F)=(\nF E^2+\nF F^2)^{1/2}$ define
\begin{align}
 \kappa_Q^{(LR)}(A)&=\lim_{\varepsilon\downarrow0}
 \sup_{\substack{(E,F)\in\mathcal D_{LR}\\d(E,F)\le\varepsilon}}
 \frac{\nF{\Delta Q_{LR}}}{\varepsilon},\nonumber\\
 \kappa_X^{(LR)}(A)&=\lim_{\varepsilon\downarrow0}
 \sup_{\substack{(E,F)\in\mathcal D_{LR}\\d(E,F)\le\varepsilon}}
 \frac{\nF{\Delta X_{LR} X^{-1}}}{\varepsilon}.\nonumber
\end{align}
\end{qxdefinition}
The two multipliers share one radius. For $Q$ the optimal division of
that radius follows from the right derivative alone.

\begin{theorem}[Exact joint sensitivity of $Q$]\label{thm:cond}
For $n\ge3$,
\begin{equation}\label{eq:condjoint}
 \big(\kappa_Q^{(LR)}(A)\big)^2
 =\big(\kappa_Q^{(L)}(A)\big)^2+\big(\kappa_Q^{(R)}(A)\big)^2
 =2(1+t_X^2).
\end{equation}
A maximizing pair has left and right Frobenius norms in the ratio $1:t_X$.
\end{theorem}
\begin{proof}
By \QXref{Lemma}{lem:linear} the derivative $DQ[E,F]$ consists of
orthogonal terms. Consequently
\begin{equation}\label{eq:energy}
 \nF{DQ[E,F]}^2=\nF{P_\perp EQ}^2+
 2\nF{\mathcal L(M)+\mathcal T_X(F)}^2.
\end{equation}
For the joint bound, Cauchy--Schwarz gives
\[
 \nF{\mathcal L(M)+\mathcal T_X(F)}^2
 \le (1+t_X^2)(\nF{M}^2+\nF F^2).
\]
Since $\nF{P_\perp EQ}^2+\nF M^2=\nF{EQ}^2\le\nF E^2$,
\boundref{eq:energy} is at most $2(1+t_X^2)d^2$.

Conjugation by $X$ maps $\mathcal C_n$ onto itself, and $\Omega_-$ is
nonempty for $n\ge3$, so $t_X>0$. By compactness choose $F_0\in\mathcal C_n$
with $\nF{F_0}=1$ and $\nF{\mathcal T_X(F_0)}=t_X$. Set
\[
 Z=\mathcal T_X(F_0)/t_X,\qquad
 (E_*,F_*)=\frac{(QZQ^T,t_X F_0)}{\sqrt{1+t_X^2}}.
\]
This pair belongs to $\mathcal D_{LR}$ and has unit norm. We have
$P_\perp E_*Q=0$ and
$\mathcal L(Q^TE_*Q)+\mathcal T_X(F_*)=\sqrt{1+t_X^2}\,Z$.
Thus \eqref{eq:energy} attains the upper bound.
\end{proof}

\begin{theorem}[Joint sensitivity of the normalized change in $X$]\label{thm:jointX}
For every $n$,
\begin{equation}\label{eq:condx}
 \kappa_X^{(LR)}(A)=
 \max_{\substack{M,F\in\mathcal C_n\\\nF M^2+\nF F^2=1}}
 \nF{\mathcal H(M)+\mathcal U_X(F)} .
\end{equation}
Consequently, suppressing $A$ in the notation,
\[
 \max\{\kappa_X^{(L)},\kappa_X^{(R)}\}\le\kappa_X^{(LR)}
 \le\sqrt{(\kappa_X^{(L)})^2+(\kappa_X^{(R)})^2}.
\]
\end{theorem}
\begin{proof}
By \eqref{eq:linearX} the objective has the stated form with $M=Q^TEQ$.
Compression cannot increase the input norm. Conversely every
$M\in\mathcal C_n$ lifts to $E=QMQ^T\in\mathcal C_m$ with $\nF E=\nF M$.
Thus the two unit balls have identical images. Homogeneity permits
maximization on the sphere. Setting one input to zero gives the two
lower bounds. The triangle inequality bounds the objective by
$\kappa_X^{(L)}\nF M+\kappa_X^{(R)}\nF F$.
Cauchy--Schwarz proves the upper bound.
\end{proof}

To compute the joint norm and test when equality holds, choose
$P_n\in\R^{n^2\times\lceil n^2/2\rceil}$ with orthonormal columns spanning
$\vecop(\mathcal C_n)$, so $P_nP_n^T=(I_{n^2}+R_n\otimes R_n)/2$.
Writing $B=X^{-T}\otimes X$ and $H=\Mupx(I_{n^2}+\Pi_{n,n})$, we have
\begin{equation}\label{eq:computable}
 t_X=\nt{(I_{n^2}-\Mutx)BP_n},\quad
 \kappa_X^{(R)}=\nt{HBP_n},\quad
 \kappa_X^{(LR)}=\nt{[\,HP_n\quad HBP_n\,]} .
\end{equation}
The last identity uses $\nF{Q^TEQ}\le\nF E$ and the norm-preserving lift
$M\mapsto QMQ^T$ of every $M\in\mathcal C_n$. A dominant right singular
vector in the first formula gives $\vecop(F_0)$ after multiplication by $P_n$.

To build $P_n$, group positions into orbits under the half-turn.
On each orbit of size $s$ place $1/\sqrt{s}$ at every position and
zero elsewhere. Vectorizing these matrices gives $\lceil n^2/2\rceil$
orthonormal columns with disjoint supports, including the central
singleton when $n$ is odd. In \boundref{eq:computable} the first matrix
applies conjugation and deletes the cone. The second applies conjugation
and then $\mathcal H$. The third concatenates the independent actions
of $M$ and $F$ in \boundref{eq:condx}.

\begin{corollary}[Alignment of the dominant output directions]\label{cor:equalityX}
Let $J_L=HP_n$ and $J_R=HBP_n$. The upper estimate in
\QXref{Theorem}{thm:jointX} is an equality precisely when $J_LJ_L^T$ and
$J_RJ_R^T$ have a common unit eigenvector for their respective largest
eigenvalues.
\end{corollary}
\begin{proof}
The square of the norm of $[J_L\ J_R]$ is the largest eigenvalue of
$J_LJ_L^T+J_RJ_R^T$. For a unit output vector $v$ the two nonnegative deficits are
\[
 \nt{J_i}^{\,2}-v^TJ_iJ_i^Tv,\qquad i=L,R .
\]
Their sum vanishes exactly when each vanishes. A zero deficit
means that $v$ belongs to the largest eigenspace of the corresponding
Gram matrix~\cite[Chapter~8]{GVL13}. The unit sphere is compact,
so the summed quotient attains its maximum. This argument allows
multiple largest eigenvalues.
\end{proof}

\begin{corollary}[Sharp right sensitivity under diagonal grading]\label{cor:graded}
If $X=\diag(x_1,\ldots,x_n)\in\DDn$ and $n\ge3$, then
\[
 t_X=\max_{1\le i<j\le\lceil n/2\rceil} x_j/x_i=:\varsigma_X.
\]
The optimized coefficient multiplying $\nF{F_\cJ}$ in \boundref{eq:R-firstQ}
equals $\kappa_Q^{(R)}$.
\end{corollary}
\begin{proof}
The entry $(j,i)$ is multiplied by $x_j/x_i$ under $F\mapsto XFX^{-1}$.
Reflection gives the same multiplier at its partner. A matrix of unit Frobenius norm supported
equally on a maximizing pair of reflected positions attains the largest ratio
and has $\nF{F_\cJ}=1$. Taking $D_n=X$ in \boundref{eq:R-firstQ} gives
$\sqrt2\,\varsigma_X$. Conversely, for any $D_n\in\DDn$ and
a maximizing pair $i<j\le\lceil n/2\rceil$, we have $i\in\cJ$ and
\[
 \sD\,\nt{D_n^{-1}X}\,\nt{X_{\cJ\cJ}^{-1}(D_n)_{\cJ\cJ}}
 \ge \frac{\delta_j}{\delta_i}\frac{x_j}{\delta_j}
      \frac{\delta_i}{x_i}=\varsigma_X .
\]
Hence the infimum is attained at $D_n=X$.
\end{proof}

\begin{example}[The two outputs under diagonal grading]\label{ex:diagcond}
For $X=\diag(a,1,a)$ with $a>0$, \QXref{Corollary}{cor:graded} gives
$\kappa_Q^{(R)}=\sqrt2/a$. Let $Z$ have entries $1/\sqrt2$ at $(2,1)$
and $(2,3)$ and zeros elsewhere. On the plane $F=uZ+vZ^T$, conjugation
gives $(u/a)Z+avZ^T$ and hence $\mathcal U_X(F)=(u/a+av)Z^T$.
On the orthogonal complement in $\mathcal C_3$ only the two diagonals
remain and the map is the identity. The output spaces are orthogonal.
The left map on this plane sends $(u,v)$ to $(u+v)Z^T$. Thus both
maps have the same dominant output direction. \QXref{Corollary}{cor:equalityX} gives
\[
 \kappa_X^{(R)}=\sqrt{a^{-2}+a^2},\qquad
 \kappa_X^{(LR)}=\sqrt{2+a^{-2}+a^2}.
\]
Reversing the grading from $a$ to $1/a$ preserves both $X$ constants
but generally changes the right and joint $Q$ sensitivities.
For $A=X$, the right rotation in the introduction attains
$\kappa_Q^{(R)}$, since the Frobenius norm of the derivative of a
plane rotation at angle zero is $\sqrt2$.
\end{example}

\begin{example}[Strict inequality for the normalized change in $X$]\label{ex:strictX}
We show that the upper bound in \QXref{Theorem}{thm:jointX}, attained
in \QXref{Example}{ex:diagcond}, can be strict for a nondiagonal factor. Set
\[
 Q=I_3,\qquad A=X=
 \begin{bmatrix}
  1&1/\sqrt2&0\\
  0&1&0\\
  0&1/\sqrt2&1
 \end{bmatrix}.
\]
In the basis $((e_1+e_3)/\sqrt2,e_2,(e_1-e_3)/\sqrt2)$ the two
blocks of $X$ are
$R_+=\left[\begin{smallmatrix}1&1\\0&1\end{smallmatrix}\right]$
and $R_-=[1]$. Both have positive diagonal, so the factorization
is normalized.

Write $C=\left[\begin{smallmatrix}a&b\\c&d\end{smallmatrix}\right]$
for either input in the positive block. Use $(a,b,c,d)$ for its
coordinates and the entries $(11,12,22)$ for an upper triangular
output. These coordinates preserve the Frobenius norm. By
\QXref{Lemma}{lem:linear}, the left map gives $(a,b+c,d)$. The right
map first forms
\[
 R_+ C R_+^{-1}=
 \begin{bmatrix}a+c&b+d-a-c\\c&d-c\end{bmatrix},
\]
so its output is $(a+c,b+d-a,d-c)$. The two derivative matrices are
\[
 J_{+,L}=\begin{bmatrix}1&0&0&0\\0&1&1&0\\0&0&0&1\end{bmatrix},
 \qquad
 J_{+,R}=\begin{bmatrix}1&0&1&0\\-1&1&0&1\\0&0&-1&1\end{bmatrix}.
\]
Let $G_i=J_{+,i}J_{+,i}^T$ for $i=L,R$. Then
\[
 G_L=\diag(1,2,1),\qquad
 G_R=\begin{bmatrix}2&-1&-1\\-1&3&1\\-1&1&2\end{bmatrix}.
\]
The only dominant direction of $G_L$ is the second coordinate
axis, and $G_Re_2=(-1,3,1)^T$ is not parallel to $e_2$.
Direct expansion gives
\[
\begin{aligned}
 \det(\lambda I_3-G_R)&=(\lambda-1)((\lambda-3)^2-2),\\
 \det(\lambda I_3-G_L-G_R)&=(\lambda-2)(\lambda-3)(\lambda-6).
\end{aligned}
\]
The scalar negative block maps $(e,f)$ to $e+f$, so its squared
left, right, and joint norms are $1,1,2$, respectively. Taking the
larger block norm in each case by \QXref{Proposition}{prop:blocks} gives
\[
 \big(\kappa_X^{(LR)}\big)^2=6
 <5+\sqrt2
 =\underbrace{2}_{(\kappa_X^{(L)})^2}
  +\underbrace{(3+\sqrt2)}_{(\kappa_X^{(R)})^2}.
\]
Thus the upper bound in \QXref{Theorem}{thm:jointX} is strict even in
exact arithmetic. For $Q$, the positive block has the single
strictly lower triangular entry $c$. The scalar negative block
has no strictly lower triangular entries. Conjugation preserves
$c$, and the unit input
$c=1$, $a=b=d=0$ with zero negative block attains $t_X=1$. Hence
\QXref{Theorem}{thm:cond} gives $(\kappa_Q^{(LR)})^2=4=2+2$.
\end{example}

For $n=1,2$, every centrosymmetric square matrix of order $n$ is symmetric,
has double-cone support and commutes with $X$. Thus $\mathcal L=0$ and
the two derivatives reduce to $P_\perp EQ$ and $Q^TEQ+F$, respectively.
Consequently $\kappa_X^{(L)}=\kappa_X^{(R)}=1$ and
$\kappa_X^{(LR)}=\sqrt2$, by the norm-preserving lift above and alignment
of the two summands. Also $\kappa_Q^{(R)}=0$, and
\[
 \kappa_Q^{(LR)}=\kappa_Q^{(L)}=
 \begin{cases}
 0,&m=n\ \text{or}\ (m,n)=(2,1),\\
 1,&\text{otherwise}.
 \end{cases}
\]
Indeed, in the exceptional rectangular case the column of $Q$ spans the
entire symmetric subspace. In the remaining tall cases there is a symmetric
unit vector $v$ orthogonal to the columns of $Q$, since
$\lceil m/2\rceil>\lceil n/2\rceil$. For any unit $u$ with $R_nu=u$,
$E=v(Qu)^T$ is centrosymmetric and $\nF{P_\perp EQ}=\nF E=1$.

\subsection{Comparison of additive and multiplicative bounds}\label{sec:comparison}
\begingroup
Set $D=\widetilde A-A=EA+AF+EAF$ and $d=\nF D$.
For both descriptions of the data we compare bounds on
\begin{equation}\label{eq:metrics}
 x=\frac{\nF{\Delta X}}{\nt X},\qquad q=\nF{\Delta Q}.
\end{equation}
For the multiplicative bounds $B_X^{\rm m,w}$ and $B_Q^{\rm m,w}$
we use \eqref{eq:T-weakY} and \eqref{eq:T-weakQ} with $D_n=I_n$
in the scaling term. The strong estimates $B_X^{\rm m}$ and
$B_Q^{\rm m}$ use \eqref{eq:T-strongY} and \eqref{eq:T-strongQ}.
In each case $\nF{\Delta X X^{-1}}$ bounds $x$. Setting a multiplier
to zero yields the corresponding one-sided formula.

For even $n$, we compare with the additive perturbation analysis of
Farooq \emph{et~al.}~\cite{FarooqKRR25}. To put both sets of estimates
in the normalization of \eqref{eq:metrics}, write
\[
 t_A=\nF{Q^TDX^{-1}},\qquad
 \lambda_X=\inf_{D_n\in\DDn}\sqrt{1+\sD^2}\,\kappa_2(D_n^{-1}X).
\]
On the square family considered below the weak additive bounds take the form
\begin{equation}\label{eq:AW}
 B_X^{\rm a,w}=(\sqrt6+\sqrt3)\lambda_X d/\nt X,\qquad
 B_Q^{\rm a,w}=(2\sqrt2+2)\nt{X^{-1}}d+(2\sqrt3+\sqrt6)t_A .
\end{equation}
For the strong bounds take $V\in\R^{m\times n}$ and
$T\in\R^{n\times n}$ and define
\[
 \begin{aligned}
 U(V)&=\upx\big(Q^TVX^{-1}+X^{-T}V^TQ\big),&
 H(T)&=\upx\big(X^{-T}TX^{-1}\big),\\
 \mathcal G_X(V)&=U(V)X,& \mathcal H_X(T)&=H(T)X,\\
 \mathcal G_Q(V)&=VX^{-1}-QU(V),& \mathcal H_Q(T)&=QH(T).
 \end{aligned}
\]
Let $g_i=\|\mathcal G_i\|_{F\to F}$ and
$h_i=\|\mathcal H_i\|_{F\to F}$ for $i=X,Q$.
These are norms on the full matrix spaces, as in the vectorized
estimates. In particular $h_X=\nt{H_X}$, with no projection onto
symmetric arguments. The linear term $VX^{-1}$ is represented by
$X^{-T}\otimes I_m$ by \eqref{eq:kron}.

Set $s=g_Xd+h_Xd^2$. The first two conditions below suffice for
\eqref{eq:AW}. Under all three conditions
\begin{equation}\label{eq:Atests}
 \nt{DA^\dagger}<1,\qquad
 t_A\le\sqrt{3/2}-1,\qquad 4h_Xs<1,
\end{equation}
the strong additive estimate for $X$ in
Farooq \emph{et~al.}~\cite{FarooqKRR25} takes the form
\begin{equation}\label{eq:AX}
 \rho_{\rm a}=\frac{2s}{1+\sqrt{1-4h_Xs}},\qquad
 \nF{\Delta X}\le\rho_{\rm a},\qquad B_X^{\rm a}=\rho_{\rm a}/\nt X .
\end{equation}
To specify the root in \eqref{eq:AX}, consider
$A+\xi D=(I_m+\xi DA^\dagger)A$ for $0\le\xi\le1$.
The first test in \eqref{eq:Atests} preserves rank along this path.
Write $Z(\xi)$ for the resulting change in $X$. The Gram identity
and \QXpart{Lemma}{lem:upx}{(a)} give
\[
 Z(\xi)X^{-1}=U(\xi D)+H\big(\xi^2D^TD-Z(\xi)^TZ(\xi)\big).
\]
Thus $z=\nF{Z(\xi)}$ satisfies $z\le s+h_Xz^2$ throughout the path.
The last test in \eqref{eq:Atests} separates the two roots when $h_X>0$.
Continuity and $Z(0)=0$ keep $z$ below or at the smaller root.
For $h_X=0$ the bound reduces to $s$. At $\xi=1$ this gives
$\Delta XX^{-1}=U(D)+H(T)$ with $T=D^TD-\Delta X^T\Delta X$.

For $Q$ we adapt the additive argument of
Farooq \emph{et~al.}~\cite{FarooqKRR25} to eliminate the unknown
$\nF{\Delta X}$. Put $b=\nt{X^{-1}}\rho_{\rm a}$ and
$N_Q=g_Qd+h_Q(d^2+\rho_{\rm a}^2)$. If $b\le1/\sqrt2$, then
\begin{equation}\label{eq:AQ}
 q\le B_Q^{\rm a,*}:=\frac{N_Q}{1-b}
 \le (2+\sqrt2)N_Q=:B_Q^{\rm a}.
\end{equation}
Indeed, substitution of $\Delta X X^{-1}=U(D)+H(T)$ in
$\Delta Q=DX^{-1}-Q\Delta X X^{-1}-\Delta Q\Delta X X^{-1}$
gives $q\le N_Q+bq$. This replaces the unknown $\nF{\Delta X}$
by \eqref{eq:AX} and retains the inverse transpose in the vectorized
linear term.

We compare the two sets of bounds on a family for which all the
hypotheses hold simultaneously.
\begin{theorem}[Direction-dependent comparison on a diagonal family]\label{thm:gap}
Let $\kappa\ge1$, $0<\eta\le 10^{-2}/\kappa^2$ and
\begin{equation}\label{eq:family}
\begin{aligned}
 A_\kappa=X&=\diag(1,\kappa^{-1},1,1,\kappa^{-1},1),\qquad Q=I_6,\\
 Z_p&=\big[e_3(pe_1+re_2)^T+e_4(pe_6+re_5)^T\big]/\sqrt2,
 \qquad r=\sqrt{1-p^2},\quad 0\le p\le1,\\
 B&=(e_2e_1^T+e_5e_6^T)/\sqrt2,\qquad G=(Z_1+B)/\sqrt2,\\
 P&=(e_3e_3^T+e_4e_4^T)/\sqrt2 .
\end{aligned}
\end{equation}
Consider the following three pairs, with $D=EA_\kappa+A_\kappa F+EA_\kappa F$,
\begin{equation}\label{eq:models}
 \mathrm L:\ (\eta Z_1,0),\qquad
 \mathrm R:\ (0,\eta G),\qquad
 \mathrm{LR}:\ (\eta P,\eta G).
\end{equation}
All three satisfy the weak and strong hypotheses for the bounds above.
For $i=X,Q$ write $R_i^{\rm w}=B_i^{\rm a,w}/B_i^{\rm m,w}$ and
$R_i=B_i^{\rm a}/B_i^{\rm m}$. Then
\begin{equation}\label{eq:gapbounds}
 R_X^{\rm w}\ge\frac{\sqrt6+\sqrt3}{2.55},\quad
 R_Q^{\rm w}\ge\frac{2\sqrt2+2}{2.55},\quad
 R_X\ge\frac{\sqrt{1+\kappa^2}}{1.03},\quad
 R_Q\ge\frac{(2+\sqrt2)\sqrt2\,\kappa}{1.54}.
\end{equation}
In particular, all four ratios exceed one.

Along $\eta=c_0/\kappa^2$ with $0<c_0\le10^{-2}$, let
$(v,\chi)$ equal $(1,\sqrt2)$, $(1/\sqrt2,1)$ and $(\sqrt{3/2},1)$
for $\mathrm L$, $\mathrm R$ and $\mathrm{LR}$, respectively.
With $\alpha_v=(1-\sqrt{1-4c_0v})/2$,
\begin{equation}\label{eq:gaplimits}
 \lim_{\kappa\to\infty}\frac{R_X}{\kappa}=\frac{\alpha_v}{c_0v},\qquad
 \lim_{\kappa\to\infty}\frac{R_Q}{\kappa^2}
   =\frac{(2+\sqrt2)\alpha_v^2}{2c_0\chi}.
\end{equation}
If the left direction $Z_1$ is replaced by $Z_p$ with fixed $p>0$,
the limits of $R_X/\kappa$ and $R_Q/\kappa^2$ are
$\alpha_p/c_0$ and $(2+\sqrt2)\alpha_p^2/(2\sqrt2\,c_0)$.
For $p=0$ the unscaled ratios satisfy
$R_X\to1$ and $R_Q\to(2+\sqrt2)(1+c_0/(2\sqrt2))$.
\end{theorem}

\begin{proof}
We first check the rank and size conditions in \eqref{eq:Atests}.
All matrices in \eqref{eq:family} are centrosymmetric, $X\in\Unp$,
$\nt X=1$ and $\kappa_2(A_\kappa)=\kappa$.
For $\mathrm R$ and $\mathrm{LR}$,
$W=\eta(Z_1+B/\kappa)/\sqrt2$. In $\mathrm{LR}$ the product
$EA_\kappa F=\eta^2Z_1/2$ is nonzero.
Only unit columns of $X$ are affected in \eqref{eq:models}.
Hence $V=DX^{-1}=D$ and
\[
 \frac{d^2}{\eta^2}=
 \begin{cases}
 1 &(\mathrm L),\\
 (1+\kappa^{-2})/2 &(\mathrm R),\\
 1+(1/\sqrt2+\eta/2)^2+1/(2\kappa^2) &(\mathrm{LR}).
 \end{cases}
\]
Thus $d\le1.43\eta$. Since $DX^{-1}=D$ and $Q=I_6$, we have
$\nt{DA^\dagger}\le d$ and $t_A=d\le0.0143$. This proves the
first two tests in \eqref{eq:Atests}.

The remaining estimates use the same four entries and their reflected
partners.
Let $J(a,b,g,z)$ have entries $a,b,g,z$ at $(2,1),(3,1),(3,2),(3,3)$
and their half-turn images, with all other entries zero. For
$V=J(a,b,g,z)$ direct multiplication gives
\[
\begin{aligned}
 \nF V^2&=2(a^2+b^2+g^2+z^2),\qquad \mathcal H(V)=V^T,\\
 \nF{V-\mathcal H(V)}^2&=4(a^2+b^2+g^2),\\
 \tfrac12\nF{\upx(V+V^T+V^TV)}^2
 &=\tfrac14(a^2+b^2)^2+(a+bg)^2+b^2(1+z)^2\\
 &\quad+\tfrac14g^4+g^2(1+z)^2+(z+z^2/2)^2 .
\end{aligned}
\]
Indeed, each of the two reflected triangular parts contributes
the same six squared entries. In $\mathrm R$ and $\mathrm{LR}$ let
$t=1/\kappa$, and take $j=0$ and $j=1/\sqrt2$, respectively. Then
\[
\begin{aligned}
 E&=\eta J(0,0,0,j),& W&=\eta J(t/2,1/2,0,0),\\
 K&=\eta J(t/2,1/2,0,j),& V&=\eta J(t/2,(1+j\eta)/2,0,j).
\end{aligned}
\]
Writing $w_*=\sqrt{1+t^2}/2$, we obtain
$\nt W=\eta w_*$, $\nF W=\sqrt2\,\eta w_*$,
$\nt E=\eta j$ and $\nt C=\eta j(2+\eta j)$.
The two nonzero columns of $W$ are orthogonal with equal length.
The matrix $E$ is diagonal and has zero nonmiddle columns, while
$\nF{F_\cJ}=\eta$. Thus $\theta_I=\sqrt2\,\kappa\eta$ for these
two models. In $\mathrm L$ we have $K=V=\eta J(0,1/\sqrt2,0,0)$
and $\theta_I=\sqrt2\,\eta$. These identities specify the inputs
to both multiplicative bounds.

To evaluate the coefficients in the additive bounds, write $x_i=X_{ii}$.
On a strict pair $(i,j)\in\Omega_+$,
$\mathcal G_X$ sends $(v_{ij},v_{ji})$ to $v_{ij}+(x_j/x_i)v_{ji}$,
and $\mathcal G_Q$ sends it to $(-v_{ji},v_{ji})/x_i$.
Distinct pairs have disjoint input and output coordinates.
On the main diagonal $\mathcal G_X$ is the identity and
$\mathcal G_Q$ vanishes. On each antidiagonal pair $x_i=x_j$,
so these maps give the symmetric part and the skew part divided
by $x_i$, respectively. Both maximum strict-pair norms occur at
$(2,3)$. On $\Omega_+$ the multipliers of $\mathcal H_X$ and
$\mathcal H_Q$ are $1/x_i$ and $1/(x_ix_j)$, with a further factor
$1/2$ on $\Omega_d$. Indices 2 and 5 have equal depth. Consequently
\begin{equation}\label{eq:gapcoeff}
 g_X=\sqrt{1+\kappa^2},\qquad h_X=\kappa,\qquad
 g_Q=\sqrt2\,\kappa,\qquad h_Q=\max\{\kappa,\kappa^2/2\}.
\end{equation}
It follows that $4\kappa s\le4(1.43\sqrt2/100+1.43^2/10^4)<0.082$
and $b\le2\kappa s<0.041$. For the weak scaling put
$z=\delta_3/\delta_2$. Then $\sD\ge z$ and
$\kappa_2(D_n^{-1}X)\ge\max\{1,\kappa/z\}$.
The minimum of $\sqrt{1+z^2}\max\{1,\kappa/z\}$ occurs at $z=\kappa$.
Taking $D_n=X$ attains this value, so $\lambda_X=\sqrt{1+\kappa^2}$.

For the weak multiplicative estimates, put $e=\nF E$ and $u=e+\omega$.
The three formulas for $d$ give
$u\le1.64\kappa d$ and $u\le0.02$. Indeed,
$u/(\kappa d)$ is at most $1$ in $\mathrm L$, at most $\sqrt2$
in $\mathrm R$, and at most $2/\sqrt{3/2}<1.64$ in $\mathrm{LR}$.
For the last bound use $d\ge\sqrt{3/2}\,\eta$.
Denote the scalar $s$ in
\QXref{Section}{sec:two} by $s_{\rm m}$. Since $c\le2e+e^2$,
\[
 s_{\rm m}\le e^2+\omega^2+(2+e)(2+\omega)e\omega\le2u^2.
\]
Thus $\beta\le2.04u\le0.0408$, and $\omega<\sqrt{3/2}-1$.
Rationalizing \eqref{eq:T-weakY} gives $y\le1.48u$.
With $D_n=I_6$ the linear term $\theta$ in \eqref{eq:T-weakQ}
is at most $\sqrt2\,u$. Since $P_\perp=0$,
\[
 B_Q^{\rm m,w}\le
 \frac{\sqrt2\,u+u^2/4+(2+1.48^2)u^2/\sqrt2}{1-1.48u}
 \le1.55u .
\]
These formulas reduce to the respective one-sided estimates.
Both weak multiplicative bounds are therefore at most
$2.55\kappa d$, proving the first two inequalities in \eqref{eq:gapbounds}.

The strong estimates retain $V=E+W+EW$ and $S=V+V^T+V^TV$.
The off-diagonal entries of $V$
lie in $\Omega_-$ and the diagonal part has disjoint support, hence
$\nF{\upx(V+V^T)}=d$. It follows that
\[
 a\le d+d^2/\sqrt2,\qquad 2\sqrt2\,a<0.041,\qquad
 B_X^{\rm m}=\rho\le1.03d .
\]
In all three cases $\nF E,\nF W,\nF{E+W}\le d$, so
$s'\le[2+(2+d)^2]d^2\le6.1d^2$ by \eqref{eq:S2}.
Since $\nF{K-\upx(K+K^T)}\le\sqrt2\,d$,
\[
 B_Q^{\rm m}\le
 \frac{\sqrt2\,d+d^2+(6.1+1.03^2)d^2/\sqrt2}{1-1.03d}
 \le1.54d .
\]
Here the two scalar envelopes follow by using
$\sqrt{1-2\beta}\ge0.958$ and $\sqrt{1-2\sqrt2\,a}\ge0.979$
in the rationalized roots. In particular, $1-y$ and $1-\rho$
are positive. The nonzero strict lower part of $K$ in each model
ensures $B_Q^{\rm m}>0$. Also $d>0$ and the masked corrections
have nonzero strict entries, so the remaining ratio denominators
are positive.
For the separate right estimate \eqref{eq:R-strongX},
$h\le h_X=\kappa$ and $c_R\le\eta+\kappa\eta^2$ give
$4hc_R\le0.0404$. Finally $\rho_{\rm a}\ge g_Xd$ and
$N_Q\ge g_Qd$, proving the strong inequalities.

To evaluate the limits, fix $0<c_0\le10^{-2}$ and take
$\eta=c_0/\kappa^2$. In the order of \eqref{eq:models},
$d/\eta\to v$ and $\nF{K-\upx(K+K^T)}/\eta\to\chi$.
Indeed, the latter norm is $\sqrt2$ times the norm of the strict
lower-cone part of $K$. The quadratic terms above imply
$B_X^{\rm m}/\eta\to v$ and $B_Q^{\rm m}/\eta\to\chi$.
On the additive side write $t=1/\kappa$, $D_*=d/\eta$.
The identities
\[
 \kappa s=c_0\sqrt{1+t^2}\,D_*+c_0^2t^2D_*^2,\qquad
 \kappa\rho_{\rm a}=\frac{2\kappa s}{1+\sqrt{1-4\kappa s}}
\]
give $\kappa s\to c_0v$ and $\kappa\rho_{\rm a}\to\alpha_v$.
Moreover,
\[
 N_Q=\sqrt2\,c_0tD_*+
 \max\{t,1/2\}\big[(c_0tD_*)^2+(\kappa\rho_{\rm a})^2\big]
 \longrightarrow \alpha_v^2/2 .
\]
Dividing by $c_0 B_X^{\rm m}/\eta$ and $c_0 B_Q^{\rm m}/\eta$,
respectively, with the factor $2+\sqrt2$ in the second numerator,
proves \eqref{eq:gaplimits}.

For $E=\eta Z_p$, $F=0$, we have $V=E$,
$d=\eta\mu$, $\mu=\sqrt{p^2+(1-p^2)/\kappa^2}$.
The additive tests hold since $d\le\eta$ and $\nF V=\eta$.
The left weak and strong tests hold since
$\beta_L=2\eta+\eta^2/\sqrt2$ and $a_L\le\eta+\eta^2/\sqrt2$.
The linear term and the projected quadratic term have disjoint
support. The two reflected blocks of $E^TE$ give
\[
 a_L=\eta\sqrt{1+(1+2p^2r^2)\eta^2/8},\qquad
 \nF{E-\upx(E+E^T)}=\sqrt2\,\eta .
\]
Thus $B_X^{\rm m}/\eta\to1$ for every $p$.
For fixed $p>0$, $\kappa s\to c_0p$, so the first limit in
\eqref{eq:gaplimits} becomes $\alpha_p/c_0$, and the second is
$(2+\sqrt2)\alpha_p^2/(2\sqrt2\,c_0)$.
When $p=0$, $d=\eta/\kappa$, $s/\eta\to1$ and $\kappa s\to0$.
Hence $\rho_{\rm a}/\eta\to1$. In this case the correct scale is
\[
 \frac{N_Q}{\eta}
 =\sqrt2+c_0\max\{t,1/2\}
   \big[t^2+(\rho_{\rm a}/\eta)^2\big]
 \longrightarrow\sqrt2+c_0/2 .
\]
As $B_Q^{\rm m}/\eta\to\sqrt2$, this gives the stated unscaled
limit. No division by the vanishing limit of $d/\eta$ is needed.
\end{proof}

The right and joint weak estimates behave differently. Along the
same path, $B_i^{\rm m,w}/(\kappa\eta)\to\sqrt2$ for both factors
in $\mathrm R$ and $\mathrm{LR}$, since $\nF{F_\cJ}=\eta$ and the
terms quadratic in $u$ are $o(\kappa\eta)$. By \eqref{eq:AW},
\[
 (R_X^{\rm w},R_Q^{\rm w})\longrightarrow
 \frac{v}{\sqrt2}(\sqrt6+\sqrt3,\,2\sqrt2+2).
\]
The strong estimates retain $W$ directly, whereas the weak estimates
use $\omega=\kappa\eta$.

The labels weak and strong refer to the two derivations. For the
square family \eqref{eq:family}, the multiplicative estimates satisfy
\begin{equation}\label{eq:Q-order}
 q\le B_Q^{\rm m}\le B_Q^{\rm m,w}
\end{equation}
whenever the weak test holds. Indeed, $P_\perp=0$ and $M=\Phi=E$.
Writing $s_{\rm m}$ for the scalar in \eqref{eq:S2}, we have
$\nF S\le2\nF E+2\omega+s_{\rm m}=\beta$.
By symmetry $a\le\beta/\sqrt2$, so $2\sqrt2\,a\le2\beta<1$.
The smaller root in \eqref{eq:T-strongY} is increasing in $a$ and
equals $y$ at $a=\beta/\sqrt2$. Hence $\rho\le y$.
For $D_n=I_n$, let $\theta_I$ denote the value of $\theta$ with
this scaling. Since $W_\cJ=XF_\cJ X_{\cJ\cJ}^{-1}$ and
$\nt{X_{\cJ\cJ}^{-1}}=\kappa$ on \eqref{eq:family},
\eqref{eq:lowxJ} yields
\[
 \nF{K-\upx(K+K^T)}
 =\sqrt2\,\nF{\mathcal L(K)}
 \le\sqrt2\big(\nF{E_\cJ}+\kappa\nF{F_\cJ}\big)=\theta_I .
\]
Using $\nt E\nF W\le\nF E\,\omega$ and $s'\le s_{\rm m}$ in
\eqref{eq:T-strongQ} now gives
\[
 B_Q^{\rm m}\le
 \frac{\theta_I+\nF E\,\omega+(s_{\rm m}+y^2)/\sqrt2}{1-y}
 =B_Q^{\rm m,w}.
\]
The ratios $R_Q$ and $R_Q^{\rm w}$ have different numerators.

The additive estimates \eqref{eq:AW} and \eqref{eq:AQ} need not
have the same ordering. For any of the three models along
$\eta=c_0/\kappa^2$, $d/\eta\to v>0$ and $t_A=d$. Consequently
\[
 \kappa B_Q^{\rm a,w}\to(2\sqrt2+2)c_0v,\qquad
 B_Q^{\rm a,*}\to\frac{\alpha_v^2}{2(1-\alpha_v)},\qquad
 B_Q^{\rm a}\to(2+\sqrt2)\frac{\alpha_v^2}{2}.
\]
Both positive limits arise from the term $h_Q\rho_{\rm a}^2$ in
\eqref{eq:AQ}. The weak additive estimate is therefore smaller
for sufficiently large $\kappa$. If both additive theorems apply,
one may also compare with the smaller available additive bound.
In particular,
\[
 \lim_{\kappa\to\infty}
 \frac{\min\{B_Q^{\rm a,w},B_Q^{\rm a,*}\}}{\kappa B_Q^{\rm m}}
 =\frac{(2\sqrt2+2)v}{\chi}.
\]
Thus the advantage for $Q$ grows linearly against that minimum.
The quadratic rate in \eqref{eq:gaplimits} concerns the specified
strong additive estimate.

For the sharper denominator in \eqref{eq:AQ}, put
$R_Q^*=B_Q^{\rm a,*}/B_Q^{\rm m}$. The proof also gives
$R_Q^*\ge\sqrt2\,\kappa/1.54$ for \eqref{eq:models}, and
$R_Q^*/R_Q\to1/[(2+\sqrt2)(1-\alpha_v)]$.
When $p=0$, the left multiplier acts only on columns of length
$\kappa^{-1}$, so the smaller additive input compensates for the
larger operator norm. The ratios compare upper bounds for the same
factor changes. Conditioning alone cannot predict their size.

To isolate the effect of column scaling in \QXref{Theorem}{thm:gap},
apply $S_\kappa=A_\kappa^{-1}$ on the right to both matrices.
This positive centrosymmetric diagonal scaling normalizes every
column of $A_\kappa$. Since $X=A_\kappa$,
\[
 A_\kappa S_\kappa=I_6,\qquad
 \widetilde A S_\kappa=I_6+\widehat D,\qquad
 \widehat D=D S_\kappa=E+W+EW,\quad W=A_\kappa F A_\kappa^{-1}.
\]
By \QXref{Corollary}{cor:R-diag} both orthogonal factors are
unchanged. The change in the second factor of the scaled problem
is $\Delta X S_\kappa=Y$. Thus the scaled additive estimates bound
the original $q$ directly and $x$ through $x\le\nF Y$.

Write $\widehat B_X^{\rm a}$ and $\widehat B_Q^{\rm a,*}$ for
\eqref{eq:AX} and the sharper estimate in \eqref{eq:AQ} applied
at $I_6$ with data change $\widehat D$. For the three models in
\eqref{eq:models}, along the path $\eta=c_0/\kappa^2$ of
\QXref{Theorem}{thm:gap}, we obtain
\begin{equation}\label{eq:equil}
 \lim_{\kappa\to\infty}
 \left(\frac{\widehat B_X^{\rm a}}{B_X^{\rm m}},
       \frac{\widehat B_Q^{\rm a,*}}{B_Q^{\rm m}}\right)
 =
 \begin{cases}
   (\sqrt2,1),&\mathrm L,\ \mathrm R,\\
   (\sqrt2,\sqrt3),&\mathrm{LR}.
 \end{cases}
\end{equation}
Indeed, $W=0$ in $\mathrm L$ and
$W=\eta(Z_1+\kappa^{-1}B)/\sqrt2$ in $\mathrm R$ and $\mathrm{LR}$.
The matrices $P,Z_1,B$ are orthonormal in the Frobenius inner product
and $\nF{EW}\le\eta^2$. Hence $\widehat d=\nF{\widehat D}$ satisfies
$\widehat d/\eta\to v$ with the same $v$ as in \eqref{eq:gaplimits}.
At the identity, \eqref{eq:gapcoeff} gives
$g_X=g_Q=\sqrt2$ and $h_X=h_Q=1$. The tests in \eqref{eq:Atests}
and $b\le1/\sqrt2$ hold for all sufficiently large $\kappa$.
Consequently
\[
 \widehat B_X^{\rm a}=\sqrt2\,\widehat d+O(\widehat d^2),
 \qquad
 \widehat B_Q^{\rm a,*}=\sqrt2\,\widehat d+O(\widehat d^2).
\]
Using $B_X^{\rm m}/\eta\to v$ and
$B_Q^{\rm m}/\eta\to\chi$ from the proof of \QXref{Theorem}{thm:gap}
gives \eqref{eq:equil}. The growing ratios for the original additive
estimates therefore become bounded after equilibration on this family.
For general $A$, diagonal scaling need not reduce the matrix to an
isometry.

\endgroup

\subsection{Sensitivity to paired row weights}\label{sec:component}

For relative perturbations of the underlying parameters we use
the mixed and componentwise measures of
Gohberg and Koltracht~\cite{GohbergKoltracht93}, with the zero-output
convention of \cite[Section~2]{Xie13}.

\begin{qxdefinition}\label{def:entry}
Use componentwise division with absolute scaling at zero,
\[
 (u\oslash v)_i=
 \begin{cases}u_i/v_i,&v_i\ne0,\\ u_i,&v_i=0,\end{cases}
 \qquad d_{\rm c}(u,v)=\|(u-v)\oslash v\|_\infty .
\]
For $x\ne0$ let
\[
 B_2(x,\varepsilon)=\{z:\|z-x\|_2\le\varepsilon\|x\|_2\},\qquad
 B_{\rm c}(x,\varepsilon)=\{z:|z-x|\le\varepsilon |x|\}.
\]
Thus zero input entries stay fixed in $B_{\rm c}$.
\end{qxdefinition}

\begin{qxdefinition}\label{def:mixed}
For a differentiable map $f$ near $x\in\R^p$ with $x\ne0$ and
$f(x)\ne0$, put $\delta f=f(z)-f(x)$. The normwise, mixed and
componentwise condition numbers are
\[
\begin{aligned}
 \kappa_2(f,x)&=\lim_{\varepsilon\downarrow0}
 \sup_{z\in B_2(x,\varepsilon)}\frac{\|\delta f\|_2}{\varepsilon\|f(x)\|_2},\\
 m(f,x)&=\lim_{\varepsilon\downarrow0}
 \sup_{z\in B_{\rm c}(x,\varepsilon)}\frac{\|\delta f\|_\infty}{\varepsilon\|f(x)\|_\infty},\\
 c(f,x)&=\lim_{\varepsilon\downarrow0}
 \sup_{z\in B_{\rm c}(x,\varepsilon)}\frac{d_{\rm c}(f(z),f(x))}{\varepsilon},
\end{aligned}
\]
\end{qxdefinition}
For $J=Df(x)$ and $w=|J|\,|x|$ with entrywise absolute values,
the derivative formulas~\cite{CuckerDW07} give
\[
 \kappa_2(f,x)=\frac{\nt J\|x\|_2}{\|f(x)\|_2},\qquad
 m(f,x)=\frac{\|w\|_\infty}{\|f(x)\|_\infty},\qquad
 c(f,x)=\|w\oslash |f(x)|\|_\infty .
\]
At a zero output entry the last formula uses $w_i$ as the absolute
contribution, in accordance with \QXref{Definition}{def:entry}.

For paired row weights there is one parameter per reflection orbit.
Let $p=\lceil m/2\rceil$ and let $D(z)$ be diagonal with
$D(z)_{ii}=z_{\min(i,m+1-i)}$ for positive weights $z\in\R^p$.
Write $D(z)A=Q(z)X(z)$ in normalized form. At the vector $x$ of all
ones, $D(x)=I_m$ and the perturbation from $x$ to $x+h$ has
$E=D(h)$, $F=0$, using the same linear formula for signed $h$.
For $f_Q(z)=\vecop(Q(z))$ and $f_X(z)=\xvec(X(z))$, the output dimensions are $mn$ and $\tau=|\Omega|$, respectively.
Their Jacobians have $p$ columns. Put
$M_h=Q^TD(h)Q$. \QXref{Lemma}{lem:linear} gives
\[
 Df_Q(x)[h]=\vecop\big(D(h)Q-Q\mathcal H(M_h)\big),\qquad
 Df_X(x)[h]=\xvec\big(\mathcal H(M_h)X\big).
\]
Taking $h$ successively equal to the coordinate vectors gives the Jacobian
columns. Each parameter changes both reflected rows together, except for
the single central row when $m$ is odd. Here $f_X$ measures entries of
$X$ itself, whereas \QXref{Definition}{def:cond} measures $\Delta XX^{-1}$.

For $f=f_Q$ or $f_X$, let $K_\sigma h$ be the vectorized first-order
change in $Q_\sigma$ or $R_\sigma$, respectively, under $D(h)$.
For odd $m$ the last column of $K_-$ is zero. Since $\xvec$ stores
every possible nonzero entry of the change in $X$ exactly once,
orthogonal invariance gives
\[
 \|Df(x)h\|_2^2=\|K_+h\|_2^2+\|K_-h\|_2^2,\qquad
 \nt{Df(x)}^2=\lambda_{\max}(K_+^TK_++K_-^TK_-).
\]
For prescribed weights, the one-sided bound of
Chang and Li~\cite[Theorem~3.1]{ChangLi11} applies to each block.
Here the same $h$ acts in both blocks, so we cannot in general
concentrate the input in a single block as in \eqref{eq:blocknorm}.
For $Q$, the squared entries of the two orthogonal blocks determine
the combined Gram matrix.

\begin{theorem}[Shared row weights and invariance of $Q$]\label{thm:pairlap}
Let $Q_\pm$ be the orthogonal factors in \QXref{Proposition}{prop:blocks}.
Set $V_+=Q_+$ and obtain $V_-$ from $Q_-$ by appending one zero row
if $m$ is odd. Omit any block with no columns. With $\mathbf1_r$ denoting
the vector of $r$ ones, define
\[
 B=[\,V_+\circ V_+\quad V_-\circ V_-\,],
 \qquad L_A=\diag(B\mathbf1_n)-BB^T,
\]
where $\circ$ denotes entrywise multiplication. Then
\[
 Df_Q(x)^T Df_Q(x)=L_A,\qquad
 \kappa_2(f_Q,x)=\sqrt{\frac{p}{n}\lambda_{\max}(L_A)} .
\]
Join distinct vertices $i,j\in\{1,\ldots,p\}$ when $(BB^T)_{ij}>0$.
The space $\mathcal N=\ker L_A$ consists of vectors constant on each
connected component. For positive $y,z\in\R^p$, set
$g_i=\log(y_i/z_i)$. Then
\[
 Q(y)=Q(z)\ \Longleftrightarrow\ g\in\mathcal N,
 \qquad
 \nF{Q(y)-Q(z)}\le
 \min_{c\in\mathcal N}\nF{D(g-c)} .
\]
The coefficient one is sharp over the class of full column rank centrosymmetric matrices.
\end{theorem}

\begin{proof}

In either block write $V=V_\sigma$, $H=\diag(h)$ and $S=V^THV$.
The thin $QR$ differential~\cite{ChangPaigeStewart97} for
$(I+tH)VR_\sigma$ at zero gives $HV=\dot V+VT$, where
$T=\dot R_\sigma R_\sigma^{-1}$ is upper triangular.
The padded row, if present, stays zero. Thus $V^T\dot V=S-T$
is skew-symmetric and $S$ is symmetric. The strictly lower parts of
$V^T\dot V$ and $S$ agree. Consequently
\[
 \nF{\dot V}^2
 =\nF{(I-VV^T)HV}^2+\nF{V^T\dot V}^2
 =\nF{HV}^2-\sum_j S_{jj}^2 .
\]
Summing over both blocks gives
$\nt{Df_Q(x)h}^2=h^T\diag(B\mathbf1_n)h-\nt{B^Th}^2$.
This identifies the Gram matrix by polarization. The relative condition number follows
from $\nt x=\sqrt p$ and $\nt{f_Q(x)}=\sqrt n$.

Each column of $B$ sums to one. Hence $L_A$ is a weighted graph
Laplacian with
\[
 h^TL_Ah=\sum_{i<j}(BB^T)_{ij}(h_i-h_j)^2.
\]
In particular $h\in\mathcal N$ precisely when $h$ is constant on
the support of each column of each $V_\sigma$.

This description of the kernel also determines which finite
weight changes preserve $Q$.
Put $H_z=\diag(z)$ and write $H_zV=V(z)T_z$ in normalized thin
$QR$ form. Since $T_zR_\sigma$ is upper triangular with positive
diagonal, $V(z)$ is the weighted orthogonal block. If $Q(y)=Q(z)$,
then $V(y)=V(z)$ for each block, so
\[
 \diag(e^g)V=H_z^{-1}H_yV=VT_z^{-1}T_y .
\]
Here and below exponentials act entrywise. The matrix $T_z^{-1}T_y$
is upper triangular and equals the symmetric matrix
$V^T\diag(e^g)V$, hence is diagonal. Every column of $V$ is therefore
supported on rows with a common value of $g_i$. Conversely, if
$g\in\mathcal N$, each column is rescaled by a positive scalar, so
$H_yV=H_zV\Lambda$ for some positive diagonal $\Lambda$ in each
block. Uniqueness gives $Q(y)=Q(z)$.

To bound a finite change, take any $c\in\mathcal N$ and follow
the positive path
$z_i(t)=z_i\exp(t(g_i-c_i))$, $0\le t\le1$.
The equivalence just proved gives $Q(z(1))=Q(y)$.
At time $t$ the relative row direction is $g-c$. Applying the
block derivative identity to the factors at $t$ gives
\[
 \left\|\frac{d}{dt}Q(z(t))\right\|_F
 \le \nF{D(g-c)Q(z(t))}\le \nF{D(g-c)} .
\]
Integration and minimization prove the bound. The minimum exists since
$D$ is injective and $\mathcal N$ is a linear subspace. \QXref{Example}{ex:paircontrast} establishes sharpness.
\end{proof}

A connected graph permits only a common positive rescaling if $Q$
is to remain fixed. More generally, let $w_i$ count the rows carrying
weight $i$. Thus $w_i=2$ except that $w_p=1$ when $m$ is odd. On each component $\mathcal I$ the
minimizer in \QXref{Theorem}{thm:pairlap} is the weighted mean
\[
 c_i=\frac{\sum_{j\in\mathcal I}w_jg_j}
           {\sum_{j\in\mathcal I}w_j},\qquad i\in\mathcal I,
\]
since $\nF{D(g-c)}^2=\sum_iw_i(g_i-c_i)^2$.
For the local condition number, the product
$L_Ah=(B\mathbf1_n)\circ h-B(B^Th)$ costs $O(pn)$ operations
and avoids forming either the Jacobian or a dense $p\times p$ matrix.

\begin{example}[Aligned and orthogonal weight directions]\label{ex:paircontrast}
Let $m=n=8$ and define
\[
 S=\frac1{\sqrt2}\begin{bmatrix}1&-1\\1&1\end{bmatrix},
 \qquad P=\diag(S,I_2),\qquad W=\diag(I_2,S).
\]
The matrices
\[
 A_1=U_8\diag(P,P)U_8^T,\qquad A_2=U_8\diag(P,W)U_8^T
\]
are orthogonal and centrosymmetric, with $Q=A_j$ and $X=I_8$ in
each case. Put $u=(e_1-e_2)/\sqrt2$ and $v=(e_3-e_4)/\sqrt2$
in $\R^4$. The block $P$ contributes $(h_1-h_2)^2/2$ to the squared
derivative norm, while $W$ contributes $(h_3-h_4)^2/2$. Thus
\[
 L_{A_1}=2uu^T,\qquad L_{A_2}=uu^T+vv^T .
\]
Every individual block Jacobian has singular values $1,0,0,0$.
The two shared derivatives have norms $\sqrt2$ and $1$, respectively,
so the relative normwise condition numbers are $1$ and $1/\sqrt2$.
The maximizing weight directions coincide for $A_1$
and are orthogonal for $A_2$.

For $A_1$, choose $z=\mathbf1_4$ and $y_i=\exp(tu_i)$.
Since $\mathcal N=u^\perp$ and each parameter occurs twice,
the minimum in the finite bound is $\sqrt2\,|t|$.
Differentiability gives
$\nF{Q(y)-Q(z)}=\sqrt2\,|t|+o(|t|)$ as $t\to0$.

The scalar refinement of Chang and Li~\cite[Theorem~3.2]{ChangLi11}
gives the same
estimate for these two matrices. To see this, take $H=\diag(y)$,
$z=\mathbf1_4$ and $y$ close
to $z$. Each block factor $V$ is square orthogonal. Thus the
projector in \eqref{eq:CL} is $I_4$ and the minimizing scalar is
$\widehat\gamma=\tr(H)/\nF H^2$ in every block. Combining the two
scalar-adjusted bounds gives
\[
 \nF{Q(y)-Q(z)}
 \le \frac{2\nF{\widehat\gamma H-I_4}}{1-\nt{\widehat\gamma H-I_4}} .
\]
For $y_i=\exp(tu_i)$, $\mathbf1_4^Tu=0$ gives
$\widehat\gamma=1+O(t^2)$. The bound is $2|t|+O(t^2)$ for both
matrices. The actual first-order coefficients are $\sqrt2$ and $1$
because $u^TL_{A_1}u=2$ and $u^TL_{A_2}u=1$.
The same bounds can miss exact invariance. For
$y=(a,a,b,b)^T$ with distinct positive $a,b$ close to one, the
scalar-adjusted bound is positive. Yet both orthogonal factors
remain unchanged by \QXref{Theorem}{thm:pairlap}, since each
component lies within one of the pairs $\{1,2\}$ and $\{3,4\}$.

\end{example}

\FloatBarrier

\section{Applications and numerical experiments}\label{sec:alltests}
The original application and sensitivity computations used MATLAB R2024b
in double precision on 64-bit Windows with an Intel Core Ultra 9 275HX processor
and 32\,GB of RAM. We use the normalization in \eqref{eq:QX} throughout.
\QXref{Table}{tab:common} and \QXref{Figure}{fig:direction} evaluate
the formulas of \QXref{Section}{sec:comparison}. We compare unrounded
values. Equal printed values for an observation and a bound can
conceal a positive gap. The finite-difference discrepancies in
\QXref{Tables}{tab:sense} and~\ref{tab:weights} refer to the
original run and can vary with the arithmetic environment.

\subsection{Perturbation bounds and applications}\label{sec:num}
We begin with the diagonal family in \QXref{Theorem}{thm:gap}
and then consider weighted prediction and spectral collocation.

\begin{example}[Bounds under common hypotheses]\label{ex:family}

We evaluate all three perturbations in \eqref{eq:models} at
$\eta=\min\{10^{-6},10^{-2}/\kappa^2\}$.
This keeps the multiplier size fixed through $\kappa=100$ and
maintains the hypotheses of \QXref{Theorem}{thm:gap} as $\kappa$ increases.
In the two-sided case each multiplier has norm $\eta$.
The changes $x,q$ in \eqref{eq:metrics} can be evaluated without
subtracting nearly equal factors. After reflecting the second half
of the coordinates, the perturbed matrix consists of two copies of
\[
 \begin{bmatrix} 1&0&0\\ \xi&\kappa^{-1}&0\\ \zeta&0&1+z\end{bmatrix},
 \qquad
 (\xi,\zeta,z)=
 \begin{cases}
 (0,\eta/\sqrt2,0)&(\mathrm L),\\
 (\eta/(2\kappa),\eta/2,0)&(\mathrm R),\\
 (\eta/(2\kappa),\eta(1+\eta/\sqrt2)/2,\eta/\sqrt2)&(\mathrm{LR}).
 \end{cases}
\]
For $u=\sqrt{1+\zeta^2}$ and $w=\sqrt{u^2+\xi^2}$, two plane rotations give
the positive-diagonal triangular factor and the total orthogonal change
\begin{equation}\label{eq:rotations}
 R_*=\begin{bmatrix}
 w & \xi/(\kappa w) & \zeta(1+z)/w\\
 0 & u/(\kappa w) & -\xi\zeta(1+z)/(uw)\\
 0 & 0 & (1+z)/u
 \end{bmatrix},
 \qquad q=2\sqrt{\frac{w-1}{w}+\frac{w-u}{w}+\frac{u-1}{u}} .
\end{equation}
Thus $x=\sqrt2\,\nF{R_*-\diag(1,\kappa^{-1},1)}$.
For example, the three orthonormal columns for one block are
\[
 \frac{(1,\xi,\zeta)^T}{w},\qquad
 \frac{(-\xi,u^2,-\xi\zeta)^T}{uw},\qquad
 \frac{(-\zeta,0,1)^T}{u}.
\]
Their inner products with the block columns give $R_*$. The trace
of this orthogonal block is $1/w+u/w+1/u$, which gives $q$ in
\eqref{eq:rotations} after accounting for both copies.
To avoid cancellation we use
$w-1=(\xi^2+\zeta^2)/(w+1)$, $w-u=\xi^2/(w+u)$ and
$u-1=\zeta^2/(u+1)$.

\begin{table}[!htp]
\centering
\caption{Bounds and ratios for the same perturbed matrix in each row.
Panel (a) compares the changes with their multiplicative upper bounds.
Panel (b) gives the additive $Q$ estimates and the ratios of additive to
multiplicative bounds. All sufficient conditions hold.}\label{tab:common}
\begingroup
\footnotesize
\setlength{\tabcolsep}{2.2pt}
\renewcommand{\arraystretch}{1.11}
\textbf{(a) Multiplicative estimates and factor changes}\par\smallskip
\begin{QXtabular}{@{}lrrrrrrr@{}}
\toprule
& & \multicolumn{3}{c}{$X$} & \multicolumn{3}{c}{$Q$}\\
\cmidrule(lr){3-5}\cmidrule(l){6-8}
Model & $\kappa$ & $x$ & Weak & Strong & $q$ & Weak & Strong\\
\midrule
L & 1 & \e{1.000}{-6} & \e{1.414}{-6} & \e{1.000}{-6} & \e{1.41421356237}{-6} & \e{1.41421747660}{-6} & \e{1.41421618370}{-6} \\
L & 10 & \e{1.000}{-6} & \e{1.414}{-6} & \e{1.000}{-6} & \e{1.41421356237}{-6} & \e{1.41421747660}{-6} & \e{1.41421618370}{-6} \\
L & 100 & \e{1.000}{-6} & \e{1.414}{-6} & \e{1.000}{-6} & \e{1.41421356237}{-6} & \e{1.41421747660}{-6} & \e{1.41421618370}{-6} \\
L & 1000 & \e{1.000}{-8} & \e{1.414}{-8} & \e{1.000}{-8} & \e{1.41421356237}{-8} & \e{1.41421360152}{-8} & \e{1.41421358859}{-8} \\
L & 10000 & \e{1.000}{-10} & \e{1.414}{-10} & \e{1.000}{-10} & \e{1.41421356237}{-10} & \e{1.41421356276}{-10} & \e{1.41421356264}{-10} \\
\midrule
R & 1 & \e{1.000}{-6} & \e{1.414}{-6} & \e{1.000}{-6} & \e{1.41421356237}{-6} & \e{1.41421768371}{-6} & \e{1.41421618370}{-6} \\
R & 10 & \e{7.071}{-7} & \e{1.414}{-5} & \e{7.106}{-7} & \e{1.00498756211}{-6} & \e{1.41425477688}{-5} & \e{1.00498888588}{-6} \\
R & 100 & \e{7.071}{-7} & \e{1.414}{-4} & \e{7.071}{-7} & \e{1.00004999875}{-6} & \e{1.41462582516}{-4} & \e{1.00005130954}{-6} \\
R & 1000 & \e{7.071}{-9} & \e{1.414}{-5} & \e{7.071}{-9} & \e{1.00000050000}{-8} & \e{1.41425477688}{-5} & \e{1.00000051311}{-8} \\
R & 10000 & \e{7.071}{-11} & \e{1.414}{-6} & \e{7.071}{-11} & \e{1.00000000500}{-10} & \e{1.41421768371}{-6} & \e{1.00000000513}{-10} \\
\midrule
LR & 1 & \e{1.414}{-6} & \e{2.828}{-6} & \e{1.414}{-6} & \e{1.41421406237}{-6} & \e{1.41422742642}{-6} & \e{1.41422068371}{-6} \\
LR & 10 & \e{1.225}{-6} & \e{1.556}{-5} & \e{1.227}{-6} & \e{1.00498826571}{-6} & \e{1.41426279715}{-5} & \e{1.00499253548}{-6} \\
LR & 100 & \e{1.225}{-6} & \e{1.429}{-4} & \e{1.225}{-6} & \e{1.00005070582}{-6} & \e{1.41463367663}{-4} & \e{1.00005494862}{-6} \\
LR & 1000 & \e{1.225}{-8} & \e{1.416}{-5} & \e{1.225}{-8} & \e{1.00000050707}{-8} & \e{1.41425485519}{-5} & \e{1.00000054950}{-8} \\
LR & 10000 & \e{1.225}{-10} & \e{1.414}{-6} & \e{1.225}{-10} & \e{1.00000000507}{-10} & \e{1.41421768449}{-6} & \e{1.00000000549}{-10} \\
\bottomrule
\end{QXtabular}

\medskip
\textbf{(b) Additive estimates for $Q$ and bound ratios}\par\smallskip
\setlength{\tabcolsep}{2.95pt}
\begin{QXtabular}{@{}lrrrrrrrrr@{}}
\toprule
 & & \multicolumn{3}{c}{Additive bounds for $Q$}
 & \multicolumn{2}{c}{Weak ratios} & \multicolumn{3}{c}{Strong ratios}\\
\cmidrule(lr){3-5}\cmidrule(lr){6-7}\cmidrule(l){8-10}
Model & $\kappa$ & $B_Q^{\rm a,w}$ & $B_Q^{\rm a}$ & $B_Q^{\rm a,*}$
 & $R_X^{\rm w}$ & $R_Q^{\rm w}$ & $R_X$ & $R_Q$ & $R_Q^*$\\
\midrule
L & 1 & \e{1.074}{-5} & \e{4.828}{-6} & \e{1.414}{-6} & 4.18 & 7.60 & 1.41 & 3.41 & 1.000002 \\
L & 10 & \e{5.420}{-5} & \e{4.830}{-5} & \e{1.415}{-5} & 29.72 & 38.32 & 10.05 & 34.15 & 10.00 \\
L & 100 & \e{4.888}{-4} & \e{6.571}{-4} & \e{1.944}{-4} & 295.69 & 345.60 & 101.03 & 464.63 & 137.48 \\
L & 1000 & \e{4.834}{-5} & \e{2.225}{-4} & \e{6.583}{-5} & 2956.80 & 3418.40 & 1010.21 & 15732.94 & 4655.10 \\
L & 10000 & \e{4.829}{-6} & \e{1.790}{-4} & \e{5.298}{-5} & 29567.96 & 34146.32 & 10102.05 & 1266012.05 & 374590.48 \\
\midrule
R & 1 & \e{1.074}{-5} & \e{4.828}{-6} & \e{1.414}{-6} & 4.18 & 7.60 & 1.41 & 3.41 & 1.000002 \\
R & 10 & \e{3.851}{-5} & \e{3.432}{-5} & \e{1.005}{-5} & 2.11 & 2.72 & 10.05 & 34.15 & 10.00 \\
R & 100 & \e{3.456}{-4} & \e{4.280}{-4} & \e{1.263}{-4} & 2.09 & 2.44 & 100.72 & 428.03 & 126.27 \\
R & 1000 & \e{3.418}{-5} & \e{1.207}{-4} & \e{3.561}{-5} & 2.09 & 2.42 & 1007.17 & 12072.66 & 3561.36 \\
R & 10000 & \e{3.415}{-6} & \e{9.000}{-5} & \e{2.655}{-5} & 2.09 & 2.41 & 10071.73 & 899984.32 & 265490.07 \\
\midrule
LR & 1 & \e{1.519}{-5} & \e{6.828}{-6} & \e{2.000}{-6} & 2.96 & 10.74 & 1.41 & 4.83 & 1.41 \\
LR & 10 & \e{6.649}{-5} & \e{5.926}{-5} & \e{1.736}{-5} & 3.31 & 4.70 & 10.05 & 58.97 & 17.27 \\
LR & 100 & \e{5.986}{-4} & \e{8.540}{-4} & \e{2.533}{-4} & 3.59 & 4.23 & 101.26 & 853.92 & 253.25 \\
LR & 1000 & \e{5.921}{-5} & \e{3.217}{-4} & \e{9.540}{-5} & 3.62 & 4.19 & 1012.56 & 32167.36 & 9539.91 \\
LR & 10000 & \e{5.914}{-6} & \e{2.685}{-4} & \e{7.961}{-5} & 3.62 & 4.18 & 10125.57 & 2684508.11 & 796147.44 \\
\bottomrule
\end{QXtabular}

\smallskip
\begin{minipage}{.963\linewidth}
\footnotesize
Here $R_Q^{\rm w}=B_Q^{\rm a,w}/B_Q^{\rm m,w}$,
$R_Q=B_Q^{\rm a}/B_Q^{\rm m}$ and $R_Q^*=B_Q^{\rm a,*}/B_Q^{\rm m}$.
The additional digits distinguish close bounds and ratios near one.
All ratios use unrounded estimates.
\end{minipage}
\endgroup
\end{table}

Across \QXref{Table}{tab:common}, $4h_Xs<0.049$, $b$ in
\eqref{eq:AQ} is below $0.0125$, $\beta<0.000203$ and
$2\sqrt2\,a$ in \QXref{Theorem}{thm:T-strong} is below $\e{4.01}{-6}$.
At $\kappa=100$ in the left model, the multiplicative $Q$ bounds
differ by $\e{1.293}{-12}$, with the strong estimate smaller as in
\eqref{eq:Q-order}. The additive estimates go in the opposite
direction, with $B_Q^{\rm a,w}=\e{4.88756}{-4}$ and
$B_Q^{\rm a}=\e{6.57090}{-4}$. This accounts for
$R_Q=464.63$ exceeding $R_Q^{\rm w}=345.60$.
The inequality $B_Q^{\rm a}>B_Q^{\rm a,w}$ holds in nine of the
fifteen rows. Using $1/(1-b)$ in place of $2+\sqrt2$ gives
$R_Q^*=137.48$, $126.27$ and $253.25$ at $\kappa=100$ for
$\mathrm L$, $\mathrm R$ and $\mathrm{LR}$, respectively.

Across the displayed rows the largest relative excesses
$B_X^{\rm m}/x-1$ and $B_Q^{\rm m}/q-1$ are
$\e{4.94}{-3}$ and $\e{4.68}{-6}$, respectively.
For the right and simultaneous models the weak ratios level off
as $\kappa$ increases, whereas the strong ratios continue to grow.

Two rows of \QXref{Table}{tab:common} illustrate the effect of
equilibration. The left cases $\kappa=100$ and $\kappa=1$ both
use $\eta=10^{-6}$.
Since $(I_6+\eta Z_1)A_{100}S_{100}=I_6+\eta Z_1$, equilibration
turns the first pair into the second. The change $q$ and its
multiplicative bound stay fixed, while $R_Q^*$ falls from $137.48$
to $1.000002$, consistent with \eqref{eq:equil}.

\begin{samepage}
\QXref{Figure}{fig:direction} varies the direction of $E=\eta Z_p$
at $F=0$. For $\kappa=100$, decreasing $p$ from $1$ to $0$ reduces
$R_X$ from $101.03$ to $1.00015$ and $R_Q$ from $464.63$ to $3.42628$.
We evaluate $p=0$ separately since the logarithmic axis starts at
$10^{-6}$. At $p=1$ the multiplier acts on columns of norm one.
At $p=0$ it acts on columns of norm $\kappa^{-1}$. The two terms
in $d^2/\eta^2=p^2+(1-p^2)/\kappa^2$ are equal at
$p=1/\sqrt{1+\kappa^2}$, close to $1/\kappa$ for large $\kappa$.
\par\end{samepage}
\end{example}

\begin{figure}[!htb]
\centering
\begingroup
\pgfplotsset{qxplot/.style={
width=.47\linewidth,height=5.4cm,scale only axis=false,
xlabel={Direction parameter $p$},xtick={1e-6,1e-4,1e-2,1},xmin=1e-6,xmax=1,
grid=major,major grid style={draw=black!13,line width=.25pt},minor tick num=0,
axis lines=left,axis line style={black!76,line width=.65pt,-},tick style={black!76,line width=.6pt},
tick align=outside,tick label style={font=\footnotesize},label style={font=\small},
title style={font=\small},legend style={font=\footnotesize,at={(.025,.975)},
anchor=north west,fill=white,draw=none,inner sep=2pt,cells={anchor=west}}}}
\begin{tikzpicture}
\begin{loglogaxis}[qxplot,title={(a) $\kappa_2(A)=10^{2}$},ymin=.75,ymax=1e3,ytick={1,10,100,1000}]
\addplot[inkA,line width=1.2pt,line cap=round,no marks] coordinates {
(1e-06,1.000149337) (1.122018454e-06,1.000149338) (1.258925412e-06,1.000149339) (1.412537545e-06,1.000149342)
(1.584893192e-06,1.000149344) (1.77827941e-06,1.000149347) (1.995262315e-06,1.000149351) (2.238721139e-06,1.000149357)
(2.511886432e-06,1.000149363) (2.818382931e-06,1.000149371) (3.16227766e-06,1.000149382) (3.548133892e-06,1.000149395)
(3.981071706e-06,1.000149411) (4.466835922e-06,1.000149431) (5.011872336e-06,1.000149457) (5.623413252e-06,1.00014949)
(6.309573445e-06,1.000149531) (7.079457844e-06,1.000149582) (7.943282347e-06,1.000149647) (8.912509381e-06,1.000149729)
(1e-05,1.000149832) (1.122018454e-05,1.000149961) (1.258925412e-05,1.000150124) (1.412537545e-05,1.000150329)
(1.584893192e-05,1.000150588) (1.77827941e-05,1.000150913) (1.995262315e-05,1.000151322) (2.238721139e-05,1.000151838)
(2.511886432e-05,1.000152487) (2.818382931e-05,1.000153304) (3.16227766e-05,1.000154332) (3.548133892e-05,1.000155627)
(3.981071706e-05,1.000157257) (4.466835922e-05,1.000159309) (5.011872336e-05,1.000161893) (5.623413252e-05,1.000165145)
(6.309573445e-05,1.00016924) (7.079457844e-05,1.000174394) (7.943282347e-05,1.000180884) (8.912509381e-05,1.000189053)
(0.0001,1.000199338) (0.0001122018454,1.000212285) (0.0001258925412,1.000228585) (0.0001412537545,1.000249105)
(0.0001584893192,1.000274937) (0.000177827941,1.000307457) (0.0001995262315,1.000348395) (0.0002238721139,1.000399931)
(0.0002511886432,1.000464808) (0.0002818382931,1.000546476) (0.000316227766,1.000649281) (0.0003548133892,1.00077869)
(0.0003981071706,1.000941583) (0.0004466835922,1.001146615) (0.0005011872336,1.001404675) (0.0005623413252,1.001729459)
(0.0006309573445,1.002138188) (0.0007079457844,1.00265251) (0.0007943282347,1.00329963) (0.0008912509381,1.004113711)
(0.001,1.005137642) (0.001122018454,1.006425214) (0.001258925412,1.008043834) (0.001412537545,1.010077868)
(0.001584893192,1.012632757) (0.00177827941,1.015840038) (0.001995262315,1.019863429) (0.002238721139,1.024906126)
(0.002511886432,1.031219455) (0.002818382931,1.039112941) (0.00316227766,1.048965822) (0.003548133892,1.06123984)
(0.003981071706,1.076493004) (0.004466835922,1.095393726) (0.005011872336,1.118734516) (0.005623413252,1.147444145)
(0.006309573445,1.182597135) (0.007079457844,1.225419582) (0.007943282347,1.277290812) (0.008912509381,1.339741261)
(0.01,1.414448) (0.01122018454,1.503230386) (0.01258925412,1.608048868) (0.01412537545,1.731009946)
(0.01584893192,1.874379497) (0.0177827941,2.040605593) (0.01995262315,2.232350674) (0.02238721139,2.452532176)
(0.02511886432,2.704370288) (0.02818382931,2.991441672) (0.0316227766,3.317738355) (0.03548133892,3.687731565)
(0.03981071706,4.106440764) (0.04466835922,4.579508604) (0.05011872336,5.113282802) (0.05623413252,5.714906227)
(0.06309573445,6.392416612) (0.07079457844,7.154857511) (0.07943282347,8.012402216) (0.08912509381,8.976492581)
(0.1,10.05999481) (0.1122018454,11.27737456) (0.1258925412,12.64489398) (0.1412537545,14.18083357)
(0.1584893192,15.9057421) (0.177827941,17.84271855) (0.1995262315,20.01773004) (0.2238721139,22.4599708)
(0.2511886432,25.20226767) (0.2818382931,28.28153864) (0.316227766,31.73931156) (0.3548133892,35.62231177)
(0.3981071706,39.98312843) (0.4466835922,44.88097098) (0.5011872336,50.38252921) (0.5623413252,56.56295267)
(0.6309573445,63.50696787) (0.7079457844,71.31015537) (0.7943282347,80.08041271) (0.8912509381,89.93963461)
(1,101.025648)};
\addlegendentry{$R_X$}
\addplot[inkB,line width=1.2pt,dash pattern=on 3.6pt off 2.1pt,no marks] coordinates {
(1e-06,3.426283126) (1.122018454e-06,3.426283131) (1.258925412e-06,3.426283136) (1.412537545e-06,3.426283143)
(1.584893192e-06,3.426283152) (1.77827941e-06,3.426283163) (1.995262315e-06,3.426283177) (2.238721139e-06,3.426283195)
(2.511886432e-06,3.426283217) (2.818382931e-06,3.426283246) (3.16227766e-06,3.426283281) (3.548133892e-06,3.426283325)
(3.981071706e-06,3.426283381) (4.466835922e-06,3.426283452) (5.011872336e-06,3.426283541) (5.623413252e-06,3.426283653)
(6.309573445e-06,3.426283793) (7.079457844e-06,3.426283971) (7.943282347e-06,3.426284194) (8.912509381e-06,3.426284474)
(1e-05,3.426284828) (1.122018454e-05,3.426285273) (1.258925412e-05,3.426285833) (1.412537545e-05,3.426286539)
(1.584893192e-05,3.426287427) (1.77827941e-05,3.426288545) (1.995262315e-05,3.426289953) (2.238721139e-05,3.426291724)
(2.511886432e-05,3.426293955) (2.818382931e-05,3.426296764) (3.16227766e-05,3.426300299) (3.548133892e-05,3.42630475)
(3.981071706e-05,3.426310353) (4.466835922e-05,3.426317408) (5.011872336e-05,3.426326288) (5.623413252e-05,3.426337468)
(6.309573445e-05,3.426351543) (7.079457844e-05,3.426369262) (7.943282347e-05,3.426391569) (8.912509381e-05,3.426419652)
(0.0001,3.426455006) (0.0001122018454,3.426499513) (0.0001258925412,3.426555543) (0.0001412537545,3.426626079)
(0.0001584893192,3.426714878) (0.000177827941,3.426826665) (0.0001995262315,3.426967391) (0.0002238721139,3.427144547)
(0.0002511886432,3.42736756) (0.0002818382931,3.427648297) (0.000316227766,3.428001691) (0.0003548133892,3.428446537)
(0.0003981071706,3.429006483) (0.0004466835922,3.429711285) (0.0005011872336,3.430598375) (0.0005623413252,3.431714832)
(0.0006309573445,3.433119857) (0.0007079457844,3.43488787) (0.0007943282347,3.437112388) (0.0008912509381,3.439910865)
(0.001,3.44343074) (0.001122018454,3.447856944) (0.001258925412,3.453421224) (0.001412537545,3.460413649)
(0.001584893192,3.469196763) (0.00177827941,3.480222866) (0.001995262315,3.494054958) (0.002238721139,3.511391882)
(0.002511886432,3.533098109) (0.002818382931,3.560238487) (0.00316227766,3.594117951) (0.003548133892,3.636325765)
(0.003981071706,3.688783167) (0.004466835922,3.753792523) (0.005011872336,3.834085134) (0.005623413252,3.932864146)
(0.006309573445,4.053838671) (0.007079457844,4.201245822) (0.007943282347,4.379859105) (0.008912509381,4.594984596)
(0.01,4.852450007) (0.01122018454,5.158595265) (0.01258925412,5.520275302) (0.01412537545,5.944885586)
(0.01584893192,6.440418522) (0.0177827941,7.01555499) (0.01995262315,7.679791451) (0.02238721139,8.443600314)
(0.02511886432,9.318620321) (0.02818382931,10.31787434) (0.0316227766,11.45601377) (0.03548133892,12.74959103)
(0.03981071706,14.21736402) (0.04466835922,15.88063853) (0.05011872336,17.76365695) (0.05623413252,19.89404316)
(0.06309573445,22.30331608) (0.07079457844,25.02748669) (0.07943282347,28.10775595) (0.08912509381,31.59133524)
(0.1,35.532415) (0.1122018454,39.99331313) (0.1258925412,45.04584195) (0.1412537545,50.77294118)
(0.1584893192,57.27063598) (0.177827941,64.65039278) (0.1995262315,73.04196388) (0.2238721139,82.59683365)
(0.2511886432,93.49240757) (0.2818382931,105.9371209) (0.316227766,120.1766889) (0.3548133892,136.501777)
(0.3981071706,155.2574427) (0.4466835922,176.8547935) (0.5011872336,201.7854204) (0.5623413252,230.6393227)
(0.6309573445,264.1272276) (0.7079457844,303.1084619) (0.7943282347,348.6258531) (0.8912509381,401.949557)
(1,464.63225)};
\addlegendentry{$R_Q$}
\end{loglogaxis}
\end{tikzpicture}\hspace{.02\linewidth}\begin{tikzpicture}
\begin{loglogaxis}[qxplot,title={(b) $\kappa_2(A)=10^{4}$},ymin=.75,ymax=4e6,ytick={1,1e2,1e4,1e6}]
\addplot[inkA,line width=1.2pt,line cap=round,no marks] coordinates {
(1e-06,1.000051004) (1.122018454e-06,1.000063949) (1.258925412e-06,1.000080247) (1.412537545e-06,1.000100763)
(1.584893192e-06,1.000126592) (1.77827941e-06,1.000159107) (1.995262315e-06,1.000200039) (2.238721139e-06,1.000251568)
(2.511886432e-06,1.000316434) (2.818382931e-06,1.000398091) (3.16227766e-06,1.000500881) (3.548133892e-06,1.000630271)
(3.981071706e-06,1.000793139) (4.466835922e-06,1.000998141) (5.011872336e-06,1.001256163) (5.623413252e-06,1.001580899)
(6.309573445e-06,1.001989568) (7.079457844e-06,1.002503814) (7.943282347e-06,1.003150837) (8.912509381e-06,1.003964798)
(1e-05,1.004988577) (1.122018454e-05,1.006275957) (1.258925412e-05,1.007894335) (1.412537545e-05,1.009928063)
(1.584893192e-05,1.012482568) (1.77827941e-05,1.015689363) (1.995262315e-05,1.01971214) (2.238721139e-05,1.024754061)
(2.511886432e-05,1.031066407) (2.818382931e-05,1.03895865) (3.16227766e-05,1.048809953) (3.548133892e-05,1.061081967)
(3.981071706e-05,1.07633258) (4.466835922e-05,1.095230053) (5.011872336e-05,1.118566695) (5.623413252e-05,1.147271021)
(6.309573445e-05,1.182417222) (7.079457844e-05,1.225230967) (7.943282347e-05,1.277091038) (8.912509381e-05,1.339527175)
(0.0001,1.414215566) (0.0001122018454,1.502974455) (0.0001258925412,1.607762891) (0.0001412537545,1.730685613)
(0.0001584893192,1.874006298) (0.000177827941,2.040170251) (0.0001995262315,2.231836452) (0.0002238721139,2.451917989)
(0.0002511886432,2.703629593) (0.0002818382931,2.990541063) (0.000316227766,3.316635792) (0.0003548133892,3.686374142)
(0.0003981071706,4.1047619) (0.0004466835922,4.577424492) (0.0005011872336,5.110687947) (0.0005623413252,5.711667819)
(0.0006309573445,6.388367436) (0.0007079457844,7.149787014) (0.0007943282347,8.006045264) (0.0008912509381,8.968515274)
(0.001,10.04997662) (0.001122018454,11.26478584) (0.001258925412,12.62906757) (0.001412537545,14.16092903)
(0.001584893192,15.88070065) (0.00177827941,17.81120621) (0.001995262315,19.97806592) (0.002238721139,22.41003664)
(0.002511886432,25.13939378) (0.002818382931,28.20235977) (0.00316227766,31.6395851) (0.003548133892,35.49668805)
(0.003981071706,39.82486052) (0.004466835922,44.68154786) (0.005011872336,50.13121182) (0.005623413252,56.24618684)
(0.006309573445,63.10764099) (0.007079457844,70.80665435) (0.007943282347,79.44542942) (0.008912509381,89.13864942)
(0.01,100.0150029) (0.01122018454,112.2188947) (0.01258925412,125.9123667) (0.01412537545,141.2772534)
(0.01584893192,158.5176018) (0.0177827941,177.8623877) (0.01995262315,199.568565) (0.02238721139,223.9244894)
(0.02511886432,251.2537621) (0.02818382931,281.9195458) (0.0316227766,316.3294114) (0.03548133892,354.9407814)
(0.03981071706,398.2670431) (0.04466835922,446.8844172) (0.05011872336,501.439673) (0.05623413252,562.6587992)
(0.06309573445,631.3567482) (0.07079457844,708.4483897) (0.07943282347,794.9608269) (0.08912509381,892.0472474)
(0.1,1001.002506) (0.1122018454,1123.280659) (0.1258925412,1260.514706) (0.1412537545,1414.538819)
(0.1584893192,1587.413389) (0.177827941,1781.453267) (0.1995262315,1999.259604) (0.2238721139,2243.755802)
(0.2511886432,2518.228103) (0.2818382931,2826.371484) (0.316227766,3172.341569) (0.3548133892,3560.813425)
(0.3981071706,3997.048226) (0.4466835922,4486.968923) (0.5011872336,5037.246286) (0.5623413252,5655.396854)
(0.6309573445,6349.894687) (0.7079457844,7130.299079) (0.7943282347,8007.400879) (0.8912509381,8993.39051)
(1,10102.05149)};
\addlegendentry{$R_X$}
\addplot[inkB,line width=1.2pt,dash pattern=on 3.6pt off 2.1pt,no marks] coordinates {
(1e-06,3.426456567) (1.122018454e-06,3.426501079) (1.258925412e-06,3.426557115) (1.412537545e-06,3.426627658)
(1.584893192e-06,3.426716465) (1.77827941e-06,3.426828263) (1.995262315e-06,3.426969003) (2.238721139e-06,3.427146177)
(2.511886432e-06,3.427369212) (2.818382931e-06,3.427649976) (3.16227766e-06,3.428003405) (3.548133892e-06,3.428448295)
(3.981071706e-06,3.429008296) (4.466835922e-06,3.429713167) (5.011872336e-06,3.430600344) (5.623413252e-06,3.431716911)
(6.309573445e-06,3.433122074) (7.079457844e-06,3.434890261) (7.943282347e-06,3.437114996) (8.912509381e-06,3.439913748)
(1e-05,3.443433967) (1.122018454e-05,3.447860604) (1.258925412e-05,3.453425427) (1.412537545e-05,3.460418533)
(1.584893192e-05,3.469202501) (1.77827941e-05,3.480229672) (1.995262315e-05,3.4940631) (2.238721139e-05,3.51140169)
(2.511886432e-05,3.533109992) (2.818382931e-05,3.560252944) (3.16227766e-05,3.594135594) (3.548133892e-05,3.636347334)
(3.981071706e-05,3.688809552) (4.466835922e-05,3.753824781) (5.011872336e-05,3.834124507) (5.623413252e-05,3.932912078)
(6.309573445e-05,4.053896808) (7.079457844e-05,4.201316015) (7.943282347e-05,4.3799434) (8.912509381e-05,4.595085213)
(0.0001,4.852569316) (0.0001122018454,5.158735753) (0.0001258925412,5.520439536) (0.0001412537545,5.945076177)
(0.0001584893192,6.440638073) (0.000177827941,7.015806036) (0.0001995262315,7.680076362) (0.0002238721139,8.44392116)
(0.0002511886432,9.318978657) (0.0002818382931,10.31827088) (0.000316227766,11.45644792) (0.0003548133892,12.75006015)
(0.0003981071706,14.21786242) (0.0004466835922,15.88115602) (0.0005011872336,17.76417665) (0.0005623413252,19.8945385)
(0.0006309573445,22.30374652) (0.0007079457844,25.02779154) (0.0007943282347,28.10784569) (0.0008912509381,31.5910792)
(0.001,35.53162384) (0.001122018454,39.99171415) (0.001258925412,45.04304405) (0.001412537545,50.76838535)
(0.001584893192,57.26352515) (0.00177827941,64.6395927) (0.001995262315,73.02586283) (0.002238721139,82.57314392)
(0.002511886432,93.45788461) (0.002818382931,105.8871658) (0.00316227766,120.1047858) (0.003548133892,136.3986962)
(0.003981071706,155.1101125) (0.004466835922,176.6447012) (0.005011872336,201.4863463) (0.005623413252,230.214127)
(0.006309573445,263.5232908) (0.007079457844,302.2512134) (0.007943282347,347.4095779) (0.008912509381,400.2243262)
(0.01,462.1853273) (0.01122018454,535.1082027) (0.01258925412,621.2113737) (0.01412537545,723.2121784)
(0.01584893192,844.4468954) (0.0177827941,989.0207481) (0.01995262315,1161.99553) (0.02238721139,1369.624453)
(0.02511886432,1619.646308) (0.02818382931,1921.65412) (0.0316227766,2287.557441) (0.03548133892,2732.162338)
(0.03981071706,3273.89939) (0.04466835922,3935.73785) (0.05011872336,4746.33404) (0.05623413252,5741.474533)
(0.06309573445,6965.890423) (0.07079457844,8475.538881) (0.07943282347,10340.47325) (0.08912509381,12648.45462)
(0.1,15509.49795) (0.1122018454,19061.59603) (0.1258925412,23477.92909) (0.1412537545,28975.94811)
(0.1584893192,35828.82285) (0.177827941,44379.87498) (0.1995262315,55060.78136) (0.2238721139,68414.54122)
(0.2511886432,85124.46607) (0.2818382931,106050.7883) (0.316227766,132276.9141) (0.3548133892,165167.8925)
(0.3981071706,206444.3729) (0.4466835922,258276.2164) (0.5011872336,323401.0715) (0.5623413252,405274.6991)
(0.6309573445,508261.7233) (0.7079457844,637877.937) (0.7943282347,801098.4553) (0.8912509381,1006750.135)
(1,1266012.053)};
\addlegendentry{$R_Q$}
\end{loglogaxis}
\end{tikzpicture}
\endgroup
\caption{Effect of the left perturbation direction on the strong ratios
in \QXref{Theorem}{thm:gap}. In each panel the matrix and the multiplier
norm $\eta=10^{-2}/\kappa^2$ are fixed. The horizontal axis varies
the component of the multiplier acting on the unit columns.
Both axes are logarithmic.}\label{fig:direction}
\end{figure}
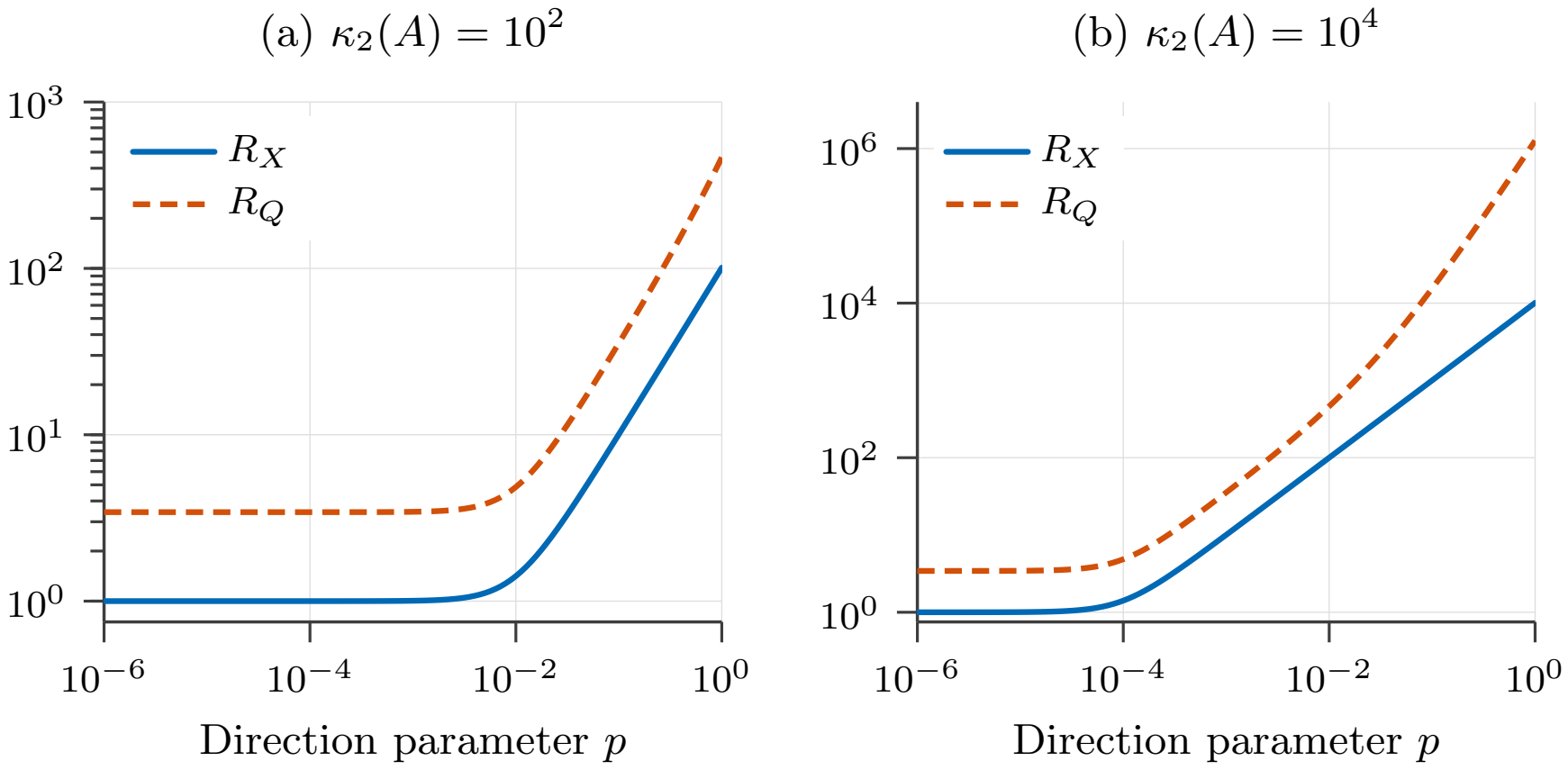

\begin{example}[Weighted forward--backward prediction]\label{ex:fblp}
For a rectangular test we use the construction of Tufts and
Kumaresan~\cite{TuftsKumaresan82}. Define
\[
 s_t=\cos(0.2\pi t)+\cos(0.23\pi t+0.4)+0.5\cos(0.6\pi t+1)
       +\sigma\sin(2.3t^2),\qquad 0\le t\le35,
\]
at integer $t$. Stack $T=(s_{i+11-j})\in\R^{24\times12}$ above
$R_{24}TR_{12}$ to form $A\in\R^{48\times12}$. Apply the paired
row perturbation $E=\diag(w_1,\ldots,w_{48})$ with
$w_i=10^{-6}\cos^2(\pi(i-1)/47)$. For $\sigma=10^{-1}$ and $10^{-3}$
both sets of tests hold, including $b\le1/\sqrt2$ in \eqref{eq:AQ}.
For these two inputs, as $\kappa_2(A)$ increases from $31.04$ to
$3084.93$, $R_X$ increases from $3.76$ to $4.12$ and $R_Q$ from
$140.41$ to $16297.44$. At $\sigma=10^{-3}$ the measured values
$x=\e{1.1476}{-6}$ and $q=\e{1.1609}{-6}$ lie below the corresponding
multiplicative estimates $\e{2.2758}{-6}$ and $\e{1.16093}{-6}$.

In order of decreasing $\sigma$ from $10^{-1}$ to $10^{-7}$
in steps of two powers of ten, the values of $4h_Xs$ in
\eqref{eq:Atests} are approximately $0.001585$, $0.1836$, $19.86$
and $\e{1.707}{4}$. The last two exceed one. We therefore report
strong ratios only for the first two inputs.
\end{example}

We next consider spectral collocation in a symmetric double well.
Write $y_*=\nF{\Delta XX^{-1}}$ and evaluate the changes by
\QXref{Lemma}{lem:reduction}. For the escape problem introduced in
\QXref{Section}{sec:intro}, take $x\in(-1,1)$,
$U(x)=4(x^2-1/4)^2$, friction $\gamma(x)=1+4x^2$,
thermal energy $\vartheta>0$ and absorbing endpoints.
The backward generator and the forward operator in the It\^o model
with drift $-U'/\gamma$ and diffusivity $\vartheta/\gamma$ are
formal adjoints,
\[
 L_b f=\frac{\vartheta f''-U'f'}{\gamma},\qquad
 L_f g=\left(\frac{\vartheta g}{\gamma}\right)''
           +\left(\frac{U'g}{\gamma}\right)'.
\]
Both commute with reflection. We impose zero boundary values and
use Chebyshev collocation with the rectangular construction of Driscoll and Hale~\cite{DriscollHale16} for oversampling.
Let $x_j=\cos(j\pi/N)$, $0\le j\le N$, be the Lobatto points.
There are $n=N-1$ interior unknowns. For square collocation
$y_i=x_i$ at the interior points. For $m>n$ use the Gauss points
$y_i=\cos((2i-1)\pi/(2m))$, $1\le i\le m$.
Let $P$ be the $m\times(N+1)$ barycentric interpolation matrix
from the Lobatto grid to the equation points \cite{BerrutTrefethen04}.
For the first Lobatto differentiation matrix $D^{(1)}$ put
$D^{(2)}=(D^{(1)})^2$. Write $\widehat D^{(j)}$ for the interior
columns of $PD^{(j)}$ and $\widehat D_U$ for those of
$PD^{(1)}\diag(U'(x_0),\ldots,U'(x_N))$.
With $\Gamma_y=\diag(\gamma(y_i))$ and
$\Gamma_x=\diag(\gamma(x_j))_{j=1}^n$, the two matrices are
\[
 A_b=\Gamma_y^{-1}
 \big(\vartheta\widehat D^{(2)}-\diag(U'(y_i))\widehat D^{(1)}\big),
 \qquad A_f=(\vartheta\widehat D^{(2)}+\widehat D_U)\Gamma_x^{-1}.
\]
The grids are symmetric, $U'$ is odd and $\gamma$ is even, so both
matrices are centrosymmetric. We use $\vartheta=1/2$ and full column
rank matrices throughout these tests.

Write $\psi(s)=\cos(\pi s)$. Replacing $\gamma$ by
$\gamma(1+\varepsilon\psi)$ with $|\varepsilon|<1$ produces a left
multiplier for $A_b$ and a right multiplier for $A_f$, with
\[
 E_\gamma=\diag\big((1+\varepsilon\psi(y_i))^{-1}-1\big),\qquad
 F_\gamma=\diag\big((1+\varepsilon\psi(x_j))^{-1}-1\big).
\]
The scalar $\tau$ in these examples denotes a relative change in thermal
energy, $\vartheta\mapsto(1+\tau)\vartheta$. The corresponding additive
changes are $D_b=\tau\vartheta\Gamma_y^{-1}\widehat D^{(2)}$ and
$D_f=\tau\vartheta\widehat D^{(2)}\Gamma_x^{-1}$, respectively.
For any full column rank $A$, $E=DA^\dagger$ gives $EA=D$.
For square nonsingular $A$ one may also take $F=A^{-1}D$.
The MATLAB code forms the temperature increments directly
and evaluates $(1+v)^{-1}-1$ as $-v/(1+v)$ for $v=\varepsilon\psi$.
These formulas avoid subtraction of nearly equal quantities.

\begin{example}[A left multiplier and the blockwise QR bound]\label{ex:left}
For $A_b$ use $E=E_\gamma$ at $\varepsilon=10^{-3}$ or
$E=D_bA_b^\dagger$ at $\tau=10^{-5}$. The four sizes in
\QXref{Table}{tab:left} cover all row and column parities.
We use the same estimate $c_{\rm CL}$ for both outputs.
The separate refinements of Chang and Li~\cite[Theorems~3.2--3.3]{ChangLi11}
are discussed in \QXref{Example}{ex:paircontrast} and
\QXref{Section}{sec:left}. The strong bound for $y_*$ exceeds the measured change by
$0.165\%$--$0.402\%$ across the eight cases. At $(70,32)$ the
friction perturbation gives $y_*=\e{4.529}{-3}$. The projected
estimate is $\e{4.545}{-3}$ and the blockwise estimate is
$\e{6.26}{-3}$. For the temperature perturbations the relative
excess of the strong $Q$ estimate is larger, between $50.6\%$ and
$53.9\%$, because its linear term is small compared with $\nF E$.
\begin{table}[htbp]
\centering
\caption{Left perturbations of the backward matrix.  The column $c_{\rm CL}$ combines the bounds of Chang and Li~\cite[Theorem~3.1]{ChangLi11} as in \eqref{eq:CL}. The last column uses the first bound in \eqref{eq:L-strongQ}.}
\small\setlength{\tabcolsep}{3pt}
\begin{QXtabular}{@{}llccccccccc@{}}
\toprule
& & & \multicolumn{4}{c}{$\nF{\Delta XX^{-1}}$} & & \multicolumn{3}{c}{$\nF{\Delta Q}$}\\
\cmidrule(lr){4-7}\cmidrule(l){9-11}
$(m,n)$ & $\kappa_2(A)$ & $\nF E$ & Obs. & \eqref{eq:L-weakX} & \eqref{eq:L-strongX} & $c_{\rm CL}$ & & Obs. &
\eqref{eq:L-weakQ} & \eqref{eq:L-strongQ}\\
\midrule
\multicolumn{11}{@{}l}{\emph{friction}, $\varepsilon=10^{-3}$}\\
$(70,32)$ & \e{1.42}{5} & \e{6.54}{-3} & \e{4.529}{-3} & \e{6.19}{-3} & \e{4.545}{-3} & \e{6.26}{-3} &  & \e{1.455}{-3} & \e{6.20}{-3} & \e{1.48}{-3} \\
$(73,36)$ & \e{2.26}{5} & \e{6.68}{-3} & \e{4.794}{-3} & \e{6.58}{-3} & \e{4.811}{-3} & \e{6.64}{-3} &  & \e{1.459}{-3} & \e{6.60}{-3} & \e{1.49}{-3} \\
$(82,39)$ & \e{3.11}{5} & \e{7.08}{-3} & \e{4.981}{-3} & \e{6.86}{-3} & \e{5.000}{-3} & \e{6.91}{-3} &  & \e{1.455}{-3} & \e{6.91}{-3} & \e{1.48}{-3} \\
$(95,45)$ & \e{5.48}{5} & \e{7.62}{-3} & \e{5.338}{-3} & \e{7.38}{-3} & \e{5.360}{-3} & \e{7.42}{-3} &  & \e{1.459}{-3} & \e{7.44}{-3} & \e{1.49}{-3} \\
\multicolumn{11}{@{}l}{\emph{temperature}, $\tau=10^{-5}$}\\
$(70,32)$ & \e{1.42}{5} & \e{2.27}{-3} & \e{2.271}{-3} & \e{3.22}{-3} & \e{2.274}{-3} & \e{3.22}{-3} &  & \e{1.36}{-5} & \e{2.26}{-4} & \e{2.09}{-5} \\
$(73,36)$ & \e{2.26}{5} & \e{2.27}{-3} & \e{2.271}{-3} & \e{3.22}{-3} & \e{2.274}{-3} & \e{3.22}{-3} &  & \e{1.39}{-5} & \e{2.29}{-4} & \e{2.12}{-5} \\
$(82,39)$ & \e{3.11}{5} & \e{2.27}{-3} & \e{2.271}{-3} & \e{3.22}{-3} & \e{2.274}{-3} & \e{3.22}{-3} &  & \e{1.41}{-5} & \e{4.64}{-4} & \e{2.14}{-5} \\
$(95,45)$ & \e{5.48}{5} & \e{2.27}{-3} & \e{2.271}{-3} & \e{3.22}{-3} & \e{2.275}{-3} & \e{3.22}{-3} &  & \e{1.45}{-5} & \e{4.66}{-4} & \e{2.18}{-5} \\
\bottomrule
\end{QXtabular}
\label{tab:left}
\end{table}
\end{example}

\begin{example}[Right and simultaneous perturbations]\label{ex:two}
For square $A_f$ the right perturbation is $F=A_f^{-1}D_f$.
For simultaneous perturbations of the $81\times39$ forward matrix
put $C=\vartheta\widehat D^{(2)}+\widehat D_U$,
$E=\tau\vartheta\widehat D^{(2)}C^\dagger$ and $F=F_\gamma$.
For the $40\times40$ backward matrix take
$E=E_\gamma$ and $F=A_b^{-1}D_b$.
These two products include the interaction $EAF$.
For the weak $q$ bounds we evaluate the scaling term at the
identity, the diagonal of row norms of $X$, and the diagonal
obtained by taking their running minima from the outside in and
reflecting them. We use the smallest of these three upper estimates
for the infimum in \eqref{eq:R-weakQ} or \eqref{eq:T-weakQ}.

\begin{table}[htbp]
\centering
\caption{Right and two-sided perturbations of the collocation matrices.
The bounds on $y_*=\nF{\Delta XX^{-1}}$ and $q$ use
\QXref{Theorems}{thm:R-weak}, \ref{thm:R-strongY},
\ref{thm:T-weak} and \ref{thm:T-strong}.}\label{tab:two}
\footnotesize\setlength{\tabcolsep}{3.05pt}
\begin{QXtabular}{@{}llrrrrrrrr@{}}
\toprule
& & & & \multicolumn{3}{c}{$y_*$} & \multicolumn{3}{c}{$q$}\\
\cmidrule(lr){5-7}\cmidrule(l){8-10}
Model & Matrix & $\tau$ & $\varepsilon$ & Observed & Weak & Strong
 & Observed & Weak & Strong\\
\midrule
R & $A_f\,(39)$ & $10^{-9}$ & 0 & \e{5.779}{-8} & \e{9.084}{-3} & \e{5.779}{-8} & \e{8.663}{-10} & \e{1.266}{-4} & \e{8.663}{-10} \\
R & $A_f\,(40)$ & $10^{-9}$ & 0 & \e{5.781}{-8} & \e{1.003}{-2} & \e{5.781}{-8} & \e{8.699}{-10} & \e{1.309}{-4} & \e{8.699}{-10} \\
LR & $A_f\,(81\times39)$ & $10^{-7}$ & $10^{-7}$ & \e{7.114}{-6} & \e{3.239}{-1} & \e{7.114}{-6} & \e{8.677}{-8} & \e{1.384}{-1} & \e{8.689}{-8} \\
LR & $A_b\,(40)$ & $10^{-9}$ & $10^{-5}$ & \e{5.038}{-5} & \e{1.179}{-2} & \e{5.038}{-5} & \e{1.167}{-5} & \e{2.359}{-4} & \e{1.167}{-5} \\
\bottomrule
\end{QXtabular}
\end{table}

At the steps in \QXref{Table}{tab:two} both the weak and strong
multiplicative bounds apply. The first three numerical columns
after $\varepsilon$ concern $y_*$, which bounds the relative
change $x$ in \eqref{eq:metrics}. For $A_f$ of order 39 the separate
estimate \eqref{eq:R-strongX} bounds $x$ by $\e{1.431}{-9}$
against $\e{1.428}{-9}$ observed. For the rectangular $A_f$,
the simultaneous estimate of $y_*$ is $\e{7.114}{-6}$, compared
with $\e{9.342}{-6}$ from the successive estimates of
\QXref{Remark}{rem:T-compose}. In this rectangular case the positive diagonal right multiplier
preserves the left-perturbed orthogonal factor. \QXref{Corollary}{cor:T-diag}
therefore bounds $q$ by $\e{8.682}{-8}$, close to $\e{8.677}{-8}$
observed.
\end{example}

\FloatBarrier

\subsection{Structured condition numbers}\label{sec:tests}
For the five sizes in \QXref{Table}{tab:sense}, define
\[
 B_{ij}=\sin(ij)+\cos(i+2j),\qquad
 A=(B+R_mBR_n)/2,\qquad
 1\le i\le m,\quad 1\le j\le n ,
\]
with angles in radians. Each matrix has full column rank. We use
the orthonormal orbit bases constructed after \eqref{eq:computable}. Basis pairs
$(E,0)$ and $(0,F)$ generate the left and right input spaces.
Their union is orthonormal for the joint norm in
\QXref{Definition}{def:cond}. For $Q_tX_t=(I_m+tE)A(I_n+tF)$, we
recompute both normalized factors at $t=\pm h$, $h=10^{-5}$.
The central finite-difference (FD) Jacobians have columns
\[
 \vecop\!\left(\frac{Q_h-Q_{-h}}{2h}\right),\qquad
 \vecop\!\left(\frac{(X_h-X_{-h})X^{-1}}{2h}\right).
\]
Their spectral norms provide independent estimates of the six
condition numbers. We normalize the signs after every factorization.

\begin{example}[One-sided and joint sensitivity]\label{ex:sense}
For every size both left condition numbers equal $\sqrt2$ by
\QXref{Theorem}{thm:condL}. The largest absolute FD discrepancy for
these ten values is $\e{9.84}{-11}$. For the other four columns,
\QXref{Table}{tab:sense} reports the analytic values. Define
$U_X=\sqrt{2+(\kappa_X^{(R)})^2}$, the upper bound of
\QXref{Theorem}{thm:jointX}. The last column is the largest absolute
FD discrepancy for all six constants at the given size.
\begin{table}[htbp]
\centering
\caption{One-sided and simultaneous conditioning of the dense
centrosymmetric matrices. The column $U_X$ gives the upper bound for joint sensitivity.}\label{tab:sense}
\small\setlength{\tabcolsep}{6pt}
\begin{QXtabular}{@{}lrrrrrr@{}}
\toprule
$(m,n)$ & $\kappa_Q^{(R)}$ & $\kappa_Q^{(LR)}$
& $\kappa_X^{(R)}$ & $\kappa_X^{(LR)}$ & $U_X$ & Max.\ FD gap\\
\midrule
$(8,4)$ & 2.582642 & 2.944493 & 2.853874 & 3.035956 & 3.185059 & \e{3.03}{-10} \\
$(9,4)$ & 5.125164 & 5.316700 & 3.639162 & 3.890862 & 3.904292 & \e{1.49}{-9} \\
$(8,5)$ & 5.690991 & 5.864075 & 4.587587 & 4.789676 & 4.800620 & \e{1.86}{-9} \\
$(9,5)$ & 2.651215 & 3.004820 & 2.007320 & 2.455294 & 2.455470 & \e{4.58}{-10} \\
$(5,5)$ & 10.646156 & 10.739676 & 7.932667 & 8.056513 & 8.057742 & \e{1.47}{-8} \\
\bottomrule
\end{QXtabular}
\end{table}

For $(m,n)=(8,4)$ the joint $X$ condition number is approximately
$3.036$ and $U_X$ is approximately $3.185$. This numerical gap
indicates that the two Gram matrices in
\QXref{Corollary}{cor:equalityX} have no common dominant eigenvector.
The strict inequality is proved in exact arithmetic for a smaller
matrix in \QXref{Example}{ex:strictX}. \QXref{Example}{ex:diagcond} gives equality.
For the small orders in \QXref{Section}{sec:cond},
the largest FD gap among all six constants for
$(1,1),(2,1),(2,2),(3,1),(4,2)$ is $\e{2.87}{-11}$.
\end{example}

\begin{example}[Normwise, mixed and componentwise tests for row weights]\label{ex:t14}
For the $9$-by-$5$ matrix in \QXref{Table}{tab:sense}, we perturb the five independent
positive weights of \QXref{Section}{sec:component} about the vector of ones.
The first four parameters scale pairs of reflected rows and the fifth
scales the middle row. We use $\vecop(Q)$ and $\xvec(X)$ as outputs.
In particular the second output contains the actual stored entries of $X$.
For each coordinate we recompute the two outputs at steps $\pm10^{-5}$
and apply the three formulas of \QXref{Section}{sec:component} to the resulting
Jacobian. The analytic comparison uses the paired-row derivatives.

\QXref{Theorem}{thm:pairlap} gives an independent expression for the
normwise condition number of $Q$ in \QXref{Table}{tab:weights}.
Here $p=n=5$ and $\lambda_{\max}(L_A)\approx1.31370462$.
Its square root gives $1.14616954$.

\QXref{Table}{tab:weights} also shows why individual entries matter.
For the output $\xvec(X)$, entries $X_{13}$ and $X_{53}$ attain
the largest componentwise condition number. For either corresponding
output index $i$, the input is the vector of ones, so the weighted row
sum reduces to $w_i=\sum_{j=1}^{5}|J_{ij}|$. Using the unrounded data
in \QXref{Definition}{def:mixed} gives
\[
 c_i=\frac{w_i}{|f_i(x)|}
 \approx\frac{2.4471763015}{0.0018412810823}\approx1329.0618.
\]
The mixed measure divides the largest row sum by the largest magnitude
among all stored entries and is about $1.3431$. In the original run, the largest relative gap between the six
analytic values and their finite-difference estimates was
$\e{1.52}{-11}$. Each gap uses the values before rounding.

\begin{table}[htbp]
\centering
\caption{Paired row weights for the $9\times5$ matrix. The relative gap is the absolute difference divided by the analytic value.}\label{tab:weights}
\small\setlength{\tabcolsep}{5pt}
\begin{QXtabular}{@{}lrrrr@{}}
\toprule
Factor & measure & analytic & FD & relative gap\\
\midrule
$Q$ & normwise & 1.14616954 & 1.14616954 & \e{1.74}{-12} \\
$Q$ & mixed & 0.94550649 & 0.94550649 & \e{1.29}{-11} \\
$Q$ & componentwise & 25.79739461 & 25.79739461 & \e{1.50}{-11} \\
$X$ & normwise & 1.28853250 & 1.28853250 & \e{7.08}{-12} \\
$X$ & mixed & 1.34311440 & 1.34311440 & \e{1.52}{-11} \\
$X$ & componentwise & 1329.06177391 & 1329.06177389 & \e{1.52}{-11} \\
\bottomrule
\end{QXtabular}
\end{table}
\end{example}

\FloatBarrier

\section{Conclusion}\label{sec:concl}
Two distinct alignment questions govern the sensitivity of the
normalized $QX$ factors. Under a joint Frobenius constraint, the
left and right derivatives of $Q$ can attain their norms in the
same output direction for $n\ge3$ (\QXref{Theorem}{thm:cond}).
For $\Delta X X^{-1}$, \QXref{Theorem}{thm:jointX} and
\QXref{Corollary}{cor:equalityX} identify the additional condition
for equality. \QXref{Corollary}{cor:graded} gives the exact
right sensitivity of $Q$ for diagonal factors, while
\QXref{Example}{ex:strictX} separates the two joint sensitivities
in dimension three.

For paired row weights, the blocks must respond to a common input.
The graph of \QXref{Theorem}{thm:pairlap} determines the largest
response and every positive rescaling that preserves $Q$.
\QXref{Example}{ex:paircontrast} shows why separate block singular
values cannot determine the response to a shared parameter.
In \QXref{Table}{tab:weights} this graph gives the normwise condition
number of $Q$. For $X$, the two small entries $X_{13}$ and $X_{53}$
account for the componentwise condition number of about $1329$,
even though the mixed condition number is only $1.34$.

The bound comparison depends on both direction and scaling.
On the family of \QXref{Theorem}{thm:gap}, the ratios for the
specified strong additive estimates grow linearly for $X$ and
quadratically for $Q$ along $\eta=c_0/\kappa^2$ with fixed
$0<c_0\le10^{-2}$. Taking the smaller available additive
estimate reduces the latter growth to linear. When the left
multiplier acts only on the short columns, $R_X$ tends to one and
$R_Q$ remains bounded along the same path. Equilibrating both
matrices before applying the additive estimates gives the finite
limits in \eqref{eq:equil}. These comparisons concern upper bounds
for fixed factor changes. A rounding-error analysis that includes
formation of the reflection blocks and reconstruction of the
factors remains open.

\section*{Declaration of competing interest}
The author declares no known financial interests or personal
relationships that could have influenced this work.

\section*{Code availability}
The MATLAB code used to generate
\QXref{Tables}{tab:common}\textcolor{QXlink}{--}\ref{tab:weights} and
\QXref{Figure}{fig:direction} is available from the author upon request.

%\section*{Disclosure on AI Use}
%The author used ChatGPT to assist with grammar checking
%and code development. The author assumes responsibility
%for all content.

\phantomsection

\end{document}